\documentclass[11pt,reqno]{amsart}

\usepackage[T1]{fontenc}
\usepackage[utf8]{inputenc}
\usepackage{lmodern}
\usepackage{amsmath,amssymb,amsthm,mathtools}
\usepackage[a4paper,margin=25mm]{geometry}
\usepackage{microtype}
\usepackage{tikz}
\usepackage[hidelinks]{hyperref}

\numberwithin{equation}{section}

\newtheorem{theorem}{Theorem}[section]
\newtheorem{proposition}[theorem]{Proposition}
\newtheorem{lemma}[theorem]{Lemma}
\newtheorem{corollary}[theorem]{Corollary}
\theoremstyle{definition}

\theoremstyle{remark}
\newtheorem{remark}[theorem]{Remark}\numberwithin{equation}{section}
\allowdisplaybreaks[1]

\newcommand{\D}{\mathbb D}
\newcommand{\Holo}{\mathcal H(\D)}
\newcommand{\Pol}{\mathcal P}
\newcommand{\Bloch}{\mathcal B}
\newcommand{\littleB}{\mathcal B_0}
\newcommand{\Gl}{\mathcal G_L}
\newcommand{\dd}{d}

\begin{document}

\title[Small Hankel operators on Bergman--Orlicz spaces]{Small Hankel operators on Bergman--Orlicz spaces with doubling weights}

\author{ Songxiao Li  and Fankai Zeng }
	
 \address{Songxiao Li\\   Department of Mathematics, Shantou University, Shantou 515063, Guangdong, P.R. China.  }
\email{jyulsx@163.com}

 \thanks{Corresponding author: Songxiao Li.}

\address{Fankai Zeng\\   Department of Mathematics, Shantou University, Shantou 515063, Guangdong, P.R. China.  }
\email{21fkzeng@stu.edu.cn}

\date{}

\begin{abstract} 
Let $\omega$ be a radial weight on the unit disc satisfying a two-sided doubling condition. We give unconditional atomic
decompositions of the weighted Bergman--Orlicz spaces $A_\omega^\Gamma$ for $\Gamma$ in the lower class and for
finite Young functions with the global $\Delta_2$ condition. The same decomposition yields weak factorization into two
Bergman--Orlicz factors, or into a Bergman--Orlicz factor and a Bloch factor when lower-class growth is modified
logarithmically. For the original weighted Bergman pairing, the analytic dual is described by a normalized kernel test in
the lower-class case and, in the Young-function case, by integrability of a weighted generalized fractional derivative
in the complementary Orlicz space. The second description does not require the complementary function to satisfy
$\Delta_2$, and allows it to take the value $+\infty$. Applying weak factorization and duality, we give boundedness criteria for small Hankel operators
$h_b^\omega:A_\omega^{\Phi_1}\to A_\omega^{\Phi_2}$ with symbols $b\in A_\omega^1$.

\end{abstract}
\maketitle

\section{Introduction}\label{sec:introduction}

Atomic decomposition, factorization, and duality are tightly linked in weighted Bergman space theory. For Bergman--Orlicz spaces the growth function causes extra trouble when it is not convex or when its complementary function fails a doubling condition. We study these questions for radial weights satisfying a two-sided doubling condition. The main tool is an atomic decomposition covering both lower-type growth functions with suitable monotonicity and finite Young functions with the global $\Delta_2$ condition. In this paper we study weak factorization, describe the analytic duals, and obtain boundedness criteria for small Hankel operators.

Let $\mathbb D$ be the unit disc and let $\dd A(z)=\frac{\dd x\dd y}{\pi}$ be the normalized area measure on $\mathbb D$. We denote by $\mathcal H(\mathbb D)$, $H^\infty$, and $\mathcal P$ the spaces of analytic functions, bounded analytic functions, and analytic polynomials on $\mathbb D$, respectively. 
The Bloch space $\Bloch$ comprises all analytic functions $h$ satisfying
$$ \|h\|_\Bloch=|h(0)|+\sup_{z\in\D}(1-|z|^2)|h'(z)|<\infty .$$

A weight is a nonnegative function in $L^1(\dd A)$. A weight $\omega$ is radial if $\omega(z)=\omega(|z|)$ for all $z\in\mathbb D$. For radial weights we also assume that
\[
\widehat\omega(r)=\int_r^1\omega(s)\,\dd s\in(0,\infty),\qquad 0\le r<1.
\]
We write $\omega\in\widehat{\mathcal D}$ if there exists a constant $C_1=C_1(\omega)>1$ such that
\[
\widehat\omega(r) \le C_1\widehat\omega\!\left(\frac{1+r}{2}\right),
\qquad 0\le r<1.
\]
We write $\omega\in\check{\mathcal D}$ if there exist constants $C_2=C_2(\omega)>1$ and $K=K(\omega)>1$ satisfying
\[
\widehat\omega(r)\ge C_2\widehat\omega\!\left(1-\frac{1-r}{K}\right),
\qquad 0\le r<1.
\]
These are the doubling and reverse doubling conditions, respectively; see~\cite{dongEmbeddingTheoremsWeighted2025}. We set $\mathcal D=\widehat{\mathcal D}\cap\check{\mathcal D}$. Besides the standard weights $(1-|z|^2)^\alpha$, $\alpha>-1$, the class $\mathcal D$ allows weights that vanish on annuli. Throughout the paper we assume that $\omega\in\mathcal D$.

A growth function is a continuous, strictly increasing bijection $\Phi:[0,\infty)\to[0,\infty)$. Given a measure space $(X,\eta)$ with $\eta$ positive, let $L^\Phi(\eta)$ consist of the complex-valued measurable functions $f$, identified up to equality $\eta$-almost everywhere, such that
\[
\int_X\Phi\!\left(\frac{|f|}{\lambda}\right)\dd\eta<\infty\qquad\text{for some }\lambda>0.
\]
The Luxemburg gauge is defined by
\[
\|f\|_{L^\Phi(\eta)}=\inf\left\{\lambda>0:     \int_X\Phi\!\left(\frac{|f|}{\lambda}\right)\dd\eta\le1\right\}.
\]
We refer to $\int_X\Phi(|f|/\lambda)\dd\eta$ as the modular of $f$ at scale $\lambda$ and call $\lambda>0$ admissible if the modular is at most one. For $\eta=\omega\dd A$, we use the notation
\[
L_\omega^\Phi=L^\Phi(\omega\dd A),\qquad
A_\omega^\Phi=\mathcal H(\mathbb D)\cap L_\omega^\Phi,\qquad \|f\|_{\Phi,\omega}=\|f\|_{L_\omega^\Phi}.
\]
For $\Phi(t)=t^p$, $p>0$, this gives the usual weighted spaces $L_\omega^p$ and $A_\omega^p$, equipped with the norm (quasi-norm if $p<1$)
\[
\|f\|_{p,\omega} =\left(\int_\mathbb D |f(z)|^p\omega(z)\dd A(z)\right)^{\frac1p}.
\]

A growth function $\Phi$ is of lower type $p>0$ or upper type $q>0$ if, for some constant $C>0$ independent of $s$ and $t$, it satisfies the first or the second of the following inequalities, respectively:
\[
\begin{aligned}
 \Phi(st)&\le C s^p\Phi(t),
 &&0<s\le1,\quad t>0,\\
 \Phi(st)&\le C s^q\Phi(t),
 &&s\ge1,\quad t>0.
\end{aligned}
\]
All type conditions in this paper are global. For $0<p\le1$, let $\mathcal L_p$ be the class of growth functions of lower type $p$ for which $t\mapsto\Phi(t)/t$ is nonincreasing on $(0,\infty)$. For $q\ge1$, let $\mathcal U^q$ be the class of growth functions of upper type $q$ for which this quotient is nondecreasing. We write
\[
 \mathcal L=\bigcup_{0<p\le1}\mathcal L_p, \qquad \mathcal U=\bigcup_{q\ge1}\mathcal U^q.
\]
If $\Phi\in\mathcal L$, the Luxemburg gauge is a quasi-norm. Every $\Phi\in\mathcal U$ is of lower type one. For these classes of growth functions, see \cite[\S1]{bekolleAtomicDecompositionV1} and \cite[pp.~1--2]{tchoundjaWeakFactorizationHankel2019}.

By a finite Young function we mean a convex growth function $\Phi$. In this case $t\mapsto\Phi(t)/t$ is nondecreasing and the Luxemburg gauge is a norm. A Young function is an $N$-function if, in addition,
\[
 \lim_{t\downarrow0}\frac{\Phi(t)}{t}=0, \qquad \lim_{t\to\infty}\frac{\Phi(t)}{t}=+\infty.
\]
Given a finite Young function $\Phi$, its complementary function is defined by
\[
 \Phi^*(s)=\sup_{t\ge0}\{st-\Phi(t)\}, \qquad s\ge0.
\]
The function $\Phi^*$ is finite on $[0,\infty)$ if and only if $\lim_{t\to\infty}\Phi(t)/t=+\infty$. In general, $\Phi^*$ may vanish on an initial interval or take the value $+\infty$. The definition of $L^{\Phi^*}(\eta)$ and its Luxemburg gauge is understood in the same sense as above, allowing these possibilities.

A growth function $\Phi$ satisfies the global $\Delta_2$ condition if there exists a constant $C>0$ such that
\[
 \Phi(2t)\le C\Phi(t), \qquad t\ge0.
\]
This is equivalent to $\Phi$ being of finite upper type. For a finite-valued complementary function $\Psi$, we write $\Psi\in\Delta_2^\infty$ if there exist constants $C,t_0>0$ such that
\[
 \Psi(2t)\le C\Psi(t), \qquad t\ge t_0.
\]
We say that a finite Young function $\Phi$ satisfies $\nabla_2$ if $\Phi^*$ is finite-valued and both $\Phi$ and $\Phi^*$ satisfy the global $\Delta_2$ condition. Given finite Young functions $\Gamma,\Phi_1,\Phi_2$, we write $\Psi=\Gamma^*$ and $\Psi_i=\Phi_i^*$ for $i=1,2$.

For weighted Bergman spaces with power growth, atomic decomposition and factorization have been studied for broad classes of radial weights. Peláez, Rättyä, and Sierra~\cite{pelaezAtomicDecompositionCarleson2021} obtained atomic decompositions for mixed-norm spaces induced by two-sided doubling weights. Korhonen and Rättyä~\cite[Theorems~4--5]{korhonenZeroSequencesFactorization2019} proved a factorization into a single product under the weaker assumption $\omega\in\widehat{\mathcal D}$. Eskandari and Perälä~\cite[Theorems~1--2]{eskandariPeralaHankelForms2024} used factorization and duality to characterize Hankel forms with measure-valued symbols. For small Hankel operators, Duan, Rättyä, Wang, and Wu~\cite[Theorems~1 and~3--7]{duanTwoWeightHankel2023} obtained boundedness criteria for two-sided doubling weights and the full range of power indices $0<p,q<\infty$.

For Bergman--Orlicz spaces with standard weights on the unit ball, Békollé, Bonami, and Tchoundja~\cite{bekolleAtomicDecompositionV1} established atomic decompositions for growth functions in $\mathcal L$ and for those in $\mathcal U$ satisfying $\nabla_2$. They also obtained weak factorization results for lower-class Bergman--Orlicz spaces, both into products of Bergman--Orlicz functions and into products involving Bloch functions. Tchoundja and Zhao~\cite[Theorem~1.1]{tchoundjaWeakFactorizationHankel2019} studied weak factorization in the upper-class setting, assuming that the target growth function satisfies $\nabla_2$ and that its inverse is the product of the inverses of the two factor growth functions.

Duality for Bergman--Orlicz spaces has also been studied from different points of view. Deng and Zheng~\cite[Theorem~8]{dengAnalyticOrliczBesov1993} identified the dual with an analytic Orlicz--Besov space under a doubling condition on the Young function, while weighted Lipschitz spaces provide a dual description for lower-class growth functions~\cite{sehbaDualityLarge2017}. The Young-function part of Theorem~\ref{thm:intro-dual} below is related to the Orlicz--Besov description of Deng and Zheng. For radial weights, Dong, Duan, Guo, and Wang~\cite{dongEmbeddingTheoremsWeighted2025} obtained embedding theorems for weighted Bergman--Orlicz spaces. In particular, their Corollary~20 yields the boundedness of the Bergman projection for $\omega\in\widehat{\mathcal D}$ and $N$-functions satisfying $\nabla_2$.

We work with two-sided doubling radial weights. In the convex case we assume global $\Delta_2$ only for the growth function itself; no $\Delta_2$ condition is imposed on its complementary function. The atomic decomposition below yields factorization and duality, and from these the Hankel criteria.

To state the atomic decomposition, we introduce the radial tail mass $V$ and the associated mass $m_\omega$:
\begin{equation}\label{eq:radial-mass}
 V(r)=\int_r^1 2s\omega(s)\dd s,\qquad  m_\omega(z)=(1-|z|)V(|z|),\qquad 0\le r<1,\quad z\in\D .
\end{equation}
The mass $m_\omega(a_k)$ is used as the weight of the coefficient corresponding to the atom centered at $a_k$.

\begin{theorem}\label{thm:atomsL}\label{thm:atomsU}
Let $\omega\in\mathcal D$. Assume either
\begin{enumerate}
 \item[(i)] $\Phi\in\mathcal L_p$ for some $0<p\le1$; or
 \item[(ii)] $\Phi$ is a finite Young function satisfying the global $\Delta_2$ condition.
\end{enumerate}
There exist a sufficiently large integer $L$ and a sequence $\{a_k\}_{k\ge1}\subset\D$, depending only on $\omega$ and $\Phi$, such that $f\in A_\omega^\Phi$ if and only if $f$ admits a representation of the form
\begin{equation}\label{eq:atomseries}
 f(z)=\sum_{k\ge1}\frac{c_k}{(1-\overline{a_k}z)^L},\qquad z\in\D,
\end{equation}
for complex coefficients $c_k$ satisfying
\begin{equation}\label{eq:atommod}
 \sum_{k\ge1}m_\omega(a_k)   \Phi\!\left(\frac{|c_k|}{(1-|a_k|^2)^L}\right)<\infty.
\end{equation}
Every such series converges unconditionally in $A_\omega^\Phi$. Moreover,
\begin{equation}\label{eq:atomnorm}
 \|f\|_{\Phi,\omega}\asymp \inf\left\{\lambda>0:
   \begin{gathered}
      f(z)=\displaystyle\sum_{k\ge1}\frac{c_k}{(1-\overline{a_k}z)^L},
      \displaystyle\sum_{k\ge1}m_\omega(a_k)      \Phi\!\left(\frac{|c_k|}{\lambda(1-|a_k|^2)^L}\right)\le1
   \end{gathered}
 \right\}.
\end{equation} 
The exponent $L$ and the centers $a_k$ are fixed, and the infimum is taken over all $\lambda>0$ and all representations satisfying the displayed conditions.
\end{theorem}

For any finite family of spaces covered by the theorem one can choose a single exponent $L$, a single sequence of centers, and one linear coefficient map bounded on every space in the family; see Lemma~\ref{at:retraction}. In the Young-function case nothing is assumed about $\Phi^*$. The atoms may also be split into factors in different Bergman--Orlicz spaces, as in the next theorem.

The weak product $A_\omega^{\Phi_1}\odot A_\omega^{\Phi_2}$ consists of all pointwise sums $f=\sum_k g_kh_k$ with $g_k\in A_\omega^{\Phi_1}$ and $h_k\in A_\omega^{\Phi_2}$, such that $\sum_k\|g_k\|_{\Phi_1,\omega}\|h_k\|_{\Phi_2,\omega}<\infty$. The weak product gauge is the infimum of this sum over all such decompositions. 

\begin{theorem}\label{thm:intro-wf}
Let $\omega\in\mathcal D$. In statements~\textup{(i)} and~\textup{(ii)}, suppose
$$ \Phi_1^{-1}(u)\Phi_2^{-1}(u)\asymp\Gamma^{-1}(u),\qquad u\ge0.$$
\begin{enumerate}
\item[(i)] If $\Gamma,\Phi_1,\Phi_2$ are finite Young functions subject to global $\Delta_2$, then $A_\omega^\Gamma=A_\omega^{\Phi_1}\odot A_\omega^{\Phi_2}$ with equivalent norms:
$$
 \|f\|_{\Gamma,\omega}\asymp \inf_{f=\sum_k g_kh_k}\sum_k       \|g_k\|_{\Phi_1,\omega}\|h_k\|_{\Phi_2,\omega}.
$$
No $\nabla_2$ condition is imposed on $\Gamma$.
\item[(ii)] If $\Gamma\in\mathcal L_p$ with $0<p\le1$ and $\Phi_1,\Phi_2\in\mathcal L\cup\mathcal U$, then each $f\in A_\omega^\Gamma$ admits a decomposition $f=\sum_k g_kh_k$ with $g_k\in A_\omega^{\Phi_1}$ and $h_k\in A_\omega^{\Phi_2}$, converging unconditionally within $A_\omega^\Gamma$, such that
$$
 \sum_k\|g_k\|_{\Phi_1,\omega}\|h_k\|_{\Phi_2,\omega} \lesssim\|f\|_{\Gamma,\omega}.
$$
In addition,
$$
 \|f\|_{\Gamma,\omega}\asymp \inf\left\{\lambda>0:
 \begin{gathered}
   f=\sum_k g_kh_k\ \text{on}\ \D,\\
   \displaystyle\sum_k\int_\D
   \Gamma\!\left(\frac{|g_kh_k|}{\lambda}\right)\omega\dd A\le1
 \end{gathered}\right\}.
$$
The infimum extends over all decompositions satisfying $g_k\in A_\omega^{\Phi_1}$ and $h_k\in A_\omega^{\Phi_2}$.
\item[(iii)] If $\Phi\in\mathcal L_p$ with $0<p\le1$ and $\Theta(t)=\Phi(t/\log(e+t))$, then every $f\in A_\omega^\Theta$ may be written as $f=\sum_k g_kh_k$ with $g_k\in A_\omega^\Phi$ and $h_k\in\Bloch$, with unconditional convergence in $A_\omega^\Theta$ and
$$
 \sum_k\|g_k\|_{\Phi,\omega}\|h_k\|_{\Bloch} \lesssim\|f\|_{\Theta,\omega}.
$$
\end{enumerate}
\end{theorem}

Part~(i) gives an identity of spaces with equivalent norms; part~(ii) does not. In the lower class we have a controlled product decomposition together with a modular equivalence at a common scale, but no equivalence with the unrestricted weak-product gauge built from sums of products of Luxemburg quasi-norms. Summing such products is a Banach-space argument and is unavailable when the target is quasi-Banach. In part~(i), $\nabla_2$ is not assumed for $\Gamma$; Lemma~\ref{pre:strict-factors} shows instead that the inverse-function comparison forces each $\Phi_i$ to satisfy $\nabla_2$. Part~(iii) concerns the Bloch factor and brings in the logarithmic growth function used later at the Hankel endpoint.
 
We next describe the continuous linear functionals on $A_\omega^\Gamma$ in terms of analytic symbols. We write $\langle f,g\rangle_\omega=\int_\D f\overline g\omega\dd A$ whenever $f\overline g$ belongs to $L_\omega^1$. For
$b(z)=\sum_{n\ge0}b_nz^n\in\Holo$ and $P(z)=\sum_{n=0}^N P_nz^n\in\Pol$, define
$$
 \mu_n=2\int_0^1 r^{2n+1}\omega(r)\dd r,\qquad \Lambda_b(P)=\sum_{n=0}^N P_n\overline{b_n}\mu_n .
$$
For each integer $L\ge2$, set
$$
 \Gl b(z)=\sum_{n\ge0}\frac{(n+L-1)!}{(L-2)!n!}\mu_n b_n z^n,\qquad w_L(z)=\frac{(1-|z|^2)^L}{(L-1)m_\omega(z)} .
$$
By Lemma~\ref{pre:original-moments}, the series defining $\Gl b$ converges locally uniformly. The operator $\Gl$ is a normalization of the generalized fractional derivative introduced by Per\"al\"a~\cite[Proposition~2 and (3.2)]{peralaGeneralFractional2020}.
For $\Gamma\in\mathcal L$ and $b\in\Holo$, set
$$
 S_{\Gamma,L}(b)=\sup_{a\in\D} \frac{(1-|a|^2)^L}{L-1} \Gamma^{-1}\!\left(\frac{1}{m_\omega(a)}\right)|\Gl b(a)| .
$$
When $b\in A_\omega^1$, Lemma~\ref{pre:original-moments} identifies this expression with
$$
 \sup_{a\in\D}\Gamma^{-1}\!\left(\frac{1}{m_\omega(a)}\right)  \left|\left\langle  \left(\frac{1-|a|^2}{1-\overline a\cdot}\right)^L,b
 \right\rangle_\omega\right| .
$$

\begin{theorem}\label{thm:intro-dual}
Let $\omega\in\mathcal D$, and take $L$ to be an integer sufficiently large, depending only on $\omega$ and $\Gamma$.
\begin{enumerate}
\item[(i)] If $\Gamma\in\mathcal L_p$ with $0<p\le1$, then the mapping $b\mapsto\Lambda_b$ is a conjugate-linear bijection from $\{b\in\Holo:S_{\Gamma,L}(b)<\infty\}$ onto $(A_\omega^\Gamma)^*$; every such $b$ lies in $A_\omega^2$, and
$$
 \|\Lambda_b\|_{(A_\omega^\Gamma)^*}\asymp S_{\Gamma,L}(b).
$$
\item[(ii)] If $\Gamma$ is a finite Young function satisfying global $\Delta_2$ and $\Psi=\Gamma^*$, then $b\mapsto\Lambda_b$ is a conjugate-linear bijection from $\{b\in\Holo:w_L\Gl b\in L_\omega^\Psi\}$ onto $(A_\omega^\Gamma)^*$, and
$$
 \|\Lambda_b\|_{(A_\omega^\Gamma)^*}\asymp\|w_L\Gl b\|_{L_\omega^\Psi},
$$
even when $\Psi$ fails the $\Delta_2$ condition. All such $b$ belong to $A_\omega^1$.
\end{enumerate}
In both cases, $\Lambda_b$ stands for the unique continuous extension of the polynomial moment functional and is given by
$$
 \Lambda_b(F)=\lim_{\rho\uparrow1} \int_\D F(\rho z)\overline{b(z)}\omega(z)\dd A(z), \qquad F\in A_\omega^\Gamma.
$$
\end{theorem}

The dual is therefore given by a supremum condition on $\Gl b$ in the lower class and by complementary Orlicz integrability in the Young-function case. Combined with weak factorization, these yield boundedness criteria for Hankel forms and small Hankel operators.

Given $b\in A_\omega^1$ and $P,Q\in\Pol$, define
$$H_b(P,Q)=\Lambda_b(PQ)=\langle PQ,b\rangle_\omega.$$ Let $B_z^\omega$ denote the reproducing kernel of $A_\omega^2$, so that $f(z)=\langle f,B_z^\omega\rangle_\omega$ for $f\in A_\omega^2$. Following Pel\'aez and R\"atty\"a~\cite[pp.~3--4]{pelaezBergmanProjectionInduced2021}, we define the small Hankel operator, which is antilinear in $f$, by
$$
 (h_b^\omega f)(z)=\int_\D b(\zeta) \overline{f(\zeta)B_z^\omega(\zeta)}\omega(\zeta)\dd A(\zeta), \qquad f\in H^\infty .
$$

\begin{theorem}\label{thm:intro-hankel}
Let $\omega\in\mathcal D$, let $b\in A_\omega^1$, and choose $L$ to be a sufficiently large integer.
\begin{enumerate}
\item[(i)] Under the assumptions of Theorem~\ref{thm:intro-wf}(i), set $\Psi=\Gamma^*$ and $\Psi_2=\Phi_2^*$. Then $h_b^\omega$ admits a bounded extension from $A_\omega^{\Phi_1}$ into $A_\omega^{\Psi_2}$ if and only if $\Lambda_b$ extends continuously to $A_\omega^\Gamma$, which is equivalent to $w_L\Gl b\in L_\omega^\Psi$; in this situation
$$
 \|h_b^\omega:A_\omega^{\Phi_1}\to A_\omega^{\Psi_2}\| \asymp\|\Lambda_b\|_{(A_\omega^\Gamma)^*} \asymp\|w_L\Gl b\|_{L_\omega^\Psi}.
$$
\item[(ii)] Suppose $\Phi_1\in\mathcal U$, $\Phi_2$ is a finite Young function with $1<a_{\Phi_2}\le b_{\Phi_2}<\infty$, $\Psi_2=\Phi_2^*$, and $\Gamma\in\mathcal L$ satisfies $\Phi_1^{-1}(u)\Psi_2^{-1}(u)\asymp\Gamma^{-1}(u)$. Then $h_b^\omega:A_\omega^{\Phi_1}\to A_\omega^{\Phi_2}$ is bounded precisely when $H_b$ extends boundedly to $A_\omega^{\Phi_1}\times A_\omega^{\Psi_2}$, or equivalently when $\Lambda_b$ extends continuously to $A_\omega^\Gamma$.
\item[(iii)] If $\Phi\in\mathcal L_p$ with $0<p\le1$ and $\Theta(t)=\Phi(t/\log(e+t))$, then $h_b^\omega:A_\omega^\Phi\to A_\omega^1$ is bounded if and only if $\Lambda_b$ extends continuously to $A_\omega^\Theta$, or equivalently $S_{\Theta,L}(b)<\infty$. If additionally $\Xi\in\mathcal L$ satisfies
$$ \int_1^\infty\frac{\Xi(t)}{t^2}\dd t<\infty,$$
then $h_b^\omega:A_\omega^\Phi\to A_\omega^\Xi$ is bounded exactly when $\Lambda_b$ extends continuously to $A_\omega^\Phi$.
\end{enumerate}
\end{theorem}

In part~(i), the symbol condition is expressed directly in terms of the complementary function $\Psi$, even if $\Psi$ does not satisfy $\Delta_2$. Part~(iii) gives two different criteria at the lower-class end: the target space $A_\omega^1$ leads to the logarithmically modified growth function $\Theta$, whereas for a target growth function satisfying the stated integral condition, the relevant functional acts on $A_\omega^\Phi$ itself.

Section~\ref{sec:atoms} contains the atomic decomposition and Section~\ref{sec:weak-factorization} the factorization results. Section~\ref{sec:small-hankel} identifies the analytic duals and proves the Hankel criteria; it also compares the \hyperref[h:five-power-models]{power cases} with the equal-weight results of Duan et al.

The global lower and upper type indices $a_\Phi$ and $b_\Phi$ are defined in Section~\ref{pre:inequalities}. We write $A\lesssim B$ to mean $A\le CB$ for a constant $C$ independent of the variables appearing in the estimate, and $A\asymp B$ when both $A\lesssim B$ and $B\lesssim A$ hold.

\section{Preliminaries}\label{sec:preliminaries}

We begin with growth-function and Orlicz estimates. Next we compute the modular and Luxemburg gauge of a single atom in terms of $\Phi$ and the radial tail mass $V$, and record the approximation and Bloch-type bounds needed for factorization and duality.

\subsection{Growth estimates and Orlicz inequalities}\label{pre:inequalities}

Recall that $\Phi$ is of lower type $p>0$ if and only if $\Phi(st)\ge c s^p\Phi(t)$ for some $c>0$ and all $s\ge1$ and $t>0$; see~\cite[(1.2)]{tchoundjaWeakFactorizationHankel2019}. Following~\cite[Remark~1.1]{bekolleAtomicDecompositionV1}, we define the global lower and upper type indices of $\Phi$ by
\[
 a_\Phi=\sup\left\{p>0:
    \inf_{s\ge1,t>0}\frac{\Phi(st)}{s^p\Phi(t)}>0\right\},\]
    and 
    \[ 
 b_\Phi=\inf\left\{q>0:
    \sup_{s\ge1,t>0}\frac{\Phi(st)}{s^q\Phi(t)}<\infty\right\}.
\]
We use the conventions $a_\Phi=0$ and $b_\Phi=+\infty$ if the respective defining sets are empty. Thus $\Phi$ is of lower type $p$ for every $0<p<a_\Phi$ and of upper type $q$ for every $q>b_\Phi$. Neither type estimate need hold at the corresponding endpoint.

\begin{lemma}\label{pre:modular}
Let $\Phi$ be a growth function and let $(X,\eta)$ be a positive measure space. For a measurable function $f$ on $X$, set
\[ I(\lambda)=\int_X\Phi\!\left(\frac{|f|}{\lambda}\right)\dd\eta,\qquad \lambda>0.\]
\begin{enumerate}
\item[(i)] If $\Phi$ has finite upper type and $I(\lambda_0)<\infty$ for some $\lambda_0>0$, then $I(\lambda)<\infty$ for every $\lambda>0$.
\item[(ii)] If $\Phi$ is of lower type $p>0$ and $I(\lambda)\le M<\infty$, then $I(C_M\lambda)\le1$ and hence $\|f\|_{L^\Phi(\eta)}\le C_M\lambda$, where $C_M$ depends only on $M$, $p$, and the lower-type constant. If $\Phi$ is a finite Young function, one may take $C_M=\max\{1,M\}$.
\item[(iii)] If $\Phi\in\mathcal L_p$, then
\[
 \Phi\!\left(\sum_{j=1}^n x_j\right)\le\sum_{j=1}^n\Phi(x_j) \qquad (n\ge1,\ x_1,\ldots,x_n\ge0),
\]
and $\Phi^{-1}(su)\le s\Phi^{-1}(u)$ holds for all $0\le s\le1$ and $u\ge0$.
\end{enumerate}
\end{lemma}

\begin{proof}
(i) By monotonicity, $I(\lambda)\le I(\lambda_0)$ for $\lambda\ge\lambda_0$. If $0<\lambda<\lambda_0$ and $\Phi$ is of upper type $q$, then $I(\lambda)\lesssim(\lambda_0/\lambda)^q I(\lambda_0)$. In either case $I(\lambda)<\infty$. See also~\cite[\S10.1, Corollary~6]{raoRenTheoryOrlicz1991} for finite nonatomic measure spaces.

(ii) Let $K$ be the constant in the lower-type $p$ estimate. Then
\[ I(s\lambda)\le K s^{-p}M,\qquad s\ge1.\]
Taking $s=\max\{1,(KM)^{1/p}\}$ gives $I(s\lambda)\le1$. If $\Phi$ is a finite Young function, convexity gives $\Phi(t/s)\le\Phi(t)/s$ for $s\ge1$, and we may take $s=\max\{1,M\}$. See also~\cite[Lemma~4.3(i)]{kyNewHardySpaces2014} for a related estimate in the Musielak--Orlicz setting.

(iii) Since $\Phi(t)/t$ is nonincreasing,
\[ \Phi(sv)\ge s\Phi(v),\qquad 0\le s\le1,\ v\ge0.\]
Set $v=\sum_{j=1}^n x_j$. If $v>0$, applying the preceding inequality with $s=x_j/v$ and summing over $j$ gives $\sum_{j=1}^n\Phi(x_j)\ge\Phi(v)$. If $v=0$, both sides vanish. Taking $v=\Phi^{-1}(u)$ in the same inequality gives $\Phi(s\Phi^{-1}(u))\ge su$, and hence $\Phi^{-1}(su)\le s\Phi^{-1}(u)$. See also~\cite[p.~21, proof of Theorem~4.4]{bekolleAtomicDecompositionV1}.
\end{proof}

We use the following form of the Orlicz--H\"older inequality~\cite[\S3.3, (4), p.~58]{raoRenTheoryOrlicz1991}.

\begin{lemma}\label{pre:holder}
Let $(X,\eta)$ be a finite positive measure space and let $\Phi$ be a finite Young function. Its complementary function $\Phi^*$ is allowed to take the value $+\infty$. If $f\in L^\Phi(\eta)$ and $g\in L^{\Phi^*}(\eta)$, then $fg\in L^1(\eta)$ and
\begin{equation}\label{pre:orlicz-holder}
 \int_X |fg|\dd\eta \le 2\|f\|_{L^\Phi(\eta)}\|g\|_{L^{\Phi^*}(\eta)}.
\end{equation}
\end{lemma}

B\'ekoll\'e, Bonami, and Tchoundja~\cite[Remark~1.1 and Proposition~1.4]{bekolleAtomicDecompositionV1} obtained product estimates for standard weighted measures on the unit ball under the inverse-function identity $\Phi_1^{-1}\Phi_2^{-1}=\Xi^{-1}$ and lower-type assumptions on the factors. Under the same identity, Tchoundja and Zhao~\cite[Proposition~2.4]{tchoundjaWeakFactorizationHankel2019} proved a product theorem for the corresponding measurable Orlicz spaces. For the boundedness of multiplication, the following lemma shows that a one-sided inverse-function estimate and a positive lower type for $\Xi$ suffice.

\begin{lemma}\label{pre:inverse-holder}
Let $\Phi_1,\Phi_2,\Xi$ be growth functions, and assume that $\Xi$ has positive lower type. Suppose there exists $C>0$ such that
\[
 \Phi_1^{-1}(u)\Phi_2^{-1}(u)\le C\Xi^{-1}(u)\qquad(u\ge0).
\]
Let $(X,\eta)$ be an arbitrary positive measure space. If $f\in L^{\Phi_1}(\eta)$ and $g\in L^{\Phi_2}(\eta)$, then $fg\in L^\Xi(\eta)$ and
\[
 \|fg\|_{L^\Xi(\eta)} \le C K_\Xi \|f\|_{L^{\Phi_1}(\eta)}\|g\|_{L^{\Phi_2}(\eta)}.
\]
Here $K_\Xi$ depends only on the chosen lower-type exponent of $\Xi$ and the corresponding constant. If $\Xi$ is convex, one may take $K_\Xi=2$.
\end{lemma}

\begin{proof} For $x,y\ge0$, put $u=\Phi_1(x)+\Phi_2(y)$. By the hypothesis,
\[xy\le\Phi_1^{-1}(u)\Phi_2^{-1}(u)\le C\Xi^{-1}(u),\]
and therefore $\Xi(xy/C)\le\Phi_1(x)+\Phi_2(y)$; cf.~\cite[\S3.3, Lemma~6]{raoRenTheoryOrlicz1991}. Let $a$ and $b$ be admissible parameters for $f$ and $g$, respectively. Applying this inequality pointwise and integrating, we obtain
\[
 \int_X\Xi\!\left(\frac{|fg|}{Cab}\right)\dd\eta  \le\int_X\left[\Phi_1\!\left(\frac{|f|}{a}\right)+\Phi_2\!\left(\frac{|g|}{b}\right)\right]\dd\eta\le2.
\]
By Lemma~\ref{pre:modular}(ii) with $M=2$, we have $$\|fg\|_{L^\Xi(\eta)}\le C K_\Xi ab,$$  where $K_\Xi=2$ if $\Xi$ is convex. Taking the infimum over all admissible $a$ and $b$ proves the assertion.
\end{proof}

In the Young-function case, the inverse-function comparison used in weak factorization also forces both factor growth functions to have lower type strictly greater than one.

\begin{lemma}\label{pre:strict-factors}
Let $\Phi_1$ and $\Phi_2$ be finite Young functions satisfying the global $\Delta_2$ condition. Suppose that $\Gamma$ is a finite Young function for which
\[
 \Phi_1^{-1}(u)\Phi_2^{-1}(u)\asymp\Gamma^{-1}(u) \qquad(u\ge0).
\]
Then each $\Phi_i$ is an $N$-function satisfying the $\nabla_2$ condition, with indices satisfying $1<a_{\Phi_i}\le b_{\Phi_i}<\infty$.
\end{lemma}

\begin{proof}
By symmetry, it suffices to treat $\Phi_1$. Choose an upper-type exponent $q>1$ for $\Phi_2$. Then $\Phi_2^{-1}$ is of lower type $1/q$ by~\cite[Proposition~2.3.7(b)]{harjulehtoHastoOrlicz2019}. For $t>0$ and a real number $k\ge1$, set $u=\Phi_1(t)$ and $v=\Phi_1(kt)$. Since $v\ge u$, the inverse-function comparison and the concavity of $\Gamma^{-1}$ give
\[
 k\left(\frac{v}{u}\right)^{\frac{1}{q}} \lesssim k\frac{\Phi_2^{-1}(v)}{\Phi_2^{-1}(u)} \lesssim \frac{\Gamma^{-1}(v)}{\Gamma^{-1}(u)}
 \le \frac{v}{u}.
\]
Rearranging yields
\[
 \Phi_1(kt)\gtrsim k^p\Phi_1(t)\qquad(k\ge1,\ t>0), \qquad p=\frac{q}{q-1}>1.
\]
Thus $a_{\Phi_1}\ge p>1$, and the global $\Delta_2$ condition gives $b_{\Phi_1}<\infty$.

The lower-type estimate gives $\Phi_1(t)\gtrsim t^p\Phi_1(1)$ for $t\ge1$ and $\Phi_1(t)\lesssim t^p\Phi_1(1)$ for $0<t\le1$. Since $p>1$, we have $\Phi_1(t)/t\to\infty$ as $t\to\infty$ and $\Phi_1(t)/t\to0$ as $t\downarrow0$. Hence $\Phi_1$ is an $N$-function and its complementary function $\Psi_1=\Phi_1^*$ is finite. Choose $K>1$ sufficiently large that $\Phi_1(Kt)\ge2K\Phi_1(t)$ for all $t\ge0$. By the definition of the complementary function,
\[
 \Psi_1(2s)=\sup_{t\ge0}\{2Kst-\Phi_1(Kt)\} \le 2K\Psi_1(s),\qquad s\ge0.
\]
Thus $\Psi_1$ satisfies the global $\Delta_2$ condition, and consequently $\Phi_1$ satisfies $\nabla_2$.
\end{proof}

The Bloch factorization in Section~\ref{wf:bloch} uses the logarithmic modification of $\Phi$ from~\cite[Theorem~1.6]{bekolleAtomicDecompositionV1}. We need the following estimates for it.

\begin{lemma}\label{pre:log-growth}
Let $0<p\le1$ and suppose that $\Phi\in\mathcal L_p$. Define
\[
  \Theta(t)=\Phi\left(\frac{t}{\log(e+t)}\right),   \qquad t\ge0.
\]
Then $\Theta\in\mathcal L_q$ for every $0<q<p$, and
\[
  \Theta^{-1}(u)\asymp  \Phi^{-1}(u)\log(e+u),\qquad u\ge0.
\]
\end{lemma}

\begin{proof} Write $\eta(t)=t/\log(e+t)$. By differentiation, $\eta$ is a strictly increasing homeomorphism of
$[0,\infty)$ onto itself, and hence so is $\Theta$.

For $t>0$ and $0<s\le1$, the inequality $e+t\le (e+st)/s$ gives
\[
  \frac{\eta(st)}{\eta(t)}   =s\frac{\log(e+t)}{\log(e+st)}  \le s\left(1+\log\frac1s\right).
\]
Since $\eta$ is increasing and $\Phi$ is of lower type $p$, it follows that
\[
  \frac{\Theta(st)}{\Theta(t)}   \lesssim  \left(\frac{\eta(st)}{\eta(t)}\right)^p
  \le s^p\left(1+\log\frac1s\right)^p  \lesssim s^q
\]
for every $0<q<p$.

Also, the expression
\[
  \frac{\Theta(t)}{t}  =\frac{\Phi(\eta(t))}{\eta(t)}   \cdot\frac1{\log(e+t)}
\]
is a product of two positive nonincreasing functions. Thus $\Theta\in\mathcal L_q$ for every $0<q<p$.

In general, the conclusion does not hold for $q=p$. Indeed, if $\Phi(t)=t^p$, then the lower-type $p$
condition for $\Theta$ would imply
\[
  0<\Theta(1)\lesssim t^{-p}\Theta(t)   =\frac1{\log^p(e+t)},\qquad t\ge1,
\]
which is impossible as $t\to\infty$.

For the inverse-function estimate, use the lower-type $p/2$ estimate and the monotonicity of $\Theta(t)/t$ to obtain
\[
  t^{p/2}\lesssim\Theta(t)\lesssim t,   \qquad t\ge1.
\]
It follows that
\[  \log(e+\Theta(t))\asymp\log(e+t),  \qquad t\ge1.\]
The same equivalence holds for $0\le t\le1$, since both logarithmic terms are bounded above and below
by positive constants. Thus
\[  \log(e+\Theta(t))\asymp\log(e+t),   \qquad t\ge0.\]
Setting $u=\Theta(t)$, we obtain
\[  \Theta^{-1}(u)  =\Phi^{-1}(u)\log(e+t)  \asymp\Phi^{-1}(u)\log(e+u),\]
as desired.
\end{proof}

\subsection{Radial weights and kernel estimates}\label{pre:geometry}

Let $\mathbb T=\partial\mathbb D$ and let $\dd\sigma(e^{i\vartheta})=\frac{\dd\vartheta}{2\pi}$ be the normalized arc-length measure on $\mathbb T$. In polar coordinates $z=r\xi$, where $0\le r<1$ and $\xi\in\mathbb T$, we have $\omega(z)\dd A(z)=v(r)\dd r\dd\sigma(\xi)$ with $v(r)=2r\omega(r)$. Thus the radial tail mass $V$ defined in \eqref{eq:radial-mass} satisfies
\[
V(r)=\int_r^1 v(t)\dd t,\qquad V(0)=\int_\mathbb D\omega\dd A.
\]
For a Borel measurable function $f$ on $\mathbb D$ and $s>0$, set
\[
M_s(r,f)=\left(\int_{\mathbb T}|f(r\xi)|^s\dd\sigma(\xi)\right)^{\frac1s}.
\]
By polar integration,
\[\|f\|_{s,\omega}^s=\int_0^1 M_s(r,f)^s v(r)\dd r.\]

\phantomsection\label{def:radial-factor}
We introduce an auxiliary measure $\nu$ and, for each integer $L\ge2$, a radial factor $w_L$ by
\[
\dd\nu(z)=\frac{m_\omega(z)}{(1-|z|)^2}\dd A(z)=\frac{V(|z|)}{1-|z|}\dd A(z),\qquad
w_L(z)=\frac{(1-|z|^2)^L}{(L-1)m_\omega(z)}.
\]
For a radial function $h$, we write $h(r)$ for its value at points satisfying $|z|=r$. All pairings below are taken with respect to $\omega\dd A$.

We recall two estimates from
\cite[Lemmas~A(ii)--(iii) and~B, p.~7]{dongEmbeddingTheoremsWeighted2025}. By homogeneity, the normalization $\int_\mathbb D\omega\dd A=1$ used there is unnecessary.

\begin{lemma}
\label{pre:external-radial-powers}
Let $\omega\in\mathcal D$. There exist exponents $\alpha,\beta>0$, depending only on $\omega$, such that
\[
\left(\frac{1-s}{1-r}\right)^\beta
\lesssim\frac{\widehat\omega(s)}{\widehat\omega(r)}
\lesssim\left(\frac{1-s}{1-r}\right)^\alpha
\qquad(0\le r\le s<1).
\]
Moreover, there exists $\eta_0=\eta_0(\omega)>0$ such that, for each $\eta>\eta_0$,
\[
\int_\mathbb D\frac{\omega(z)}{|1-\overline a z|^{\eta+1}}\dd A(z)
\asymp\frac{\widehat\omega(|a|)}{(1-|a|)^\eta}
\qquad(a\in\mathbb D).
\]
The constants in the tail estimates depend only on $\omega$. The constants in the kernel estimate may also depend on $\eta$, but not on $a$.
\end{lemma} 

\begin{lemma}\label{pre:tail-geometry}
The radial weight $v(z)=v(|z|)$ belongs to $\mathcal D$, and $V(r)\asymp\widehat\omega(r)$ for $0\le r<1$. With $\alpha,\beta$ as in Lemma~\ref{pre:external-radial-powers}, we have
\begin{equation}\label{pre:tail-powers}
\left(\frac{1-s}{1-r}\right)^\beta
\lesssim\frac{V(s)}{V(r)}
\lesssim\left(\frac{1-s}{1-r}\right)^\alpha,
\qquad 0\le r\le s<1.
\end{equation}

There exist an integer $K\ge2$ and constants $0<c<\theta<1$, depending only on $\omega$, such that
\[
cV(r)\le V\!\left(1-\frac{1-r}{K}\right)\le\theta V(r),
\qquad 0\le r<1.
\]
For each integer $j\ge0$, set $r_j=1-K^{-j}$ and $A_j=\{z:r_j\le |z|<r_{j+1}\}$. Then
\[
V(r_j)\le\theta^j V(0),\qquad
\sum_{j\ge0}V(r_j)<\infty,\qquad
\int_{A_j}\omega\dd A\asymp V(r_j),
\]
and
\[
m_\omega(z)\asymp(1-r_j)V(r_j),\qquad z\in A_j.
\]
The annular estimates are uniform in $j$ and $z\in A_j$. The function $r\mapsto m_\omega(r)$ is continuous and strictly decreasing on $[0,1)$, with limit $0$ as $r\uparrow1$.
\end{lemma}

\begin{proof}
For $1/2\le r<1$, we have
\[
 \widehat\omega(r)\le V(r)\le 2\widehat\omega(r),
\]
since $1\le 2t\le2$ for $r\le t<1$. For $0\le r<1/2$, both $V(r)$ and $\widehat\omega(r)$ are bounded below by $\widehat\omega(1/2)>0$ and above by $2\widehat\omega(0)<\infty$. Hence $V\asymp\widehat\omega$ on $[0,1)$. The estimates in \eqref{pre:tail-powers} follow from Lemma~\ref{pre:external-radial-powers}. Taking $s=(1+r)/2$ in the lower estimate gives $$V(r)\lesssim 2^\beta V((1+r)/2),$$ so $v\in\widehat{\mathcal D}$.

For an integer $K\ge2$, put $s=1-(1-r)/K$. By \eqref{pre:tail-powers},
\[
C^{-1}K^{-\beta}\le\frac{V(s)}{V(r)}\le CK^{-\alpha},
\]
where $C\ge1$ depends only on $\omega$. Choose $K$ sufficiently large that $\theta=CK^{-\alpha}<1$, and set $c=\min\{C^{-1}K^{-\beta},\theta/2\}$. Then $cV(r)\le V(s)\le\theta V(r)$ for every $0\le r<1$. The upper estimate gives $v\in\check{\mathcal D}$, and hence $v\in\mathcal D$.

Since $r_0=0$ and $r_{j+1}=1-(1-r_j)/K$, iteration gives $V(r_j)\le\theta^j V(0)$. In particular, $\sum_{j\ge0}V(r_j)<\infty$. Also,
\[
(1-\theta)V(r_j)
\le \int_{A_j}\omega\dd A
= V(r_j)-V(r_{j+1})
\le (1-c)V(r_j).
\]
For $z\in A_j$, we have $(1-r_j)/K\le 1-|z|\le 1-r_j$ and $cV(r_j)\le V(|z|)\le V(r_j)$. Since $m_\omega(z)=(1-|z|)V(|z|)$, the estimate for $m_\omega(z)$ follows.

The function $V$ is continuous, nonincreasing, and strictly positive. For $0\le r<s<1$,
\[
(1-s)V(s)\le(1-s)V(r)<(1-r)V(r).
\]
This shows that $m_\omega(r)=(1-r)V(r)$ is continuous and strictly decreasing. Finally,
\[
0<m_\omega(r)\le(1-r)V(0)
\]
implies that $m_\omega(r)\to0$ as $r\uparrow1$.
\end{proof}

\begin{lemma}\label{pre:auxiliary-measure}
The measure $\nu$ is finite, and $\nu(A_j)\asymp V(r_j)$ uniformly in $j\ge0$.

Fix $\varepsilon\in(0,1)$ and an integer $L\ge2$. For $a\in\mathbb D$, define $D_a=\{z:|z-a|<\varepsilon(1-|a|)\}$. Then
\[ 
\nu(D_a)\asymp m_\omega(a),\qquad  m_\omega(z)\asymp m_\omega(a),\qquad
w_L(z)\asymp w_L(a)\quad(z\in D_a). 
\]
The implicit constants are uniform in $a$ and $z\in D_a$; they may depend on $\omega$ and $\varepsilon$, and additionally on $L$ in the estimate for $w_L$.

Let $\alpha$ be the exponent appearing in the upper bound of \eqref{pre:tail-powers}. For every $0<\delta<\alpha$, the function $z\mapsto(1-|z|)^{-\delta}$ is integrable with respect to both $\omega\dd A$ and $\nu$.
\end{lemma}

\begin{proof}
By Lemma~\ref{pre:tail-geometry}, $1-|z|\asymp 1-r_j$ and $V(|z|)\asymp V(r_j)$ for $z\in A_j$. Hence $\dd\nu/\dd A\asymp V(r_j)/(1-r_j)$ on $A_j$. The normalized area of $A_j$ satisfies
\[
\int_{A_j}\dd A
=r_{j+1}^2-r_j^2
=(r_{j+1}+r_j)(1-K^{-1})(1-r_j)
\asymp 1-r_j.
\]
Here we have used $1/2\le r_1\le r_{j+1}+r_j<2$. It follows that $\nu(A_j)\asymp V(r_j)$, and therefore $\nu(\mathbb D)<\infty$ by the summability of $V(r_j)$.

For $z\in D_a$, the triangle inequality gives $1-|z|\asymp 1-|a|,$ with constants depending only on $\varepsilon$. The tail comparison \eqref{pre:tail-powers} then implies $V(|z|)\asymp V(|a|)$. Consequently,
\[
\frac{\dd\nu}{\dd A}(z)=\frac{V(|z|)}{1-|z|}\asymp\frac{V(|a|)}{1-|a|}=\frac{m_\omega(a)}{(1-|a|)^2}.
\]
Since $\int_{D_a}\dd A=\varepsilon^2(1-|a|)^2$, we obtain $\nu(D_a)\asymp m_\omega(a)$. The same estimates give $m_\omega(z)\asymp m_\omega(a)$ and $1-|z|^2\asymp 1-|a|^2$ for $z\in D_a$. By the definition of $w_L$, we also have $w_L(z)\asymp w_L(a)$.

Let $\eta$ be either $\omega\dd A$ or $\nu$. By Lemma~\ref{pre:tail-geometry} and the preceding estimate, we have $\eta(A_j)\asymp V(r_j)$ in both cases. On $A_j$, $1-|z|\ge K^{-(j+1)}$, while the upper bound in \eqref{pre:tail-powers}, applied with $r=0$ and $s=r_j$, gives $V(r_j)\lesssim V(0)K^{-j\alpha}$. Hence, for $0<\delta<\alpha$,
\begin{align*}
\int_\mathbb D(1-|z|)^{-\delta}\dd\eta(z)&\le \sum_{j\ge0}K^{(j+1)\delta}\eta(A_j)\\
&\lesssim K^\delta V(0)\sum_{j\ge0}K^{-j(\alpha-\delta)}<\infty .
\qedhere
\end{align*}
\end{proof}

For global $\Delta_2$ Young functions and $\omega\in\mathcal D$, Dong, Duan, Guo, and Wang~\cite{dongEmbeddingTheoremsWeighted2025} obtained pointwise estimates and compared modulars and norms for the weights $\omega(r)$ and $\widehat\omega(r)/(1-r)$. We need the following subharmonic and annular estimates.

\begin{lemma}\label{pre:subharmonic}
If $u$ is a nonnegative subharmonic function on $\mathbb D$, then
\[
u(a)\lesssim\frac{1}{m_\omega(a)}\int_\mathbb D u(z)\omega(z)\dd A(z),\qquad a\in\mathbb D.
\]
If $u$ is a nonnegative measurable function on $\mathbb D$ and $M_1(r,u)$ is well defined and nondecreasing in $r$, then for any $\eta_1,\eta_2\in\{\omega\dd A,\nu\}$,
\[
\int_{A_j}u\dd\eta_1\lesssim\int_{A_{j+1}}u\dd\eta_2,\qquad j\ge0.
\]
\end{lemma}

\begin{proof}
Fix $a\in\mathbb D$ and set $s_0=(1+|a|)/2$. For $s_0\le s<1$, Poisson majorization on the disc of radius $s$ gives
\[
u(a)\le\frac{s+|a|}{s-|a|}M_1(s,u)\le\frac{4}{1-|a|}M_1(s,u),
\]
since $s-|a|\ge(1-|a|)/2$ and $s+|a|\le2$.

Integrating against $v(s)\dd s$ over $[s_0,1)$, we obtain
\begin{align*}
u(a)V(s_0)&\le\frac{4}{1-|a|}\int_{s_0}^1 M_1(s,u)v(s)\dd s\\
&\le\frac{4}{1-|a|}\int_\mathbb D u(z)\omega(z)\dd A(z).
\end{align*}
By \eqref{pre:tail-powers}, $V(s_0)\asymp V(|a|)$ because $1-s_0=(1-|a|)/2$. This proves the first estimate.

For the second assertion, Lemmas~\ref{pre:tail-geometry} and~\ref{pre:auxiliary-measure} give
\[
\eta_1(A_j)\asymp V(r_j)\asymp V(r_{j+1})\asymp\eta_2(A_{j+1}).
\]
Since both measures are radial and the circular means are nondecreasing,
\[
\frac{1}{\eta_1(A_j)}\int_{A_j}u\dd\eta_1\le M_1(r_{j+1},u)\le\frac{1}{\eta_2(A_{j+1})}\int_{A_{j+1}}u\dd\eta_2 .
\]
The assertion follows from the comparison of the annular masses.
\end{proof}

For $q>1+\eta_0$, Lemma~\ref{pre:external-radial-powers} with $\eta=q-1$ gives
\begin{equation}\label{pre:scalar-kernel}
\begin{aligned}
\int_\mathbb D\left|\frac{1-|a|^2}{1-\overline a z}\right|^q\omega(z)\dd A(z)
&\asymp (1+|a|)^q(1-|a|)\widehat\omega(|a|)\asymp m_\omega(a),\qquad a\in\mathbb D.
\end{aligned}
\end{equation}
The last equivalence follows from $V\asymp\widehat\omega$ and $1\le1+|a|<2$.

For standard weights on the unit ball, modular and quasi-norm estimates for individual atoms were obtained in~\cite[Lemma~2.7, Remark~2.8, and (2.7), p.~9]{bekolleAtomicDecompositionV1}. For Young functions satisfying $\Delta_2$ and radial weights in $\widehat{\mathcal D}$, Dong et al.\ obtained a uniform norm estimate for a test kernel at a fixed amplitude~\cite[Lemma~11, p.~9]{dongEmbeddingTheoremsWeighted2025}. Using \eqref{pre:scalar-kernel}, we obtain a modular estimate valid for all amplitudes.

\begin{lemma}\label{pre:kernel-test}
Let $\Phi$ be a growth function of lower type $p>0$ and finite upper type. Let $M$ be a positive integer such that $Mp>1+\eta_0$, where $\eta_0$ is the threshold from Lemma~\ref{pre:external-radial-powers}. For $a,z\in\mathbb D$, set $h_a(z)=(1-|a|^2)/(1-\overline a z)$. Then the modular and the Luxemburg gauge satisfy
\[
\begin{aligned}
\int_\mathbb D\Phi\!\left(A|h_a(z)|^M\right)\omega(z)\dd A(z)&\lesssim m_\omega(a)\Phi(A),\qquad A\ge0,\\
\|h_a^M\|_{\Phi,\omega}&\lesssim\frac{1}{\Phi^{-1}\!\left(\frac{1}{m_\omega(a)}\right)}.
\end{aligned}
\]
The implicit constants may depend on $\omega$, $\Phi$, and $M$, but not on $a$ or $A$.
\end{lemma}

\begin{proof}
It suffices to consider $A>0$. Put $t=|h_a(z)|$. Since $|1-\overline a z|\ge 1-|a|$,
\[
0<t\le 1+|a|<2.
\]
We have
\[
\Phi(At^M)\lesssim t^{Mp}\Phi(A).
\]
For $t\le1$, this is the lower-type estimate. For $1<t<2$, the finite upper type of $\Phi$ and monotonicity give $$\Phi(At^M)\le\Phi(2^M A)\lesssim\Phi(A)\le t^{Mp}\Phi(A).$$ Integrating against $\omega\dd A$ and applying \eqref{pre:scalar-kernel} with $q=Mp$, we obtain the modular estimate.

Define
\[
A_a=\Phi^{-1}\!\left(\frac{1}{m_\omega(a)}\right).
\]
Since $m_\omega(a)\Phi(A_a)=1$, the first estimate gives
\[
 \int_\mathbb D\Phi(A_a|h_a|^M)\omega\dd A\lesssim1
\]
uniformly in $a$. Lemma~\ref{pre:modular}(ii) now gives
$\|h_a^M\|_{\Phi,\omega}\lesssim 1/A_a$.
\end{proof}

\subsection{Analytic approximation and Bloch estimates}
\label{sec:pre-analytic}

We prove completeness, continuity of point evaluations,
and polynomial approximation in these spaces. Compact-disc
estimates and dilation approximation in weighted Bergman
spaces are in~\cite[Proposition~2.3(a)--(b)]{cascanteRadicalityVolterra2024}.
For standard weights and $\Phi\in\mathcal U\cup\mathcal L$,
strong convergence of dilations and density of polynomials
are in~\cite[Lemma~2.9 and Corollary~2.10]{bekolleDualityVector2024}.

For $f\in\Holo$ and $0\le\rho<1$, define
$R_\rho f=f_\rho$, where $f_\rho(z)=f(\rho z)$.
For $0<r\le1$, an $r$-norm is an absolutely homogeneous
gauge that vanishes only at zero and satisfies
\[
 \|f+g\|^r\le\|f\|^r+\|g\|^r.
\]

\begin{lemma}\label{pre:topology}
Let $\Phi$ be a growth function with
$0<a_\Phi\le b_\Phi<\infty$, and fix
$0<r<\min\{1,a_\Phi\}$.

\begin{enumerate}
\item[(i)]
On a finite positive measure space $(X,\sigma)$,
the Luxemburg gauge of $L^\Phi(\sigma)$ is equivalent
to a complete $r$-norm. For a countable discrete measure
$\sigma$ with positive point masses, the finitely
supported sequences are dense in $L^\Phi(\sigma)$.

\item[(ii)]
For $\sigma=\omega\dd A$, the space $A_\omega^\Phi$
is complete with respect to this $r$-norm, and the
inclusion $A_\omega^\Phi\hookrightarrow\Holo$ is
continuous when $\Holo$ is endowed with the topology
of locally uniform convergence.

\item[(iii)]
The dilation operators satisfy
\[
 \sup_{0\le\rho<1}
 \|R_\rho:A_\omega^\Phi\to A_\omega^\Phi\|<\infty
\]
and
\[
 \|R_\rho f-f\|_{\Phi,\omega}\longrightarrow0
 \quad(\rho\uparrow1),\qquad f\in A_\omega^\Phi.
\]
If $\Phi$ is convex, then
\[
 \|R_\rho f\|_{\Phi,\omega}\le\|f\|_{\Phi,\omega}.
\]
For each $0\le\rho<1$, the operator $R_\rho$ is compact.
Moreover, the analytic polynomials are dense in
$A_\omega^\Phi$.
\end{enumerate}

For any finite family of growth functions satisfying
the above index conditions, the same exponent $r$
may be chosen, provided
$0<r<\min\{1,\min_i a_{\Phi_i}\}$.
\end{lemma}

\begin{proof} Choose $r<p<a_\Phi$ and set $\chi(t)=\Phi(t^{1/r})$. Following the construction in
\cite[proof of Lemma~2.2.1]{harjulehtoHastoOrlicz2019}, define
\[
 J(t)=\int_0^t  \sup_{0<u\le s}\frac{\chi(u)}{u}\dd s,  \qquad t>0,
\]
and set $J(0)=0$. We have
\[
 \chi\!\left(\frac{t}{2}\right) \le J(t) \le t\sup_{0<u\le t}\frac{\chi(u)}{u} \lesssim\chi(t)
 \lesssim\chi\!\left(\frac{t}{2}\right).
\]
Indeed, the first inequality follows by taking $u=t/2$ in the integral over $[t/2,t]$.
Since $\chi$ is of lower type $p/r>1$,
\[
 \frac{\chi(u)}{u}  \lesssim \left(\frac{u}{t}\right)^{p/r-1} \frac{\chi(t)}{t}, \qquad 0<u\le t.
\]
This gives the required upper bound for the supremum. The last inequality follows from the finite upper
type of $\chi$.

The integrand defining $J$ is positive and nondecreasing on $(0,\infty)$. Thus $J$ is a finite
Young function satisfying
\[
 J(t^r)\asymp\Phi(t),\qquad t\ge0.
\]
Comparing the corresponding modulars and applying Lemma~\ref{pre:modular}(ii), we obtain
\[
 \|g\|_{r,\Phi}  :=\bigl\||g|^r\bigr\|_{L^J(\sigma)}^{1/r} \asymp\|g\|_{L^\Phi(\sigma)}.
\]
Since $0<r<1$, the inequality $|g+h|^r\le |g|^r+|h|^r$ and the lattice property of the Luxemburg norm on $L^J(\sigma)$ give
\[
 \|g+h\|_{r,\Phi}^r  \le\|g\|_{r,\Phi}^r+\|h\|_{r,\Phi}^r.
\]
Hence $\|\cdot\|_{r,\Phi}$ is an $r$-norm.

Suppose now that $\sigma$ is finite. Since
\[
 t^r\lesssim 1+\Phi(t),\qquad t\ge0,
\]
integration with $t=|g|/\lambda$, where $\lambda$ is admissible for $g$, gives the continuous inclusion
$L^\Phi(\sigma)\hookrightarrow L^r(\sigma)$.

Let $(g_n)$ be a Cauchy sequence in $\|\cdot\|_{r,\Phi}$. By completeness of $L^r(\sigma)$,
there is a subsequence $(g_{n_k})$ converging almost everywhere to some $g\in L^r(\sigma)$.
Given $\varepsilon>0$, choose $n_0$ such that
\[
 \|g_n-g_m\|_{r,\Phi}<\varepsilon, \qquad n,m\ge n_0.
\]
For each $n\ge n_0$, Fatou's lemma gives
\[
\begin{aligned}
 \int_X J\!\left( \left|\frac{g_n-g}{\varepsilon}\right|^r \right)\dd\sigma \le \liminf_{k\to\infty}
 \int_X J\!\left( \left|\frac{g_n-g_{n_k}}{\varepsilon}\right|^r \right)\dd\sigma\le1.
\end{aligned}
\]
It follows that $g_n-g\in L^\Phi(\sigma)$ and $\|g_n-g\|_{r,\Phi}\le\varepsilon$ for $n\ge n_0$.
In particular, $g\in L^\Phi(\sigma)$, and $g_n\to g$ in the $r$-norm. This proves completeness.

For a discrete measure with point masses $m_j>0$, let $x\in L^\Phi(\sigma)$. By
Lemma~\ref{pre:modular}(i),
\[
 \sum_{j\ge1}m_j  \Phi\!\left(\frac{|x_j|}{\varepsilon}\right) <\infty
\]
for every $\varepsilon>0$. Consequently,
\[
 \sum_{j>N}m_j \Phi\!\left(\frac{|x_j|}{\varepsilon}\right) \longrightarrow0 \qquad(N\to\infty),
\]
which implies convergence of the truncations in the Luxemburg gauge. See also
\cite[Theorem~8.14(b) and Remark~8.15(1)]{musielakOrliczModular1983}.

For a finite family of growth functions, we choose $r$ below one and all the lower indices, and construct
the corresponding Young function $J$ separately for each growth function.

Applying Lemma~\ref{pre:subharmonic} to the subharmonic
function $|f|^r$ and using the continuous inclusion
$L^\Phi_\omega\hookrightarrow L^r_\omega$, we obtain
\[
\begin{aligned}
 \sup_{|a|\le R}|f(a)|^r
 \lesssim
 \frac{1}{m_\omega(R)}
 \int_\D |f|^r\omega\dd A\lesssim
 \frac{\|f\|_{\Phi,\omega}^r}{m_\omega(R)},
 \qquad 0\le R<1.
\end{aligned}
\]
Here we have used the monotonicity of $m_\omega$.

By this estimate, every Cauchy sequence in $A_\omega^\Phi$ converges locally uniformly to a holomorphic function. On the other hand, part~(i)
gives convergence in $L^\Phi_\omega$ and almost everywhere convergence of a subsequence with respect
to $\omega\dd A$. The measurable limit therefore coincides $\omega\dd A$-almost everywhere with the
locally uniform limit. Hence $A_\omega^\Phi$ is complete. The same estimate also gives the continuity of the inclusion $A_\omega^\Phi\hookrightarrow\Holo$.

Since $J$ is convex and nondecreasing, $J((|f|/\lambda)^r)$ is subharmonic for every
$\lambda>0$. The monotonicity of its circular means gives
\[
 \int_\D J\!\left( \left(\frac{|f_\rho|}{\lambda}\right)^r \right)\omega\dd A \le
 \int_\D J\!\left( \left(\frac{|f|}{\lambda}\right)^r \right)\omega\dd A.
\]
It follows that $\|f_\rho\|_{r,\Phi}\le\|f\|_{r,\Phi}$. By equivalence of the gauges,
\[
 \|f_\rho\|_{\Phi,\omega}  \lesssim\|f\|_{\Phi,\omega},  \qquad 0\le\rho<1,
\]
with a constant independent of $\rho$. If $\Phi$ is convex, the same argument applied to $\Phi(|f|/\lambda)$ gives
$\|f_\rho\|_{\Phi,\omega}\le\|f\|_{\Phi,\omega}$.

To prove strong convergence of the dilations, fix $f\in A_\omega^\Phi$ and $\varepsilon>0$, and set
\[
 U=J\!\left(2(|f|/\varepsilon)^r\right).
\]
Using the inequality $|f_\rho-f|^r\le |f_\rho|^r+|f|^r$, the convexity of $J$, and the monotonicity of the
circular means of the subharmonic function $U$, we obtain
\[
\begin{aligned}
 M_1\!\left(s, J\!\left(\left( \frac{|f_\rho-f|}{\varepsilon} \right)^r\right)\right)
 \le \frac12\bigl(M_1(\rho s,U)+M_1(s,U)\bigr)\le M_1(s,U).
\end{aligned}
\]
For each $0\le s<1$, the left-hand side tends to zero as $\rho\uparrow1$, since $f_\rho\to f$ uniformly
on compact subsets of $\D$.

Moreover,
\[ U\asymp\Phi(2^{1/r}|f|/\varepsilon),\] which is integrable with respect to $\omega\dd A$
by Lemma~\ref{pre:modular}(i). Hence $M_1(s,U)$ is integrable against $v(s)\dd s$.
Dominated convergence and polar integration give
\[
 \int_\D J\!\left( \left(\frac{|f_\rho-f|}{\varepsilon}\right)^r \right)\omega\dd A\longrightarrow0.
\]
Thus $\|f_\rho-f\|_{r,\Phi}\le\varepsilon$ for $\rho$ sufficiently close to one. Since
$\varepsilon>0$ is arbitrary, we conclude that
\[
 \|R_\rho f-f\|_{\Phi,\omega}\longrightarrow0 \qquad(\rho\uparrow1).
\]

It remains to prove compactness of the dilations and density of the analytic polynomials.
Fix $0<\rho<t<1$. If $f(z)=\sum_{n\ge0}f_nz^n$, then Cauchy's formula
and the compact-disc estimate give
\[ |f_n|\le C_t t^{-n}\|f\|_{\Phi,\omega}.\]
Consequently,
\[
 Q_{\rho,N}f(z)=\sum_{n=0}^N\rho^n f_nz^n
\]
defines a bounded finite-rank operator. Since
\[
 \|h\|_{\Phi,\omega}  \le\|1\|_{\Phi,\omega}\|h\|_\infty
\]
for every bounded measurable function $h$, we have
\[
\begin{aligned}
 \|(R_\rho-Q_{\rho,N})f\|_{\Phi,\omega} &\le \|1\|_{\Phi,\omega}       \|(R_\rho-Q_{\rho,N})f\|_\infty\\
 &\le C_t\|1\|_{\Phi,\omega}       \|f\|_{\Phi,\omega}
       \sum_{n>N}\left(\frac{\rho}{t}\right)^n.
\end{aligned}
\]
It follows that
\[
 \|R_\rho-Q_{\rho,N}\|_{\mathrm{op}} \longrightarrow0\qquad(N\to\infty).
\]
Thus $R_\rho$ is compact, being the operator-norm limit of finite-rank operators. For $\rho=0$,
compactness follows from the fact that $R_0$ has rank one.

Finally, given $f\in A_\omega^\Phi$, first choose $\rho$ sufficiently close to one so that $R_\rho f$
approximates $f$ in the Luxemburg gauge, and then approximate $R_\rho f$ by the polynomials
$Q_{\rho,N}f$. By equivalence of the gauges and the $r$-triangle inequality, the analytic polynomials
are dense in $A_\omega^\Phi$.
\end{proof}

Bloch functions are exponentially integrable against both $\omega\dd A$ and $\nu$. For standard weights on
the unit ball this is~\cite[Lemma~4.1, p.~16]{bekolleAtomicDecompositionV1}.

\begin{lemma}\label{pre:bloch-estimate} Let $\omega\in\mathcal D$. There exists a constant
$\varepsilon_\omega>0$, depending only on $\omega$, such that
\[
 \sup_{\|g\|_\Bloch\le1} \int_\D \bigl(e^{\varepsilon_\omega|g|}-1\bigr)\dd\eta \le1
\]
for both $\eta=\omega\dd A$ and $\eta=\nu$. In particular, $\Bloch$ embeds continuously into
$A_\omega^2$.
\end{lemma}

\begin{proof}
Let $g\in\Bloch$ and $r=|z|$. Integrating $g'$ along the radius gives the standard growth estimate
\cite[Lemma~1, p.~295]{xiongNormCompositionBloch2004}
\[
 |g(z)| \le |g(0)| +\frac{\|g\|_\Bloch-|g(0)|}{2} \log\frac{1+r}{1-r}.
\]
Let $\alpha>0$ be the exponent in the upper estimate of \eqref{pre:tail-powers}. If $\|g\|_\Bloch\le1$,
then
\[
\begin{aligned}
 e^{\alpha|g(z)|}  \le e^\alpha \left(\frac{1+r}{1-r}\right)^{\alpha/2}\le e^\alpha 2^{\alpha/2} (1-r)^{-\alpha/2}.
\end{aligned}
\]
By Lemma~\ref{pre:auxiliary-measure} with $\delta=\alpha/2$, the function on the right-hand
side is integrable with respect to both $\omega\dd A$ and $\nu$.

Set $E(t)=e^t-1$. There exists a constant $M_\omega\ge1$ such that
\[
 \sup_{\|g\|_\Bloch\le1}  \int_\D E(\alpha|g|)\dd\eta \le M_\omega
\]
for both choices of $\eta$.

Take $\varepsilon_\omega=\alpha/M_\omega$. Since $E$ is convex and $E(0)=0$,
\[
 E(t/M_\omega)\le\frac{1}{M_\omega}E(t),  \qquad t\ge0.
\]
Hence, for $\|g\|_\Bloch\le1$,
\[
 \int_\D E(\varepsilon_\omega|g|)\dd\eta \le\frac{1}{M_\omega} \int_\D E(\alpha|g|)\dd\eta \le1.
\]
This proves the exponential integrability estimate.

Taking $\eta=\omega\dd A$ and using $t^2/2\le E(t)$ for $t\ge0$, we obtain
\[
 \|g\|_{2,\omega}  \le\frac{\sqrt2}{\varepsilon_\omega}, \qquad \|g\|_\Bloch\le1.
\]
By homogeneity,
\[
 \|g\|_{2,\omega} \le\frac{\sqrt2}{\varepsilon_\omega} \|g\|_\Bloch, \qquad g\in\Bloch.
\]
Thus $\Bloch\hookrightarrow A_\omega^2$ continuously. This embedding also follows from the derivative norm formula of Pel\'aez and R\"atty\"a
\cite[Theorem~5, (1.4)]{pelaezBergmanProjectionInduced2021} with $p=2$ and $k=1$.
\end{proof}

\section{Atomic Decomposition}\label{sec:atoms}

Let $\{a_k\}_{k\ge1}\subset\mathbb D$ be a sequence. We write $\ell^\Phi(m_\omega)$ for the Orlicz sequence space associated with the discrete measure assigning mass $m_\omega(a_k)$ to each index $k$. Thus $d=(d_k)\in\ell^\Phi(m_\omega)$ if and only if
\[
 \sum_{k\ge1}m_\omega(a_k)\Phi\!\left(\frac{|d_k|}{\lambda}\right)<\infty \qquad\text{for some }\lambda>0.
\]
Its Luxemburg gauge is defined by
\[
 \|d\|_{\ell^\Phi(m_\omega)} =\inf\left\{\lambda>0:    \sum_{k\ge1}m_\omega(a_k)\Phi\!\left(\frac{|d_k|}{\lambda}\right)\le1\right\}.
\]
For the representation~\eqref{eq:atomseries}, set \[ d_k=\frac{c_k}{(1-|a_k|^2)^L}.\]
With this normalization, the coefficient gauge in~\eqref{eq:atomnorm} is precisely $\|d\|_{\ell^\Phi(m_\omega)}$, for each fixed representation.

\subsection{Polar rectangles and subdivisions}\label{at:grid}

Fix $K\ge2$ as in Lemma~\ref{pre:tail-geometry} and put $r_j=1-K^{-j}$, $j\ge0$. For some constants $0<c<\theta<1$, we have
\[
cV(r_j)\le V(r_{j+1})\le \theta V(r_j).
\]
Following \cite[(1.4), p.~718]{pelaezAtomicDecompositionCarleson2021}, for $j\ge0$ and $0\le l<K^{j+3}$ we define the polar rectangles $Q_{j,l}$ by
\begin{equation}\label{at:mother-grid}
Q_{j,l}\setminus\{0\}=\left\{re^{i\vartheta}: r>0,\quad r_j\le r<r_{j+1},\quad
\frac{2\pi l}{K^{j+3}}\le\vartheta<\frac{2\pi(l+1)}{K^{j+3}}\right\}.
\end{equation}
Here $\vartheta$ is taken in $[0,2\pi)$. We include the origin in $Q_{0,0}$ only. The resulting rectangles form a partition of $\mathbb D$.

The polar midpoint of $Q_{j,l}$ is
\[
\zeta_{j,l}=\frac{r_j+r_{j+1}}{2}\exp\!\left(\frac{2\pi i\bigl(l+\tfrac12\bigr)}{K^{j+3}}\right).
\]
Since $r_{j+1}-r_j=(1-1/K)(1-r_j)$, the diameter is at least $(1-1/K)(1-r_j)$. Joining two points by a radial segment and a circular arc gives the upper bound $(r_{j+1}-r_j)+2\pi/K^{j+3}$. Consequently,
\[
\operatorname{diam}Q_{j,l}\asymp_K 1-r_j,\qquad\operatorname{dist}(\overline Q_{j,l},\partial\mathbb D)
=1-r_{j+1}=\frac{1-r_j}{K}.
\]

Write $|E|=\int_E\dd A$ for normalized area. By polar integration and the radiality of $\omega$,
\[
\begin{aligned}
|Q_{j,l}|&=\frac{r_{j+1}^2-r_j^2}{K^{j+3}}\asymp_K (1-r_j)^2,\\
\int_{Q_{j,l}}\omega\dd A &=\frac{V(r_j)-V(r_{j+1})}{K^{j+3}} \asymp_{K,\omega}(1-r_j)V(r_j)
\asymp_{K,\omega}m_\omega(\zeta_{j,l}).
\end{aligned}
\]
Here we used $K^{-(j+3)}=K^{-3}(1-r_j)$ and Lemma~\ref{pre:tail-geometry}.

For the sampling and Cauchy estimates below, we use a slight modification of the enlargement in \cite[(3.1), p.~735]{pelaezAtomicDecompositionCarleson2021}. Set $\delta_j=1-r_j=K^{-j}$ and define
\[
\widehat Q_{j,l}=\bigcup_{\substack{i\ge0,\ 0\le h<K^{i+3}\\
\operatorname{dist}(Q_{i,h},Q_{j,l})<\frac{\delta_j}{4K}}}\overline{Q_{i,h}}.
\]
Distances and closures are taken in the Euclidean plane.

If $i\ge j+2$, the distance between the rectangles is at least $r_{j+2}-r_{j+1}=(1-1/K)\delta_j/K$. If $i\le j-2$, it is at least $r_j-r_{j-1}=(K-1)\delta_j$. Both bounds exceed $\delta_j/(4K)$. Thus only layers with $|i-j|\le1$ occur in the union, and
\[
\bigl\{z\in\mathbb C:\operatorname{dist}(z,\overline Q_{j,l})<\tfrac{\delta_j}{4K}\bigr\}
\subset \widehat Q_{j,l}\subset \{z:|z|\le r_{j+2}\}\Subset\mathbb D.
\]
The second inclusion follows from the restriction on $i$. For the first, note that the neighborhood lies in $\mathbb D$, since $\operatorname{dist}(\overline Q_{j,l},\partial\mathbb D)=\delta_j/K$. If $z$ belongs to this neighborhood and $Q_{i,h}$ is the unique rectangle containing $z$, then $\operatorname{dist}(Q_{i,h},Q_{j,l})\le\operatorname{dist}(z,\overline Q_{j,l})<\delta_j/(4K)$. Hence $z\in\widehat Q_{j,l}$.

\begin{figure}[htbp]
 \centering
\begin{tikzpicture}[
  x=1cm,y=1cm,
  every node/.style={inner sep=1pt,font=\small},
  grid edge/.style={draw=black!53,line width=.32pt},
  included/.style={draw=black,line width=.75pt},
  excluded/.style={draw=black,line width=.75pt,dash pattern=on 2pt off 1.6pt},
  guide/.style={draw=black!55,line width=.35pt},
  heading/.style={anchor=west,font=\small\bfseries,inner sep=0pt}]
  \path[use as bounding box] (0,0) rectangle (15.9,5.1);
  \node[heading] at (.04,4.83) {A\quad The first three layers};
  \node[heading] at (5.40,4.83) {B\quad The rectangle $Q_{1,1}$};
  \node[heading] at (10.76,4.83) {C\quad The enlargement $\widehat Q_{1,1}$};

  \begin{scope}[shift={(2.49,2.66)},x=1.83cm,y=1.83cm]
    \fill[black!25] (0,0) -- (0:.5) arc[start angle=0,end angle=45,radius=.5] -- cycle;
    \fill[black!10] (22.5:.5) -- (22.5:.75)
      arc[start angle=22.5,end angle=45,radius=.75] -- (45:.5)
      arc[start angle=45,end angle=22.5,radius=.5] -- cycle;
    \foreach \rin/\rout/\count in {0/.5/8,.5/.75/16,.75/.875/32}{
      \pgfmathtruncatemacro{\lastsector}{\count-1}
      \foreach \ell in {0,...,\lastsector}{
        \draw[grid edge] ({360*\ell/\count}:\rin) -- ({360*\ell/\count}:\rout);
      }
      \draw[grid edge] (0,0) circle[radius=\rout];
    }
    \draw[line width=.58pt] (0,0) circle[radius=1];
    \fill (0,0) circle[radius=1.4pt];
    \node[anchor=north east] at (-.01,.00) {$0$};
    \draw[guide] (33.75:.625) -- (1.00,.60);
    \node[anchor=west,fill=white] at (.98,.60) {$Q_{1,1}$};
  \end{scope}
  \node[align=center] at (2.52,.36) {The darker sector is $Q_{0,0}$.};

  \begin{scope}[shift={(2.35,2.70)},x=7.8cm,y=7.8cm]
    \fill[black!10] (-11.25:.5) -- (-11.25:.75)
      arc[start angle=-11.25,end angle=11.25,radius=.75] -- (11.25:.5)
      arc[start angle=11.25,end angle=-11.25,radius=.5] -- cycle;
    \draw[guide,dotted] (.47,0) -- (1,0);
    \draw[included] (-11.25:.5) arc[start angle=-11.25,end angle=11.25,radius=.5];
    \draw[included] (-11.25:.5) -- (-11.25:.75);
    \draw[excluded] (-11.25:.75) arc[start angle=-11.25,end angle=11.25,radius=.75];
    \draw[excluded] (11.25:.5) -- (11.25:.75);
    \draw[line width=.6pt] (-9:1) arc[start angle=-9,end angle=9,radius=1];
    \node[anchor=south] at (9:1) {$\partial\mathbb D$};
    \fill (.625,0) circle[radius=1.4pt];
    \node[anchor=south] at (.625,.007) {$\zeta_{1,1}$};
    \fill (-11.25:.5) circle[radius=1.45pt];
    \foreach \ang/\rad in {11.25/.5,11.25/.75,-11.25/.75}{
      \draw[fill=white,line width=.55pt] (\ang:\rad) circle[radius=1.45pt];
    }
    \draw[<->,>=stealth,line width=.45pt] (.7505,0) -- (.9995,0)
      node[midway,above=1pt] {$1-r_2$};
    \draw[<->,>=stealth,line width=.45pt] (.5,-.197) -- (.75,-.197)
      node[midway,below=1pt] {$r_2-r_1$};
  \end{scope}
  \draw[included] (5.66,.36) -- (6.04,.36);
  \node[anchor=west] at (6.11,.36) {included};
  \draw[excluded] (7.79,.36) -- (8.17,.36);
  \node[anchor=west] at (8.24,.36) {excluded};

  \begin{scope}[shift={(11.03,2.60)},x=4.48cm,y=4.48cm]
    \def\closedunion{(0,0) -- (-33.75:.75)
      arc[start angle=-33.75,end angle=-22.5,radius=.75] -- (-22.5:.875)
      arc[start angle=-22.5,end angle=22.5,radius=.875] -- (22.5:.75)
      arc[start angle=22.5,end angle=33.75,radius=.75] -- (33.75:.5)
      arc[start angle=33.75,end angle=56.25,radius=.5] -- cycle}
    \fill[black!10] \closedunion;
    \fill[black!30] (-11.25:.5) -- (-11.25:.75)
      arc[start angle=-11.25,end angle=11.25,radius=.75] -- (11.25:.5)
      arc[start angle=11.25,end angle=-11.25,radius=.5] -- cycle;
    \draw[grid edge] (0,0) -- (11.25:.5);
    \draw[grid edge] (-33.75:.5) arc[start angle=-33.75,end angle=33.75,radius=.5];
    \foreach \ang in {-11.25,11.25}{
      \draw[grid edge] (\ang:.5) -- (\ang:.75);
    }
    \draw[grid edge] (-22.5:.75) arc[start angle=-22.5,end angle=22.5,radius=.75];
    \foreach \ang in {-11.25,0,11.25}{
      \draw[grid edge] (\ang:.75) -- (\ang:.875);
    }
    \draw[included] \closedunion;
    \draw[line width=.72pt,dash pattern=on 2pt off 1.35pt]
      (-11.25:.4375) arc[start angle=168.75,end angle=258.75,radius=.0625]
      -- ({.75*cos(-11.25)+.0625*cos(-101.25)},
          {.75*sin(-11.25)+.0625*sin(-101.25)})
      arc[start angle=-101.25,end angle=-11.25,radius=.0625]
      arc[start angle=-11.25,end angle=11.25,radius=.8125]
      arc[start angle=11.25,end angle=101.25,radius=.0625]
      -- ({.5*cos(11.25)+.0625*cos(101.25)},
          {.5*sin(11.25)+.0625*sin(101.25)})
      arc[start angle=101.25,end angle=191.25,radius=.0625]
      arc[start angle=11.25,end angle=-11.25,radius=.4375] -- cycle;
    \fill (0,0) circle[radius=1.15pt];
    \node[anchor=south east] at (.025,.005) {$0$};
    \node[font=\scriptsize,inner sep=0pt] at (.625,0) {$\overline{Q}_{1,1}$};
  \end{scope}
  \draw[line width=.72pt,dash pattern=on 2pt off 1.35pt] (11.23,.36) -- (11.72,.36);
  \node[anchor=west] at (11.80,.36) {$\partial U$};
  \draw[included] (13.13,.36) -- (13.62,.36);
  \node[anchor=west] at (13.70,.36) {$\partial\widehat Q_{1,1}$};
\end{tikzpicture}%
 \caption{Dyadic polar rectangles for $K=2$. (A) Only $Q_{0,0}$ contains the origin. (B) The angular bisector of $Q_{1,1}$ is horizontal; only the filled corner lies in this rectangle. (C) With the same orientation, the dashed curve marks the boundary of the open $1/16$-neighborhood $U$ of $\overline{Q}_{1,1}$. The outer solid curve encloses $\widehat Q_{1,1}$, which is the union of the nine chosen closed rectangles.}
 \label{fig:polar-rectangles}
\end{figure}
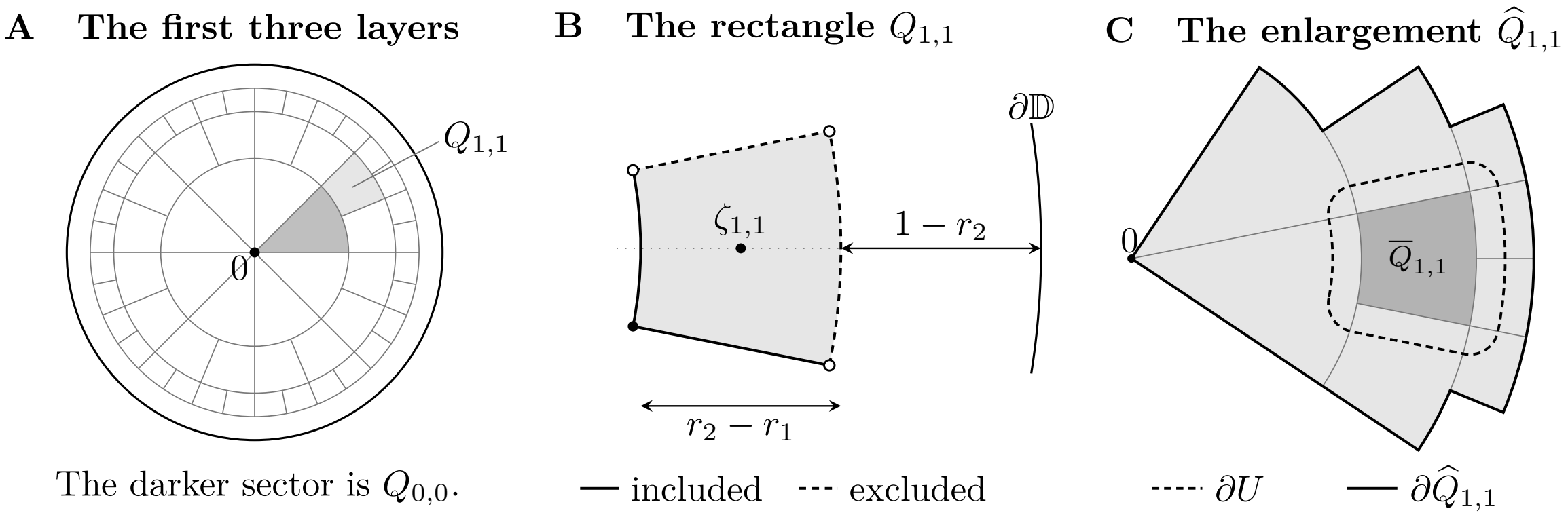

Figure~\ref{fig:polar-rectangles} illustrates the construction for $K=2$ and $Q_{1,1}$.

Each rectangle $Q_{i,h}$ in the union defining $\widehat Q_{j,l}$ satisfies $\delta_i\asymp_K\delta_j$. Its diameter is therefore $O_K(\delta_j)$ and its area is comparable to $\delta_j^2$. By the distance condition, all such rectangles are contained in a disc centered at $\zeta_{j,l}$ of radius $C_K\delta_j$. Since their interiors are pairwise disjoint, the number of rectangles in the union is bounded by a constant depending only on $K$. Conversely, fix $(i,h)$ and consider the pairs $(j,l)$ for which $\overline Q_{i,h}$ is one of the rectangles in the defining union. For these pairs, $\delta_i/K\le\delta_j\le K\delta_i$ and $\operatorname{dist}(Q_{i,h},Q_{j,l})<\delta_i/4$. All the corresponding $Q_{j,l}$ lie in a disc of radius $C'_K\delta_i$ centered at $\zeta_{i,h}$, and their areas are comparable to $\delta_i^2$. The same area argument bounds the number of such pairs by a constant depending only on $K$.

A nonzero point belongs to at most four rectangle closures, since it meets at most two radial layers and at most two angular intervals in each layer. The origin belongs to exactly $K^3$ rectangle closures. Together with the preceding counting argument, this proves that both families $\{\overline Q_{j,l}\}$ and $\{\widehat Q_{j,l}\}$ have bounded overlap, with bounds depending only on $K$.

For each rectangle in the defining union, Lemma~\ref{pre:tail-geometry} gives $V(r_i)\asymp_{K,\omega}V(r_j)$, since $|i-j|\le1$. In particular, \[\int_{Q_{i,h}}\omega\dd A\asymp_{K,\omega}\int_{Q_{j,l}}\omega\dd A,\qquad m_\omega(\zeta_{i,h})\asymp_{K,\omega}m_\omega(\zeta_{j,l}).\]

Fix an integer $H\ge1$. Subdivide each radial and angular interval in \eqref{at:mother-grid} into $H$ equal half-open subintervals. Enumerate the resulting subrectangles as $\{E_k\}_{k\ge1}$ and denote their polar midpoints by $a_k$. Each $Q_{j,l}$ contains $H^2$ subrectangles. As before, the origin is included only in the subrectangle of $Q_{0,0}$ corresponding to the first radial and angular subintervals.

Unlike the equal-area subdivision in \cite[p.~718]{pelaezAtomicDecompositionCarleson2021}, the present subdivision uses equal radial increments. A subrectangle $E_k$ with radial interval $[u,v)$ therefore has normalized area
\[ |E_k|=\int_{E_k}\dd A=\frac{v^2-u^2}{K^{j+3}H}.\]
We use the actual area $|E_k|$ in the sampling map~\eqref{at:analysis}, whereas the sequence space uses the mass $m_\omega(a_k)$. The distinction between these two quantities will be used in the sampling estimates.

For $E_k\subset Q_{j,l}$, Lemma~\ref{pre:tail-geometry} and the radial and angular widths of $E_k$ give
\begin{equation}\label{at:fine-grid}
 \begin{gathered}
  1-|a_k|^2\asymp_K 1-r_j,\qquad   m_\omega(a_k)\asymp_{K,\omega}m_\omega(\zeta_{j,l})     \asymp_{K,\omega}(1-r_j)V(r_j),\\
  \operatorname{diam}E_k\lesssim_K \frac{1-r_j}{H},\qquad  |E_k|\lesssim_K \frac{(1-|a_k|^2)^2}{H^2},\\
  \sum_{E_k\subset Q_{j,l}}|E_k|=|Q_{j,l}|     \asymp_K(1-r_j)^2 .
 \end{gathered}
\end{equation}
All constants are independent of $H$, $j$, $l$, and $k$. Indeed, the radial width of $E_k$ is $(r_{j+1}-r_j)/H$ and its angular width is $2\pi/(K^{j+3}H)$. These give the diameter bound. Also, $v^2-u^2=(v-u)(v+u)\le2(v-u)$, so the area formula yields $|E_k|\lesssim_K(1-r_j)^2/H^2$. The last identity follows from the partition of $Q_{j,l}$. In particular, only an upper bound for the individual areas is asserted; near the origin a uniform lower bound of the same order need not hold.

There are $K^{j+3}H^2$ centers in the $j$-th annulus. Hence
\[
 \begin{aligned}
  \sum_k m_\omega(a_k)   &\asymp_{K,\omega}     H^2\sum_{j\ge0}K^{j+3}(1-r_j)V(r_j)\\
   &=K^3H^2\sum_{j\ge0}V(r_j)<\infty .
 \end{aligned}
\]
The last inequality follows from $V(r_j)\le\theta^jV(0)$. Taking $H=1$ also gives $\sum_{j,l}m_\omega(\zeta_{j,l})<\infty$.

Let $\rho(a,b)=|a-b|/|1-\overline a b|$ be the pseudohyperbolic distance. For $z\in E_k$, \eqref{at:fine-grid} and $|1-\overline{a_k}z|\ge1-|a_k|$ give $\rho(z,a_k)\lesssim_K H^{-1}$. The centers satisfy
\[
 \inf_{k\ne k'}\rho(a_k,a_{k'})\asymp_K H^{-2},\qquad \inf_{\substack{k\ne k'\\ |a_k|,|a_{k'}|\ge r_1}}       \rho(a_k,a_{k'})\asymp_K H^{-1}.
\]

Set $r=|a|$ and $s=|b|$. The identity \[ |1-\overline a b|^2=(1-r^2)(1-s^2)+|a-b|^2\]
shows that, for fixed $r$ and $s$, $\rho(a,b)$ is an increasing function of $|a-b|$. Suppose $r<s$ and $r$ is the radius of a center in layer $j$. Since $s$ is also a center radius, $s-r$ is at least $(r_{j+1}-r_j)/(2H)$. Using $1-rs\le1-r^2\le2(1-r)$, we obtain
\[
 \rho(a,b)\ge\frac{s-r}{1-rs}  \ge\frac{r_{j+1}-r_j}{4H(1-r)}\gtrsim_K H^{-1}.
\]

For centers at the same radius $r$ in layer $j$, the minimum distance is attained by adjacent centers. Writing $d$ for the length of their chord, we have
\[
 d=2r\sin\!\left(\frac{\pi}{K^{j+3}H}\right)   \asymp_K\frac{r(1-r_j)}{H},\qquad \frac{d}{\sqrt{(1-r^2)^2+d^2}}\asymp_K\frac{r}{H} ,
\]
since $1-r^2\asymp_K1-r_j$ and $d\lesssim_K(1-r_j)$. Every center has radius at least $r_1/(2H)$, so the preceding estimates give the lower bound of order $H^{-2}$ for the global separation. Adjacent centers on the innermost circle attain this order. For centers with radii at least $r_1$, the lower bound improves to order $H^{-1}$, and adjacent centers at any fixed radius in layer $1$ give the matching upper bound. Thus the two separation estimates hold. In particular, the sequence of centers is separated for every fixed $H$, including $H=1$.

Exactly $K^3H$ fine subrectangle closures contain the origin, one for each angular subinterval in layer zero. Away from the origin, a point belongs to at most four fine subrectangle closures. Thus the fine closures have bounded overlap for fixed $H$, but the bound is not uniform in $H$ at the origin. The overlap bounds for the mother rectangles and their enlargements depend only on $K$.

\subsection{Power estimates and Orlicz synthesis}
For standard power weights on the unit ball, the atomic decomposition for $\Phi\in\mathcal U$ stated in \cite[Theorem~1.3]{bekolleAtomicDecompositionV1} is reproduced in \cite[Theorem~2.7]{tchoundjaWeakFactorizationHankel2019} under the assumption $\nabla_2$. In the finite Young case of Theorem~\ref{thm:atomsL}(ii), the global $\Delta_2$ condition forces $a_\Phi=1$. At this endpoint we work with $0<p_0<1$ in the lemma below.

\begin{lemma}\label{at:positive-interpolation}
Let $\Phi$ be a growth function, and fix $0<p_0<a_\Phi\le b_\Phi<p_1<\infty$. Let $U$ be a positively homogeneous, subadditive map sending nonnegative measurable functions on $(X,\sigma)$ to $[0,\infty]$-valued measurable functions on $(Y,\tau)$. Suppose that for $i=0,1$ and every nonnegative $g\in L^{p_i}(\sigma)$,
$$
 \|Ug\|_{L^{p_i}(\tau)}\le C_i\|g\|_{L^{p_i}(\sigma)}.
$$
Then for every nonnegative $f\in L^\Phi(\sigma)$ and every $\lambda>0$,
$$
 \int_Y\Phi\!\left(\frac{Uf}{2\lambda}\right)\dd\tau \lesssim \int_X\Phi\!\left(\frac{f}{\lambda}\right)\dd\sigma,\qquad
 \|Uf\|_{L^\Phi(\tau)}\lesssim\|f\|_{L^\Phi(\sigma)}.
$$
The implicit constants depend only on $p_0,p_1,C_0,C_1$ and the type parameters and constants associated with $\Phi$.
\end{lemma}

\begin{proof}
We use the Marcinkiewicz distribution-function argument. By positive homogeneity, it suffices to verify the modular estimate for $\lambda=1$. Since $f\in L^\Phi(\sigma)$, the finite upper-type property together with Lemma~\ref{pre:modular}(i) gives $\int_X\Phi(f)\dd\sigma<\infty$. Choose a lower-type exponent $p\in(p_0,a_\Phi)$ and an upper-type exponent $q\in(b_\Phi,p_1)$ for $\Phi$. For $t>0$, applying the lower-type estimate on $\{f>t\}$ and the upper-type estimate on $\{f\le t\}$ yields
$$
 \int_{\{f>t\}}f^{p_0}\dd\sigma \lesssim \frac{t^{p_0}}{\Phi(t)}\int_X\Phi(f)\dd\sigma,\qquad
 \int_{\{f\le t\}}f^{p_1}\dd\sigma \lesssim \frac{t^{p_1}}{\Phi(t)}\int_X\Phi(f)\dd\sigma.
$$

Let $\mathbf1_E$ denote the indicator function of $E$, and decompose $f=f\mathbf1_{\{f>t\}}+f\mathbf1_{\{f\le t\}}$. Subadditivity ensures that if $Uf>2t$, then at least one of the two pieces satisfies $U(f\mathbf1_{\{\cdot\}})>t$. Combining Chebyshev's inequality with the two endpoint bounds,
$$
 \tau\{Uf>2t\}\le C_0^{p_0}t^{-p_0}\int_{\{f>t\}}f^{p_0}\dd\sigma +C_1^{p_1}t^{-p_1}\int_{\{f\le t\}}f^{p_1}\dd\sigma .
$$

The modular bound for $f$ and the distribution estimate for $Uf$ imply that their positive superlevel sets have finite measure. In particular, $\{f>0\}$ and $\{Uf>0\}$ are $\sigma$-finite and $\tau$-finite, respectively. Integrating against the Lebesgue--Stieltjes measure $\dd\Phi(t)$ and applying Tonelli's theorem on these sets gives
\begin{align*}
 \int_Y\Phi\!\left(\frac{Uf}{2}\right)\dd\tau &=\int_0^\infty\tau\{Uf>2t\}\dd\Phi(t)\\
 &\lesssim\int_{\{f>0\}} \left(f^{p_0}\int_0^f t^{-p_0}\dd\Phi(t)      +f^{p_1}\int_f^\infty t^{-p_1}\dd\Phi(t)\right)\dd\sigma.
\end{align*}

The lower-type condition with exponent $p$ gives $t^{-p_0}\Phi(t)\to0$ as $t\downarrow0$, while the upper-type condition with exponent $q$ gives $t^{-p_1}\Phi(t)\to0$ as $t\to\infty$. Stieltjes integration by parts, together with the type estimates, shows for $u>0$ that
$$
 \begin{aligned}
  \int_0^u t^{-p_0}\dd\Phi(t)   &\lesssim \left(1+\frac{p_0}{p-p_0}\right)u^{-p_0}\Phi(u),\\
  \int_u^\infty t^{-p_1}\dd\Phi(t)   &\lesssim \frac{p_1}{p_1-q}u^{-p_1}\Phi(u).
 \end{aligned}
$$
Setting $u=f$ on $\{f>0\}$ bounds the integrand by a constant multiple of $\Phi(f)$. Replacing $f$ by $f/\lambda$ recovers the modular inequality at an arbitrary scale.

If $\lambda$ is admissible for $f$, then the modular of $Uf$ evaluated at $2\lambda$ is uniformly bounded. Lemma~\ref{pre:modular}(ii) then yields $\|Uf\|_{L^\Phi(\tau)}\lesssim 2\lambda$. Taking the infimum over all such admissible $\lambda$ establishes the Luxemburg norm estimate.
\end{proof}

Given an integer $M\ge2$ and a finitely supported complex sequence $d=(d_k)$, define
$$
 T_Md(z)=\sum_k d_k   \left(\frac{1-|a_k|^2}{1-\overline{a_k}z}\right)^M .
$$
We estimate sums of kernel moduli first at the polar midpoints $\zeta_{j,l}$ and then at the subdivision centers $a_k$. The fine-grid estimate gives the two endpoint bounds required by Lemma~\ref{at:positive-interpolation} in the proof of Lemma~\ref{at:synthesis}; the bound at $\zeta_{j,l}$ also controls the discretization error in Lemma~\ref{at:discretization}.

\begin{lemma}\label{ext:positive-power} Let $\omega\in\mathcal D$, let $0<s<\infty$, and let
$\{\zeta_{j,l}\}$ be the separated sequence of polar midpoints associated with the rectangles in~\eqref{at:mother-grid}. Take $\beta$ from
\eqref{pre:tail-powers}. Since $v\in\mathcal D$ by
Lemma~\ref{pre:tail-geometry},
\cite[Lemma~A(iii)]{pelaezAtomicDecompositionCarleson2021} provides a $\gamma>0$ such that
$$
 \int_0^r\left(\frac{1-r}{1-u}\right)^\gamma v(u)\dd u  \lesssim V(r),\qquad 0\le r<1.
$$
For every integer $M>1+(1+\beta+\gamma)/s$ and every finitely supported complex family $(d_{j,l})$,
\begin{equation}\label{at:positive-power}
 \int_\D\left(\sum_{j,l}|d_{j,l}|   \left|\frac{1-|\zeta_{j,l}|^2}{1-\overline{\zeta_{j,l}}z}\right|^M
   \right)^s\omega(z)\dd A(z)  \lesssim \sum_{j,l}m_\omega(\zeta_{j,l})|d_{j,l}|^s .
\end{equation}
The implicit constant depends only on $s,M,\omega$ and the fixed grid.
\end{lemma}

\begin{proof} The estimate is a positive-kernel version of the synthesis estimate in the proof of \cite[Theorem~1, Cases~1.1 and~2.1]{pelaezAtomicDecompositionCarleson2021}, with both mixed-norm exponents equal to $s$. For completeness, we give a direct argument using the tail bounds and the mother grid. This also makes clear why cancellation between the kernels is not needed.

Write $\delta_j=1-r_j$, $\delta=1-|z|$, and
\[
 k_{j,l}(z)=\left|\frac{1-|\zeta_{j,l}|^2}{1-\overline{\zeta_{j,l}}z}\right|.
\]
If $z=|z|e^{i\vartheta}$ and $\vartheta_{j,l}=\arg\zeta_{j,l}$, let $d(\vartheta,\vartheta_{j,l})$ denote the shorter angular distance in $[0,\pi]$. Then
\[
 |1-\overline{\zeta_{j,l}}z| \asymp_K \delta_j+\delta+d(\vartheta,\vartheta_{j,l}).
\]
Indeed, $1-|\zeta_{j,l}|\asymp_K\delta_j$, and the identity
$|1-xe^{i\theta}|^2=(1-x)^2+4x\sin^2(\theta/2)$ gives this comparison when $x=|\zeta_{j,l}||z|\ge1/2$. If $x<1/2$, both sides are bounded above and below by positive constants. At $z=0$, any choice of argument gives the same comparison. Since the angular spacing of the midpoints in layer $j$ is $2\pi K^{-j-3}\asymp_K\delta_j$, summing the elementary bound over these equally spaced angles gives, for every $A>1$,
\begin{equation}\label{at:positive-angular-sum}
 \sum_l k_{j,l}(z)^A \lesssim_{K,A}\left(\frac{\delta_j}{\delta_j+\delta}\right)^{A-1}.
\end{equation}
Writing $D=\delta_j+\delta$, the sum of $(D+d(\vartheta,\vartheta_{j,l}))^{-A}$ is at most a constant times
\[
 D^{-A}+\delta_j^{-1}\int_0^\infty(D+x)^{-A}\dd x \lesssim_A \delta_j^{-1}D^{1-A}.
\]
Multiplying by $\delta_j^A$ proves \eqref{at:positive-angular-sum}. Integrating the same pointwise comparison in the angular variable gives
\begin{equation}\label{at:positive-angular-integral}
 \int_{\mathbb T}k_{j,l}(r\xi)^q\dd\sigma(\xi) \lesssim_{K,q}\delta_j^q(\delta_j+1-r)^{1-q}, \qquad q>1,
\end{equation}
where $\sigma$ is normalized arc length.

A weighted integral estimate follows. If $q>1+\beta$ and $0\le u<\alpha$, where $\alpha,\beta$ are as in \eqref{pre:tail-powers}, then
\begin{equation}\label{at:positive-weighted-kernel}
 \int_\D k_{j,l}(z)^q       \left(\frac{\delta_j}{1-|z|}\right)^u\omega(z)\dd A(z)
 \lesssim_{K,q,u,\omega} \delta_jV(r_j) \asymp_{K,\omega}m_\omega(\zeta_{j,l}).
\end{equation}
To prove this, integrate \eqref{at:positive-angular-integral} against $v(r)\dd r$ on the annuli $A_i$. On $A_i$, one has $1-r\asymp_K\delta_i$ and $\int_{r_i}^{r_{i+1}}v(r)\dd r\asymp V(r_i)$. For $i\ge j$, the contribution is bounded by a constant times
\[
 \delta_j\left(\frac{\delta_j}{\delta_i}\right)^u V(r_i) \lesssim \delta_jV(r_j)       \left(\frac{\delta_i}{\delta_j}\right)^{\alpha-u}.
\]
For $i<j$, the contribution is bounded by a constant times
\[
 \delta_j^q\delta_i^{1-q} \left(\frac{\delta_j}{\delta_i}\right)^u V(r_i) \lesssim \delta_jV(r_j)
       \left(\frac{\delta_j}{\delta_i}\right)^{q-1+u-\beta}.
\]
Both series are geometric and summable under the stated conditions. This proves \eqref{at:positive-weighted-kernel}.

If $0<s\le1$, subadditivity of the $s$-th power and \eqref{at:positive-weighted-kernel} with $q=Ms$ and $u=0$ yield
\eqref{at:positive-power}; the stated order condition implies $Ms>1+\beta$.

If $s>1$, choose $A>1$ and $\varepsilon>0$ sufficiently small that
\[
 \varepsilon<A-1,\qquad u=\varepsilon(s-1)<\alpha,\qquad q=sM-(s-1)A>1+\beta.
\]
Such a choice is possible because $sM-(s-1)>1+\beta$. By
\eqref{at:positive-angular-sum},
\[ \sum_{j,l}k_{j,l}(z)^A\left(\frac{\delta}{\delta_j}\right)^\varepsilon
 \lesssim \sum_{\delta_j\ge\delta}\left(\frac{\delta}{\delta_j}\right)^\varepsilon
 +\sum_{\delta_j<\delta}      \left(\frac{\delta_j}{\delta}\right)^{A-1-\varepsilon}
 \lesssim1.
\]
H\"older's inequality for a finite sum therefore gives
\[
 \begin{aligned}
 \left(\sum_{j,l}|d_{j,l}|k_{j,l}(z)^M\right)^s
 &\le
 \left(\sum_{j,l}k_{j,l}(z)^A
                \left(\frac{\delta}{\delta_j}\right)^\varepsilon\right)^{s-1}\cdot\sum_{j,l}|d_{j,l}|^s k_{j,l}(z)^q
                \left(\frac{\delta_j}{\delta}\right)^u\\
 &\lesssim\sum_{j,l}|d_{j,l}|^s k_{j,l}(z)^q
                \left(\frac{\delta_j}{\delta}\right)^u.
 \end{aligned}
\]
Integrating and applying \eqref{at:positive-weighted-kernel} proves
\eqref{at:positive-power}. All these estimates are on the mother grid,
so their constants do not involve the subsequent subdivision parameter $H$.
\end{proof}

\noindent\emph{Fine-grid consequence.}
Fix $Q_{j,l}$ and set $\delta_j=1-r_j$. For every $w\in\overline Q_{j,l}$, we have $1-|w|^2\asymp_K\delta_j$. For $z\in\D$, both $|1-\overline w z|$ and $|1-\overline{\zeta_{j,l}}z|$ are at least $\delta_j/K$, and their difference satisfies $|w-\zeta_{j,l}||z|\lesssim_K\delta_j$. They are therefore uniformly comparable in $w$ and $z$. Taking $w=a_k$ for $E_k\subset Q_{j,l}$,
$$
 \left|\frac{1-|a_k|^2}{1-\overline{a_k}z}\right|^M \asymp_{K,M}
 \left|\frac{1-|\zeta_{j,l}|^2}{1-\overline{\zeta_{j,l}}z}\right|^M .
$$

For a finitely supported sequence $d$, define $D_{j,l}=\sum_{E_k\subset Q_{j,l}}|d_k|$. If $0<s\le1$, subadditivity gives $$D_{j,l}^s\le\sum_{E_k\subset Q_{j,l}}|d_k|^s.$$ If $s>1$, Hölder's inequality introduces the extra factor $(H^2)^{s-1}$, since each rectangle contains $H^2$ subrectangles. Applying~\eqref{at:positive-power} to $(D_{j,l})$ and using the mass comparison in~\eqref{at:fine-grid},
$$
 \begin{aligned}
  \int_\D\left(\sum_k|d_k|   \left|\frac{1-|a_k|^2}{1-\overline{a_k}z}\right|^M   \right)^s\omega(z)\dd A(z)
  &\lesssim \sum_{j,l}m_\omega(\zeta_{j,l})D_{j,l}^{s}\\
  &\lesssim H^{2\max\{s-1,0\}}\sum_k m_\omega(a_k)|d_k|^s ,
 \end{aligned}
$$
with implicit constants independent of $H$.

\begin{lemma}\label{at:synthesis}
Let $\Phi$ be a growth function. Choose $0<p_0<\min\{1,a_\Phi\}$ and $b_\Phi<p_1<\infty$. Let $M$ be an integer satisfying the order condition from Lemma~\ref{ext:positive-power} both at $p_0$ and at $p_1$. For every complex sequence $d=(d_k)$ and every $\lambda>0$,
$$
 \int_\D\Phi\!\left(\frac{1}{2\lambda}\sum_k   |d_k|\left|\frac{1-|a_k|^2}{1-\overline{a_k}z}\right|^M\right)   \omega(z)\dd A(z)
 \lesssim \sum_k m_\omega(a_k)\Phi\!\left(\frac{|d_k|}{\lambda}\right).
$$
The sum of kernel moduli and either side may equal $+\infty$; we adopt the convention $\Phi(+\infty)=+\infty$.

If $d\in\ell^\Phi(m_\omega)$, the series defining $T_Md$ converges absolutely and uniformly on each compact subset of $\D$, and converges unconditionally in $A_\omega^\Phi$. Its sum satisfies
$$
 \|T_Md\|_{\Phi,\omega}\lesssim\|d\|_{\ell^\Phi(m_\omega)}.
$$
For the subdivision centers $a_k$, the constants may depend on $H$. The same conclusions hold for the polar midpoints $\zeta_{j,l}$, with point masses $m_\omega(\zeta_{j,l})$ and constants independent of $H$.
\end{lemma}

\begin{proof} Write $m_k=m_\omega(a_k)$ and $K_k(z)=((1-|a_k|^2)/(1-\overline{a_k}z))^M$. We first estimate the nonnegative sum $G_d=\sum_k|d_k||K_k|$. On a finite index set $F$ with associated point masses $m_k$, define $U_Fx=\sum_{k\in F}x_k|K_k|$ for $x_k\ge0$. This map is additive and homogeneous of degree one. The subdivision estimate following Lemma~\ref{ext:positive-power} yields the $L^{p_0}$ and $L^{p_1}$ bounds for $U_F$ with respect to the measure $\omega\dd A$ on $\D$, with constants independent of $F$. For the polar midpoints $\zeta_{j,l}$ with masses $m_\omega(\zeta_{j,l})$, Lemma~\ref{ext:positive-power} gives these bounds directly, with constants independent of $H$. Any subsequent dependence on $H$ for the subdivision centers comes from the subdivision comparison step.

For any complex sequence $d$, the vector $(|d_k|)_{k\in F}$ belongs to the Orlicz sequence space supported on $F$. Therefore Lemma~\ref{at:positive-interpolation} gives, for every $\lambda>0$,
$$
 \int_\D \Phi\!\left(\frac{\sum_{k\in F}|d_k||K_k(z)|}{2\lambda}\right)                \omega(z)\dd A(z)
 \le C\sum_{k\in F}m_k\Phi\!\left(\frac{|d_k|}{\lambda}\right).
$$
Take $F=\{1,\ldots,N\}$ and let $N\to\infty$. Since $\Phi$ is continuous and increasing, monotone convergence yields the claimed modular estimate.

Now suppose $d\in\ell^\Phi(m_\omega)$. At any scale $\lambda$ admissible for $d$, the modular of $G_d$ at $2\lambda$ is bounded above by $C$. In particular, $G_d$ is finite $\omega\dd A$-almost everywhere. By Lemma~\ref{pre:modular}(ii), $2B\lambda$ is admissible for $G_d$, where $B$ depends only on $C$ and the lower-type constant. Taking the infimum over admissible $\lambda$,
$$
 \|G_d\|_{\Phi,\omega}\le 2B\|d\|_{\ell^\Phi(m_\omega)}.
$$

To obtain convergence on compact subsets, pick a point $w\in\D$ such that $G_d(w)<\infty$; such a point exists because $\omega\dd A$ assigns positive mass to some set. For $0<R<1$, the estimates $|1-\overline{a_k}z|\ge 1-R$ for $|z|\le R$ and $|1-\overline{a_k}w|\le2$ give
$$
 \sum_k\sup_{|z|\le R}|d_kK_k(z)| \le \left(\frac{2}{1-R}\right)^M G_d(w)<\infty .
$$
The series for $T_Md$ thus converges absolutely and uniformly on every compact subdisc, its sum is analytic, and $|T_Md|\le G_d$ gives the asserted norm bound.

It remains to verify unconditional convergence in $A_\omega^\Phi$. For an index set $E$, write $d\mathbf1_E$ for the sequence obtained by setting $d_k=0$ outside $E$. Given $\varepsilon>0$, Lemma~\ref{pre:modular}(i) guarantees $\sum_k m_k\Phi(|d_k|/\varepsilon)<\infty$. For all sufficiently large $N$, the tail sum over $k>N$ is at most one. If a finite set $F$ contains $\{1,\ldots,N\}$, then its complement $F^c$ is contained in $\{k>N\}$, so $\varepsilon$ is admissible for $d\mathbf1_{F^c}$. By local absolute convergence, the remainder equals the sum over $F^c$. Applying the gauge estimate already proved,
$$
 \left\|T_Md-\sum_{k\in F}d_kK_k\right\|_{\Phi,\omega} \le \|G_{d\mathbf1_{F^c}}\|_{\Phi,\omega}
 \le 2B\|d\mathbf1_{F^c}\|_{\ell^\Phi(m_\omega)} \le 2B\varepsilon .
$$
This inequality holds for every such $F$, so the series converges unconditionally.
\end{proof}

\subsection{Sampling, discretization, and reconstruction}\label{at:compatible}

\begin{lemma}\label{at:sampling} Let $\Phi$ be a growth function with $0<a_\Phi\le b_\Phi<\infty$.
For every $f\in A_\omega^\Phi$ and $\lambda>0$,
\begin{equation}\label{at:mother-sampling}
 \sum_{j,l}m_\omega(\zeta_{j,l})    \Phi\!\left(\frac{\sup_{\widehat Q_{j,l}}|f|}{\lambda}\right)
 \lesssim \int_\D\Phi\!\left(\frac{|f|}{\lambda}\right)\omega\dd A.
\end{equation}
The constant depends only on $\Phi$, $\omega$, and the fixed polar rectangles, not on $H$.

For each integer $L\ge2$, define the sampling operator $A_L$ by
\begin{equation}\label{at:analysis}
 (A_Lf)_k=\frac{(L-1)|E_k|}{(1-|a_k|^2)^2}f(a_k).
\end{equation}
Then for every $f\in A_\omega^\Phi$ and $\lambda>0$,
\begin{equation}\label{at:fine-sampling}
 \sum_k m_\omega(a_k)\Phi\!\left(\frac{|(A_Lf)_k|}{\lambda}\right) \lesssim_{L,H}\int_\D\Phi\!\left(\frac{|f|}{\lambda}\right)\omega\dd A.
\end{equation}
In particular, $$\|A_Lf\|_{\ell^\Phi(m_\omega)}\lesssim_{L,H}\|f\|_{\Phi,\omega}.$$
For a fixed finite family of growth functions satisfying $0<a_\Phi\le b_\Phi<\infty$, each estimate holds uniformly over the family.
\end{lemma}

\begin{proof}
Fix $f\in A_\omega^\Phi$, $\lambda>0$, and $0<r<\min\{1,a_\Phi\}$. The proof of Lemma~\ref{pre:topology}(i) gives a finite Young function $J$ such that $J(t^r)\asymp\Phi(t)$. Set $u=J((|f|/\lambda)^r)$. Then $u\asymp\Phi(|f|/\lambda)$, and $u$ is nonnegative and subharmonic because $(|f|/\lambda)^r$ is subharmonic and $J$ is convex and nondecreasing.

We use the area submean argument in the proof of \cite[Lemma~4, p.~736]{pelaezAtomicDecompositionCarleson2021}. Write $\delta_j=1-r_j=K^{-j}$. Let $B_{j,l}$ be the disc of radius $\delta_j/(8K)$ centered at a point where $u$ attains its maximum on $\overline Q_{j,l}$. By Section~\ref{at:grid}, $B_{j,l}\subset\widehat Q_{j,l}$; hence the discs inherit the bounded overlap of the enlarged rectangles. For fixed $j$ they lie in the annulus $r_{\max\{0,j-1\}}\le |z|\le r_{j+2}$, of radial width $O_K(\delta_j)$. The area submean inequality and the monotonicity of $M_1(s,u)$ give
$$
 \begin{aligned}
  \sum_l\sup_{\overline Q_{j,l}}u  &\lesssim_K \delta_j^{-2}    \int_{r_{\max\{0,j-1\}}\le |z|\le r_{j+2}}u(z)\dd A(z)\\
  &\lesssim_K K^j M_1(r_{j+2},u).
 \end{aligned}
$$

The rectangles in $\widehat Q_{j,l}$ belong to layers $|i-j|\le1$. By Section~\ref{at:grid}, each $\overline Q_{i,h}$ occurs in at most $C_K$ of the defining unions. Bounding each enlarged supremum by the sum of the constituent suprema and summing over $l$, we obtain 
$$
 \sum_l\sup_{\widehat Q_{j,l}}u \lesssim_K \sum_{i=\max\{0,j-1\}}^{j+1}\sum_h\sup_{\overline Q_{i,h}}u
 \lesssim_K K^j M_1(r_{j+3},u).
$$
The last step uses the preceding layer estimate and $i+2\le j+3$.

Three applications of the lower tail bound in Lemma~\ref{pre:tail-geometry} and one application of the upper bound give
$$
 V(r_j)\le c^{-3}V(r_{j+3}) \le \frac{c^{-3}}{1-\theta}\int_{r_{j+3}}^{r_{j+4}}v(s)\dd s .
$$
By \eqref{at:fine-grid}, $m_\omega(\zeta_{j,l})\asymp K^{-j}V(r_j)$. On each interval $[r_{j+3},r_{j+4})$, $M_1(r_{j+3},u)\le M_1(s,u)$. Since these intervals are disjoint,
$$
 \begin{aligned}
  \sum_{j,l}m_\omega(\zeta_{j,l})\sup_{\widehat Q_{j,l}}u  &\lesssim\sum_j V(r_j)M_1(r_{j+3},u)\\
  &\lesssim\int_0^1 M_1(s,u)v(s)\dd s   =\int_\D u\omega\dd A .
 \end{aligned}
$$
Because $\Phi$ is increasing and $u\asymp\Phi(|f|/\lambda)$, this proves~\eqref{at:mother-sampling} independently of $H$.

For $E_k\subset Q_{j,l}$, \eqref{at:fine-grid} bounds the multiplier in~\eqref{at:analysis} by $\tau_H=B_L/H^2$, where $B_L$ depends only on $K,L$. It also gives $m_\omega(a_k)\asymp_{K,\omega}m_\omega(\zeta_{j,l})$. Choose a lower type $0<p<a_\Phi$ and an upper type $q>b_\Phi$. Using lower type for $\tau_H\le1$ and upper type for $\tau_H\ge1$ gives $$\Phi(\tau_H t)\lesssim\max\{\tau_H^p,\tau_H^q\}\Phi(t).$$ Since $|f(a_k)|\le\sup_{\widehat Q_{j,l}}|f|$ and each rectangle contains $H^2$ subrectangles, we obtain
$$
 \sum_k m_\omega(a_k)\Phi\!\left(\frac{|(A_Lf)_k|}{\lambda}\right) \lesssim H^2\max\{\tau_H^p,\tau_H^q\}
 \sum_{j,l}m_\omega(\zeta_{j,l})    \Phi\!\left(\frac{\sup_{\widehat Q_{j,l}}|f|}{\lambda}\right).
$$
Now~\eqref{at:mother-sampling} gives~\eqref{at:fine-sampling}. At each scale $\lambda$ admissible for $f$, the discrete modular of $A_Lf$ is bounded by a constant independent of both $f$ and $\lambda$. Applying Lemma~\ref{pre:modular}(ii) and taking the infimum over these scales gives the Luxemburg gauge estimate. For a fixed finite family, take the maximum of the constants in each estimate.
\end{proof}

To compare $f$ with the atomic sum formed from the coefficients in~\eqref{at:analysis}, we start with an integral representation of $f$. On each $E_k$, we approximate the integral by $|E_k|$ times the value of the integrand at $a_k$.

\begin{lemma} \label{ext:standard-reproduction} Let $\omega\in\mathcal D$, let $0<s<\infty$, and fix an integer $L>1+(1+\beta)/s$, where $\beta$ is as in~\eqref{pre:tail-powers}. Every $f\in A_\omega^s$ satisfies
$$
 \int_\D |f(\zeta)|(1-|\zeta|^2)^{L-2}\dd A(\zeta) \lesssim \|f\|_{s,\omega},
$$
with a constant depending only on $\omega,s,L$. Each such $f$ has the absolutely convergent representation
$$
 f(z)=(L-1)\int_\D \frac{f(\zeta)(1-|\zeta|^2)^{L-2}}{(1-\overline\zeta z)^L} \dd A(\zeta),\qquad z\in\D.
$$
\end{lemma}

\begin{proof} For the embedding, apply \cite[Lemma~5]{pelaezAtomicDecompositionCarleson2021}
with $p=q=s$ and radial density $v(r)=2r\omega(r)$, whose tail is $V$. Equivalently, Lemma~\ref{pre:subharmonic} applied to $|f|^s$ and the
lower bound in \eqref{pre:tail-powers} give
$$
 |f(\zeta)|\lesssim \|f\|_{s,\omega}                     (1-|\zeta|)^{-(1+\beta)/s}.
$$
The radial integral after multiplication by $(1-|\zeta|^2)^{L-2}$ is finite because $L-2-(1+\beta)/s>-1$.

For integers $L\ge2$ and $n\ge0$, the normalized weight has moments
$$
 (L-1)\int_\D |\zeta|^{2n}(1-|\zeta|^2)^{L-2}\dd A(\zeta)  =\frac{(L-1)!n!}{(n+L-1)!} =\binom{n+L-1}{n}^{-1}.
$$
For fixed $z\in\D$, the binomial series for $(1-\overline\zeta z)^{-L}$ converges uniformly in $\zeta\in\D$; hence the embedding justifies termwise integration. If $f(z)=\sum_{n\ge0}f_nz^n$, the mean of $f(\zeta)\overline\zeta^{n}$ on $|\zeta|=r$ is $f_n r^{2n}$. The radial moment above cancels the $n$th binomial coefficient, so the integral sums to $\sum_{n\ge0}f_nz^n=f(z)$.
\end{proof}

\begin{lemma}\label{at:discretization}
Let $\Phi$ be a growth function with $0<a_\Phi\le b_\Phi<\infty$. Choose $p_0,p_1$ as in Lemma~\ref{at:synthesis} and fix an integer $L$ satisfying the order condition in Lemma~\ref{ext:positive-power} for $s=p_0,p_1$. For each integer $H\ge1$, use the corresponding subdivision in Section~\ref{at:grid} and set
\begin{equation}\label{at:reconstruction}
 S=T_LA_L,
\end{equation}
with $A_L$ from~\eqref{at:analysis}. We suppress the dependence of $A_L$, $T_L$, and $S$ on $H$. For every $f\in A_\omega^\Phi$
and $\lambda>0$,
\begin{equation}\label{at:error-modular}
 \int_\D\Phi\!\left(\frac{H|f-Sf|}{2C_L\lambda}\right)\omega\dd A
 \lesssim \int_\D\Phi\!\left(\frac{|f|}{\lambda}\right)\omega\dd A.
\end{equation}
In particular,
\begin{equation}\label{at:error-norm}
 \|(I-S)f\|_{\Phi,\omega}\le \frac{D_\Phi}{H}\|f\|_{\Phi,\omega}.
\end{equation}
The constant $C_L$ depends only on $K,L$. The modular constant and $D_\Phi$ may also depend on $\omega,\Phi$ and the chosen endpoints. These constants are independent of $H,f,\lambda$.
\end{lemma}

\begin{proof}
Since $p_0<a_\Phi$, we have $t^{p_0}\lesssim1+\Phi(t)$. For a scale $\lambda_0$ admissible for $f$, integrate this inequality with $t=|f|/\lambda_0$ against the finite measure $\omega\dd A$ to obtain $f\in A_\omega^{p_0}$. Since $p_0<p_1$, the order bound in Lemma~\ref{ext:positive-power} at $p_0$ also suffices at $p_1$. Since $\gamma>0$, this gives $L>1+(1+\beta)/p_0$, as required by Lemma~\ref{ext:standard-reproduction}. For fixed $z\in\D$, write
$$
 G_z(\zeta)=\frac{f(\zeta)(1-|\zeta|^2)^{L-2}}{(1-\overline\zeta z)^L}.
$$
By Lemma~\ref{ext:standard-reproduction}, $f(z)=(L-1)\int_\D G_z\dd A$, with absolute convergence. By Lemma~\ref{at:sampling}, $A_Lf\in\ell^\Phi(m_\omega)$. Lemma~\ref{at:synthesis} therefore yields the absolutely convergent expansion $$Sf(z)=(L-1)\sum_k|E_k|G_z(a_k).$$ Subtracting cell by cell yields
$$
 (I-S)f(z)=(L-1)\sum_k\int_{E_k}      \bigl(G_z(\zeta)-G_z(a_k)\bigr)\dd A(\zeta).
$$

Fix $Q_{j,l}$ and write $\delta_j=1-r_j$. For $\zeta\in\overline Q_{j,l}$, the disc centered at $\zeta$ of radius $\delta_j/(8K)$ lies in $\widehat Q_{j,l}$. By Cauchy's estimate, $|f'(\zeta)|\lesssim_K\delta_j^{-1}\sup_{\widehat Q_{j,l}}|f|$. On $\overline Q_{j,l}$, $1-|\zeta|^2\asymp_K\delta_j$. The comparison following Lemma~\ref{ext:positive-power} gives $|1-\overline\zeta z|\asymp_K|1-\overline{\zeta_{j,l}}z|$. Differentiating $(1-\overline\zeta z)^{-L}$ in either real coordinate of $\zeta$ introduces a factor of modulus $L|z|/|1-\overline\zeta z|\lesssim_{K,L}\delta_j^{-1}$. Since $$\bigl|\nabla_\zeta(1-|\zeta|^2)^{L-2}\bigr| \lesssim_{K,L}\delta_j^{L-3},$$ the product rule and the bound for $f'$ give
$$
 |\nabla_\zeta G_z(\zeta)|\lesssim_{K,L} \frac{\delta_j^{L-3}\sup_{\widehat Q_{j,l}}|f|}      {|1-\overline{\zeta_{j,l}}z|^L}.
$$
For $E_k\subset Q_{j,l}$, join $\zeta\in E_k$ to $a_k$ inside $\overline E_k$ by a radial segment and a circular arc of total length $O_K(\delta_j/H)$. Along this path, $|G_z(\zeta)-G_z(a_k)|$ is at most the path length times the supremum of $|\nabla_\zeta G_z|$. Integrating over each $E_k$ and summing within $Q_{j,l}$ gives
$$
 \begin{aligned}
 \sum_{E_k\subset Q_{j,l}}\int_{E_k}|G_z(\zeta)-G_z(a_k)|\dd A(\zeta) &\lesssim_{K,L}
 \frac{\delta_j^{L-3}\sup_{\widehat Q_{j,l}}|f|}      {|1-\overline{\zeta_{j,l}}z|^L}
      \frac{\delta_j}{H}\sum_{E_k\subset Q_{j,l}}|E_k|\\
 &\lesssim_{K,L}\frac{\sup_{\widehat Q_{j,l}}|f|}{H}  \left|\frac{1-|\zeta_{j,l}|^2}{1-\overline{\zeta_{j,l}}z}\right|^L .
 \end{aligned}
$$
The last inequality uses $$\sum_{E_k\subset Q_{j,l}}|E_k|=|Q_{j,l}|\asymp_K\delta_j^2$$ from~\eqref{at:fine-grid} and $1-|\zeta_{j,l}|^2\asymp_K\delta_j$. This is the cellwise comparison in~\cite[(3.8)--(3.13)]{pelaezAtomicDecompositionCarleson2021}, adapted to our subrectangles and their actual areas. Summing over the rectangles $Q_{j,l}$ gives
$$
 |(I-S)f(z)|\le\frac{C_L}{H}  \sum_{j,l}\left(\sup_{\widehat Q_{j,l}}|f|\right)  \left|\frac{1-|\zeta_{j,l}|^2}{1-\overline{\zeta_{j,l}}z}\right|^L .
$$

Apply the estimate for the sum of kernel moduli in Lemma~\ref{at:synthesis} at the polar midpoints $\zeta_{j,l}$ with coefficients $\sup_{\widehat Q_{j,l}}|f|$. Then the sampling estimate~\eqref{at:mother-sampling} gives
$$
 \begin{aligned}
 \int_\D\Phi\!\left(\frac{H|(I-S)f|}{2C_L\lambda}\right)\omega\dd A &\lesssim \sum_{j,l}m_\omega(\zeta_{j,l})
      \Phi\!\left(\frac{\sup_{\widehat Q_{j,l}}|f|}{\lambda}\right)\\
 &\lesssim \int_\D\Phi\!\left(\frac{|f|}{\lambda}\right)\omega\dd A .
 \end{aligned}
$$
Both bounds in this chain are independent of $H$. If $\lambda$ is admissible for $f$, \eqref{at:error-modular} bounds the modular of $(I-S)f$ at scale $2C_L\lambda/H$ by a fixed constant. Lemma~\ref{pre:modular}(ii) then gives $$\|(I-S)f\|_{\Phi,\omega}\le D_\Phi\lambda/H.$$ Taking the infimum over these scales proves \eqref{at:error-norm}.
\end{proof}

The samples $A_Lf$ reconstruct $Sf$. By~\eqref{at:error-norm}, a single subdivision makes $S$ invertible on every space in a prescribed finite family. Sampling $S^{-1}f$ then yields coefficients for $f$.

\begin{lemma}\label{at:retraction}
Fix $\omega\in\mathcal D$ and a finite family of growth functions $\Phi_1,\ldots,\Phi_N$ with $0<a_{\Phi_i}\le b_{\Phi_i}<\infty$. For every sufficiently large integer $L$, there is an integer $H\ge1$ such that the corresponding centers $a_k$ admit a linear coefficient map
$$
 R:\sum_{i=1}^N A_\omega^{\Phi_i}   \longrightarrow \sum_{i=1}^N\ell^{\Phi_i}(m_\omega),
$$
where both sums are algebraic. For every $i$ and every $f\in A_\omega^{\Phi_i}$, we have $Rf\in\ell^{\Phi_i}(m_\omega)$ and
$$
 T_LRf=f,\qquad \|Rf\|_{\ell^{\Phi_i}(m_\omega)}\lesssim\|f\|_{\Phi_i,\omega}.
$$
At these centers, Lemma~\ref{at:synthesis} gives bounded synthesis for each $\Phi_i$. For every $d\in\ell^{\Phi_i}(m_\omega)$, the series for $T_Ld$ converges unconditionally in the Luxemburg gauge of $A_\omega^{\Phi_i}$ and absolutely and uniformly on compact subsets of $\D$. For each fixed $H$, the total coefficient mass $\sum_km_\omega(a_k)$ is finite.
\end{lemma}

\begin{proof} Choose
$$
 0<p_0<r<\min\{1,a_{\Phi_1},\ldots,a_{\Phi_N}\}, \qquad \max_i b_{\Phi_i}<p_1<\infty.
$$
Fix any integer $L$ satisfying the order condition in Lemma~\ref{ext:positive-power} at these endpoints. Then Lemmas~\ref{at:synthesis} and~\ref{at:discretization} apply to every $\Phi_i$. For each subdivision, let $S=T_LA_L$ as in~\eqref{at:reconstruction}. Passing from the Luxemburg gauge in~\eqref{at:error-norm} to the equivalent complete $r$-norm of Lemma~\ref{pre:topology}(ii) gives
$$
 \|(I-S)f\|_{r,\Phi_i}\le\frac{C_i}{H}\|f\|_{r,\Phi_i},  \qquad f\in A_\omega^{\Phi_i}.
$$
Fix $0<\delta<1$. Since both the discretization constants and the constants of norm equivalence are independent of $H$, any integer $H$ with $\max_iC_i/H\le\delta$ makes $I-S$ a contraction in each of the $r$-norms. Fix one such subdivision.

For a decomposition $f=\sum_i f_i$ with $f_i\in A_\omega^{\Phi_i}$, the coordinate formula \eqref{at:analysis} gives $A_L f=\sum_i A_L f_i$. By Lemmas~\ref{at:sampling} and~\ref{at:synthesis}, the series for each $T_L A_Lf_i$ converges absolutely and uniformly on compact subsets. Summing the finitely many series term by term gives the series with coefficients $A_Lf$. Its sum depends only on $f$. Thus $S$ is linear on the algebraic sum and restricts to $T_LA_L$ on each $A_\omega^{\Phi_i}$.

Let $$U_M=\sum_{n=0}^M(I-S)^n$$ be the $M$th partial sum of the Neumann series. For $f\in A_\omega^{\Phi_i}$ and $M'>M$, the $r$-triangle inequality gives
$$
 \|U_{M'}f-U_Mf\|_{r,\Phi_i}^r \le \|f\|_{r,\Phi_i}^r\sum_{n>M}\delta^{nr}.
$$
Completeness gives convergence of $U_Mf$ in $A_\omega^{\Phi_i}$. Summing the geometric bound from $n=0$ gives
$$
 \sup_M\|U_Mf\|_{r,\Phi_i}^r \le \frac{\|f\|_{r,\Phi_i}^r}{1-\delta^r},
$$
so the resulting limit operator is bounded. The identity
$$
 SU_M=U_MS=I-(I-S)^{M+1}
$$
gives the two inverse identities on $A_\omega^{\Phi_i}$, because $S$ is bounded there and $(I-S)^{M+1}f\to0$ in its $r$-norm. Denote this inverse by $S_i^{-1}$.

To combine these inverses, suppose that $f_i\in A_\omega^{\Phi_i}$ and $\sum_i f_i=0$. Since $U_M$ is a polynomial in the common operator $S$, we have
$$
 \sum_i U_M f_i=U_M\!\left(\sum_i f_i\right)=0 .
$$
By Lemma~\ref{pre:topology}(ii), $U_M f_i$ converges locally uniformly to $S_i^{-1}f_i$ for each $i$. Passing to the limit in the finite sum gives $\sum_i S_i^{-1}f_i=0$. Applying this to the difference of two decompositions shows that $$S^{-1}(\sum_i f_i)=\sum_i S_i^{-1}f_i$$ is well defined and linear on the algebraic sum. Set $R=A_LS^{-1}$. For $f\in A_\omega^{\Phi_i}$, the identity $S=T_LA_L$, Lemma~\ref{at:sampling}, and the boundedness of $S_i^{-1}$ in the equivalent Luxemburg gauge give
$$
 \begin{aligned}
 T_LRf &= SS_i^{-1}f=f,\\
 \|Rf\|_{\ell^{\Phi_i}(m_\omega)} &\lesssim \|S_i^{-1}f\|_{\Phi_i,\omega} \lesssim \|f\|_{\Phi_i,\omega}.
 \end{aligned}
$$
The synthesis assertions follow from Lemma~\ref{at:synthesis}. We showed finiteness of the total coefficient mass after \eqref{at:fine-grid}.
\end{proof}

If $t\mapsto t^2$ is included in the family of Lemma~\ref{at:retraction}, the restrictions of the coefficient map $R$ to $A_\omega^{\Phi_i}$ and $A_\omega^2$ agree on their intersection for each $i$.

\begin{proof}[Proof of Theorem~\ref{thm:atomsL}] For $\Phi\in\mathcal L_p$, the definition gives lower type $p$; since $\Phi(t)/t$ is nonincreasing, $\Phi$ also has upper type one. For a finite Young function, convexity gives lower type one, and global $\Delta_2$ gives finite upper type. Comparing the type bounds for dilations $s\ge1$ gives $a_\Phi\le b_\Phi$, and hence $0<a_\Phi\le b_\Phi<\infty$ in both cases.

Apply Lemma~\ref{at:retraction} to the one-element family $\{\Phi\}$ to fix $L$, the centers $a_k$, and $R$. Given coefficients $c_k$, set $d_k=c_k/(1-|a_k|^2)^L$. The $k$th term in~\eqref{eq:atomseries} then satisfies
$$
 \frac{c_k}{(1-\overline{a_k}z)^L} = d_k\left(\frac{1-|a_k|^2}{1-\overline{a_k}z}\right)^L .
$$
By finite upper type and Lemma~\ref{pre:modular}(i), the coefficient modular is finite at scale one whenever it is finite at some positive scale. Hence~\eqref{eq:atommod} is equivalent to $d\in\ell^\Phi(m_\omega)$.

For any such $d$, Lemma~\ref{at:synthesis} gives a sum $T_Ld\in A_\omega^\Phi$ with $\|T_Ld\|_{\Phi,\omega}\lesssim\|d\|_{\ell^\Phi(m_\omega)}$. The series converges unconditionally in the Luxemburg gauge and absolutely and uniformly on compact subsets of $\D$.

Conversely, if $f\in A_\omega^\Phi$, then $d=Rf$ lies in $\ell^\Phi(m_\omega)$ and $T_Ld=f$. Taking $c_k=(1-|a_k|^2)^Ld_k$ yields~\eqref{eq:atomseries} and~\eqref{eq:atommod}, with both modes of convergence. The synthesis bound for all representations, together with the bound for $R$, gives 
$$
 \|f\|_{\Phi,\omega}\lesssim \inf_{\substack{d\in\ell^\Phi(m_\omega)\\T_Ld=f}}
        \|d\|_{\ell^\Phi(m_\omega)} \le\|Rf\|_{\ell^\Phi(m_\omega)}\lesssim\|f\|_{\Phi,\omega}.
$$
Each sequence gauge is the infimum of its admissible scales. With $L$ and the centers fixed, the infimum over all $d$ with $T_Ld=f$ is the infimum of the scales admissible for at least one representation; this is precisely~\eqref{eq:atomnorm}.
\end{proof}

\section{Weak Factorization}\label{sec:weak-factorization}

Throughout this section, let $\omega\in\mathcal D$. We consider both factors within weighted Bergman–Orlicz spaces. If the growth function is a finite Young function, the weak product norm is equivalent to the Luxemburg norm by~\eqref{wf:convex-cost}. For growth functions of lower class, we use the representation given in Theorem~\ref{thm:intro-wf}(ii). The identity~\eqref{wf:lower-gauge} characterizes $\|f\|_{\Phi,\omega}$ in terms of the scales for which some representation obeys the modular bound.

For logarithmically modified growth, we select a representation containing one Bloch factor at each specified admissible scale. At that scale, the chosen factors satisfy both~\eqref{eq:Blochcost} and~\eqref{eq:Blochmod}.

\subsection{Weak factorizations with two weighted Bergman--Orlicz factors}\label{wf:convex}

In \eqref{eq:intro-inverses} and \eqref{wf:inverse-lower}, let $c_0>0$ and $c_1<\infty$ denote, respectively, a lower bound and an upper bound for the ratio
$$ \frac{\Phi_1^{-1}(u)\Phi_2^{-1}(u)}{\Gamma^{-1}(u)},\qquad u>0.$$

\emph{Young product growth.} The weak product $A_\omega^{\Phi_1}\odot A_\omega^{\Phi_2}$ consists of all pointwise sums $f=\sum_k g_kh_k$ on $\mathbb D$, where $g_k\in A_\omega^{\Phi_1}$ and $h_k\in A_\omega^{\Phi_2}$, such that $$\sum_k\|g_k\|_{\Phi_1,\omega}\|h_k\|_{\Phi_2,\omega}<\infty.$$ The weak-product norm $\|f\|_\odot$ is defined as the infimum of this sum over all such representations. Tchoundja and Zhao~\cite[p.~3]{tchoundjaWeakFactorizationHankel2019} defined their weak product by taking the completion of finite sums of products. Under the hypotheses of the theorem below, restricting the infimum to finite representations yields the same norm on these finite sums; moreover, their completion is isometric to $A_\omega^{\Phi_1}\odot A_\omega^{\Phi_2}$.

\begin{theorem}\label{thm:intro-factorization} Let $\omega\in\mathcal D$, and let $\Gamma,\Phi_1,\Phi_2$ be finite Young functions satisfying the global $\Delta_2$ condition. Suppose that
\begin{equation}\label{eq:intro-inverses}
 \Phi_1^{-1}(u)\Phi_2^{-1}(u)\asymp\Gamma^{-1}(u),  \qquad u\ge0.
\end{equation}
Then $A_\omega^\Gamma=A_\omega^{\Phi_1}\odot A_\omega^{\Phi_2}$, with equivalent norms. Taking the infimum over representations in the definition of the weak product gives
\begin{equation}\label{wf:convex-cost}
 \|f\|_{\Gamma,\omega}\asymp \inf_{f=\sum_k g_kh_k}\sum_k       \|g_k\|_{\Phi_1,\omega}\|h_k\|_{\Phi_2,\omega}.
\end{equation}
Every $f\in A_\omega^\Gamma$ admits such a representation, with unconditional convergence in $A_\omega^\Gamma$. By Lemma~\ref{pre:strict-factors}, each $\Phi_i$ has lower-type exponent strictly greater than one and satisfies $\nabla_2$.
\end{theorem}

\begin{proof}[Proof of Theorem~\ref{thm:intro-factorization}] We begin with the norm of a product. Lemma~\ref{pre:inverse-holder} together with the upper bound in \eqref{eq:intro-inverses} gives
$$
 \|gh\|_{\Gamma,\omega} \le 2c_1\|g\|_{\Phi_1,\omega}\|h\|_{\Phi_2,\omega}.
$$
Since $\Gamma$ is convex, Lemma~\ref{pre:topology}(ii) implies that $A_\omega^\Gamma$ is a Banach space. It follows that every series appearing in the definition of the weak product converges absolutely in $A_\omega^\Gamma$, hence unconditionally. The embedding given in Lemma~\ref{pre:topology}(ii) identifies the norm limit with the pointwise sum. Passing to the infimum yields $\|f\|_{\Gamma,\omega}\le2c_1\|f\|_\odot$.

To establish the reverse inequality $\|f\|_\odot\lesssim\|f\|_{\Gamma,\omega}$, we construct a weak factorization for each $f\in A_\omega^\Gamma$. Choose common type exponents for $\Gamma$, $\Phi_1$, and $\Phi_2$ as in Lemma~\ref{at:retraction}. Next pick integers $M_i$ above the synthesis threshold for $\Phi_i$, $i=1,2$, so that $L=M_1+M_2$ satisfies the common synthesis and discretization thresholds from Lemmas~\ref{at:synthesis} and~\ref{at:discretization}. With these orders fixed, select the subdivision $H$, the centers $a_k$, and the right inverse $R$ according to Lemma~\ref{at:retraction}. Given $f\in A_\omega^\Gamma$, set $d=Rf$, so that $T_Ld=f$.

Fix $\lambda>\|d\|_{\ell^\Gamma(m_\omega)}$ and define
$$ u_k=\Gamma\!\left(\frac{|d_k|}{\lambda}\right).$$
Then $\sum_k m_\omega(a_k)u_k\le1$. If $d_k\ne0$, set
$$ x_k=\sqrt\lambda\Phi_1^{-1}(u_k),\qquad y_k=\frac{d_k}{x_k}.$$
If $d_k=0$, set $x_k=y_k=0$, so that $x_ky_k=d_k$. When $d_k\ne0$, the lower bound in \eqref{eq:intro-inverses} gives
$$
 \frac{c_0|y_k|}{\sqrt{\lambda}} =\frac{c_0\Gamma^{-1}(u_k)}{\Phi_1^{-1}(u_k)} \le \Phi_2^{-1}(u_k).
$$
The inequality $c_0|y_k|/\sqrt{\lambda}\le\Phi_2^{-1}(u_k)$ also holds trivially when $d_k=0$, since both sides vanish. For $x=(x_k)$ scaled by $\sqrt{\lambda}$ and $y=(y_k)$ scaled by $c_0^{-1}\sqrt{\lambda}$, each modular sum is bounded by $\sum_k m_\omega(a_k)u_k$. Consequently, $\|x\|_{\ell^{\Phi_1}(m_\omega)}\le\sqrt{\lambda}$ and $\|y\|_{\ell^{\Phi_2}(m_\omega)}\le c_0^{-1}\sqrt{\lambda}$.

We use Rademacher averaging to isolate the diagonal terms, following the argument of Janson, Peetre, and Rochberg~\cite[proof of Corollary~8.2]{jansonPeetreRochberg1987}. For a related application of Rademacher functions combined with Khinchine's inequality, see Luecking~\cite[proof of Theorem~1]{lueckingEmbeddingTheoremsSpaces1993}.

Let $\varepsilon_k(t)=(-1)^{\lfloor 2^kt\rfloor}$, $k\ge1$, denote the Rademacher functions on $[0,1)$. Write $$\psi_k(z)=h_{a_k}(z)=(1-|a_k|^2)/(1-\overline{a_k}z).$$ For a finite set $F\subset\mathbb N$, define
$$
 g(t,z)=\sum_{j\in F}\varepsilon_j(t)x_j\psi_j(z)^{M_1}, \qquad h(t,z)=\sum_{k\in F}\varepsilon_k(t)y_k\psi_k(z)^{M_2}.
$$
By orthogonality,
$$
 \begin{aligned}
 \int_0^1 g(t,z)h(t,z)\dd t
 &=\sum_{j,k\in F}x_jy_k\psi_j(z)^{M_1}\psi_k(z)^{M_2}   \underbrace{\int_0^1\varepsilon_j(t)\varepsilon_k(t)\dd t}_{=\delta_{jk}}\\
 &=\sum_{k\in F}x_ky_k\psi_k(z)^{M_1+M_2}\\
 &=\sum_{k\in F}d_k\psi_k(z)^L=T_L(d\mathbf1_F)(z).
 \end{aligned}
$$
Choose a finite dyadic partition $\mathcal I_F$ of $[0,1)$ such that each $\varepsilon_k$, $k\in F$, is constant on every interval $I\in\mathcal I_F$. For $t\in I$, write $g_I=g(t,\cdot)$ and $h_I=h(t,\cdot)$. Then
$$
 T_L(d\mathbf1_F) =\sum_{I\in\mathcal I_F}\int_I g(t,\cdot)h(t,\cdot)\dd t =\sum_{I\in\mathcal I_F}(|I|g_I)h_I.
$$
Since $|\varepsilon_k(t)|=1$, Lemma~\ref{at:synthesis} yields, uniformly in $F$,
$$
 \begin{aligned}
 \sum_{I\in\mathcal I_F}|I|\|g_I\|_{\Phi_1,\omega}\|h_I\|_{\Phi_2,\omega} &=\int_0^1\|g(t,\cdot)\|_{\Phi_1,\omega}
            \|h(t,\cdot)\|_{\Phi_2,\omega}\dd t\\
 &\le C\|x\mathbf1_F\|_{\ell^{\Phi_1}(m_\omega)}        \|y\mathbf1_F\|_{\ell^{\Phi_2}(m_\omega)}.
 \end{aligned}
$$

The tails of $x$ and $y$ converge to zero in norm by Lemma~\ref{pre:topology}(i), so we may select finite initial segments $F_j\uparrow\mathbb N$ satisfying
$$
 \|x\mathbf1_{F_j^c}\|_{\ell^{\Phi_1}(m_\omega)} \|y\mathbf1_{F_j^c}\|_{\ell^{\Phi_2}(m_\omega)} \le\lambda 2^{-j},\qquad j\ge1.
$$
Set $F_0=\varnothing$. For each block $B_j=F_j\setminus F_{j-1}$, the finite representation produces pairs $(|I|g_I,h_I)$, $I\in\mathcal I_{B_j}$. Enumerate these pairs in block order as $(g_n,h_n)$. Since $B_j\subset F_{j-1}^c$,
$$
 \begin{aligned}
 \sum_n\|g_n\|_{\Phi_1,\omega}\|h_n\|_{\Phi_2,\omega}
 &\le C\sum_{j\ge1}    \|x\mathbf1_{B_j}\|_{\ell^{\Phi_1}(m_\omega)}    \|y\mathbf1_{B_j}\|_{\ell^{\Phi_2}(m_\omega)}\\
 &\le C\lambda\left(c_0^{-1}+\sum_{j\ge2}2^{1-j}\right) \lesssim\lambda.
 \end{aligned}
$$
The product estimate implies absolute convergence of $\sum_n g_nh_n$ in $A_\omega^\Gamma$. By Lemma~\ref{at:synthesis}, the partial sums over the first $j$ blocks satisfy
$$
 \sum_{\ell=1}^j T_L(d\mathbf1_{B_\ell}) =T_L(d\mathbf1_{F_j})\longrightarrow T_Ld=f \quad\text{in }A_\omega^\Gamma.
$$
Thus $\sum_n g_nh_n=f$, with locally uniform convergence by Lemma~\ref{pre:topology}(ii), and $\|f\|_\odot\lesssim\lambda$. Letting $\lambda\downarrow\|Rf\|_{\ell^\Gamma(m_\omega)}$ and using the boundedness of $R$, we obtain $\|f\|_\odot\lesssim\|f\|_{\Gamma,\omega}$, which completes the proof of \eqref{wf:convex-cost}.

Now consider finite sums of products. For such an $f$, let $\|f\|_{\mathrm{fin}}$ denote the infimum in \eqref{wf:convex-cost} restricted to finite representations. Fix $0<\rho<1$ and take any representation $f=\sum_k g_kh_k$ appearing in the definition of $\|f\|_\odot$. Then
$$
 R_\rho f=\sum_{k\le N}(R_\rho g_k)(R_\rho h_k)+u_{\rho,N}\cdot1, \qquad u_{\rho,N}=R_\rho\Bigl(f-\sum_{k\le N}g_kh_k\Bigr).
$$
By Lemma~\ref{pre:topology}(ii) and the product estimate,
$$
 \|u_{\rho,N}\|_\infty \le C_\rho\sum_{k>N}\|g_k\|_{\Phi_1,\omega}\|h_k\|_{\Phi_2,\omega} \longrightarrow0.
$$
Since the measure $\omega\dd A$ is finite, both factor spaces contain the constant function $1$. Using monotonicity of the Luxemburg norm and contractivity of $R_\rho$ (Lemma~\ref{pre:topology}(iii)),
$$
 \|R_\rho f\|_{\mathrm{fin}} \le\sum_{k\le N}\|g_k\|_{\Phi_1,\omega}\|h_k\|_{\Phi_2,\omega}
   +\|u_{\rho,N}\|_\infty\|1\|_{\Phi_1,\omega}\|1\|_{\Phi_2,\omega}.
$$
For fixed $\rho$, let $N\to\infty$ and take the infimum. This gives $\|R_\rho f\|_{\mathrm{fin}}\le\|f\|_\odot$. Next fix a finite representation of $f$. Applying the identity
$$
 gh-(R_\rho g)(R_\rho h)=(g-R_\rho g)h+(R_\rho g)(h-R_\rho h)
$$
to each term and invoking Lemma~\ref{pre:topology}(iii), we find $\|f-R_\rho f\|_{\mathrm{fin}}\to0$ as $\rho\uparrow1$. Hence $\|f\|_{\mathrm{fin}}\le\|f\|_\odot$. The reverse inequality follows directly from the definition.

Equation \eqref{wf:convex-cost} implies that the weak product is complete. For any representation used in the definition of $\|f\|_\odot$,
$$
 \Bigl\|f-\sum_{k\le N}g_kh_k\Bigr\|_\odot
 \le\sum_{k>N}\|g_k\|_{\Phi_1,\omega}\|h_k\|_{\Phi_2,\omega}\longrightarrow0.
$$
Therefore the finite sums are dense, and their completion with respect to $\|\cdot\|_{\mathrm{fin}}$ is isometric to the weak product.
\end{proof}

Tchoundja and Zhao~\cite[Theorem~1.1]{tchoundjaWeakFactorizationHankel2019} proved weak factorization on the unit ball of $\mathbb C^n$ for the standard weights $(1-\lvert z\rvert^2)^\alpha$, $\alpha>-1$. They assumed that $\Gamma,\Phi_1,\Phi_2\in\mathcal U$, that $\Gamma$ satisfies $\nabla_2$, and that $\Phi_1^{-1}\Phi_2^{-1}=\Gamma^{-1}$. On the unit disc, Theorem~\ref{thm:intro-factorization} permits radial weights $\omega\in\mathcal D$. For finite Young functions $\Gamma,\Phi_1,\Phi_2$ satisfying global $\Delta_2$, the two-sided comparison \eqref{eq:intro-inverses} is sufficient even when $\Gamma$ fails $\nabla_2$.

To see that $\Gamma$ may fail $\nabla_2$, take $\Gamma(t)=t$ or $\Gamma(t)=(1+t)\log(1+t)-t$ and set $$\Phi_1(t)=\Phi_2(t)=\Gamma(t^2).$$ In both cases, $\Phi_i^{-1}(u)=\sqrt{\Gamma^{-1}(u)}$ for $u\ge0$, so the inverse identity holds exactly. In the linear case, $\Gamma^*(s)=0$ for $0\le s\le1$ and $\Gamma^*(s)=+\infty$ for $s>1$. In the logarithmic case, $\Gamma^*(s)=e^s-s-1$ is finite but fails $\Delta_2$ at infinity.

For lower-class product growth associated with $\Phi$, both factors belong to Bergman--Orlicz spaces. One works with the modular sum
$$
 \sum_k\int_\D\Phi\!\left(\frac{|g_kh_k|}{\lambda}\right)\omega\dd A .
$$

\begin{theorem}\label{thm:wfL}
Let $\omega\in\mathcal D$, $\Phi\in\mathcal L_p$ with $0<p\le1$, and $\Phi_1,\Phi_2\in\mathcal L\cup\mathcal U$. Suppose that
\begin{equation}\label{wf:inverse-lower}
 \Phi_1^{-1}(u)\Phi_2^{-1}(u)\asymp\Phi^{-1}(u), \qquad u\ge0.
\end{equation}
For every $f\in A_\omega^\Phi$, there exist $g_k\in A_\omega^{\Phi_1}$ and $h_k\in A_\omega^{\Phi_2}$ such that
$$ f=\sum_k g_kh_k$$
pointwise on $\D$ and
$$
 \sum_k\|g_k\|_{\Phi_1,\omega}\|h_k\|_{\Phi_2,\omega} \lesssim\|f\|_{\Phi,\omega}.
$$
The series converges unconditionally to $f$ in $A_\omega^\Phi$.
The infimum runs over scales for which a representation with $g_k\in A_\omega^{\Phi_1}$ and $h_k\in A_\omega^{\Phi_2}$ satisfies the modular bound:
\begin{equation}\label{wf:lower-gauge}
 \|f\|_{\Phi,\omega}\asymp \inf\left\{\lambda>0:
 \begin{gathered}
   f=\sum_k g_kh_k \quad\text{on }\D,\\
   \displaystyle\sum_k\int_\D   \Phi\!\left(\frac{|g_kh_k|}{\lambda}\right)\omega\dd A\le1
 \end{gathered}\right\}.
\end{equation}
\end{theorem}

The next lemma gives unconditional convergence of $\sum_k u_k$ with a modular bound at scale $\lambda_0$. It is used again in Theorem~\ref{thm:wfBloch}.

\begin{lemma}\label{wf:product-modular} Let $\Phi\in\mathcal L$, and let $(u_k)$ be a sequence of analytic functions on $\D$. Fix $\lambda_0>0$ such that $$\sum_k\int_\D\Phi(|u_k|/\lambda_0)\omega\dd A<\infty.$$ Then $\sum_k u_k$ converges unconditionally in $A_\omega^\Phi$ to a function $f$. The convergence is locally uniform on $\D$, and at the same scale $\lambda_0$,
$$
 \int_\D\Phi\!\left(\frac{|f|}{\lambda_0}\right)\omega\dd A
 \le \sum_k\int_\D\Phi\!\left(\frac{|u_k|}{\lambda_0}\right)\omega\dd A.
$$
\end{lemma}

\begin{proof} Fix $\varepsilon>0$. Since $\Phi$ is increasing and $t\mapsto\Phi(t)/t$ is nonincreasing on $(0,\infty)$,
$$
 \Phi\!\left(\frac{|u_k|}{\varepsilon}\right)
 \le \max\left\{1,\frac{\lambda_0}{\varepsilon}\right\}\Phi\!\left(\frac{|u_k|}{\lambda_0}\right).
$$
Integrating and summing over $k$ yields a finite modular sum at scale $\varepsilon$.

For each finite $F\subset\mathbb N$, set $S_F=\sum_{k\in F}u_k$. If $F$ and $G$ both contain $\{1,\ldots,N\}$, then $S_F-S_G$ involves only the terms indexed by the symmetric difference $F\triangle G$. The triangle inequality together with Lemma~\ref{pre:modular}(iii) gives
$$
 \begin{aligned}
 \int_\D\Phi\!\left(\frac{|S_F-S_G|}{\varepsilon}\right)\omega\dd A
 &\le \sum_{k\in F\triangle G}\int_\D\Phi\!\left(\frac{|u_k|}{\varepsilon}\right)\omega\dd A\\
 &\le \sum_{k>N}\int_\D\Phi\!\left(\frac{|u_k|}{\varepsilon}\right)\omega\dd A.
 \end{aligned}
$$
Choose $N$ so that the remaining tail is at most one. Then $\|S_F-S_G\|_{\Phi,\omega}\le\varepsilon$ for all such $F,G$. The finite sums, directed by inclusion, therefore form a Cauchy net. By Lemma~\ref{pre:topology}(ii), this net converges to some $f\in A_\omega^\Phi$ with respect to an equivalent complete $r$-norm, which gives unconditional convergence. The continuous inclusion $A_\omega^\Phi\hookrightarrow\Holo$ then guarantees locally uniform convergence to the same $f$.

In particular, $S_N=S_{\{1,\ldots,N\}}$ converges pointwise to $f$. At scale $\lambda_0$, Fatou's lemma and subadditivity applied to each finite sum give
$$
 \begin{aligned}
 \int_\D\Phi\!\left(\frac{|f|}{\lambda_0}\right)\omega\dd A
 \le \liminf_{N\to\infty}\int_\D\Phi\!\left(\frac{|S_N|}{\lambda_0}\right)\omega\dd A\le \sum_k\int_\D\Phi\!\left(\frac{|u_k|}{\lambda_0}\right)\omega\dd A.
 \end{aligned}
$$
\end{proof}

\begin{proof}[Proof of Theorem~\ref{thm:wfL}] The upper bound in \eqref{wf:inverse-lower} and Lemma~\ref{pre:inverse-holder} imply that pointwise multiplication defines a bounded map from $A_\omega^{\Phi_1}\times A_\omega^{\Phi_2}$ into $A_\omega^\Phi$. For $i=1,2$, choose an integer $M_i$ sufficiently large so that the single-kernel estimate of Lemma~\ref{pre:kernel-test} holds for $\Phi_i$. Choose these integers so that $L=M_1+M_2$ also satisfies the order conditions of Lemmas~\ref{pre:kernel-test} and~\ref{at:retraction} for $\Phi$. With $L$ fixed, apply Lemma~\ref{at:retraction} to the family $\{\Phi\}$ to obtain the subdivision $H$, its centers $a_k$, and a bounded right inverse $R$ of $T_L$.

Fix $f\in A_\omega^\Phi$ and set $d=Rf$. When $d_k\ne0$, define
$$
 g_k(z)=d_k\left(\frac{1-|a_k|^2}{1-\overline{a_k}z}\right)^{M_1},  \qquad
 h_k(z)=\left(\frac{1-|a_k|^2}{1-\overline{a_k}z}\right)^{M_2}.
$$
If $d_k=0$, set $g_k=h_k=0$. The kernels share the same center and $M_1+M_2=L$, so $g_kh_k$ is exactly the $k$-th term of $T_Ld$. Consequently, $\sum_k g_kh_k=T_LRf=f$, with unconditional convergence in $A_\omega^\Phi$ and locally uniform convergence on $\D$ by Lemma~\ref{at:synthesis}.

Write $m_k=m_\omega(a_k)$. For $\mu>\|d\|_{\ell^\Phi(m_\omega)}$, set $e_k=m_k\Phi(|d_k|/\mu)$. Then $\sum_ke_k\le1$, and Lemma~\ref{pre:modular}(iii) gives
$$
 |d_k|=\mu\Phi^{-1}\!\left(\frac{e_k}{m_k}\right) \le\mu e_k\Phi^{-1}\!\left(\frac{1}{m_k}\right).
$$
The single-kernel norm estimate in Lemma~\ref{pre:kernel-test}, combined with the lower bound in \eqref{wf:inverse-lower}, yields
$$
 \sum_k\|g_k\|_{\Phi_1,\omega}\|h_k\|_{\Phi_2,\omega}
 \le C\sum_k\frac{|d_k|}{\Phi_1^{-1}\!\left(\frac{1}{m_k}\right)\Phi_2^{-1}\!\left(\frac{1}{m_k}\right)}
 \le \frac{C}{c_0}\mu\sum_k e_k .
$$
For the same factors, the modular estimate in Lemma~\ref{pre:kernel-test} at order $L$ and the lower type $p$ of $\Phi$ give, for $B\ge1$,
$$
 \sum_k\int_\D\Phi\!\left(\frac{|g_kh_k|}{B\mu}\right)\omega\dd A \le C\sum_k m_k\Phi\!\left(\frac{|d_k|}{B\mu}\right)
 \le C'B^{-p}\sum_k e_k .
$$
Choose $B$ so that $C'B^{-p}\le1$, independently of $f$ and $\mu$. The factors do not depend on $\mu$, and $B\mu$ is admissible in \eqref{wf:lower-gauge}. Taking the infimum over $\mu$ in both bounds and using $$\|d\|_{\ell^\Phi(m_\omega)}=\|Rf\|_{\ell^\Phi(m_\omega)}\lesssim\|f\|_{\Phi,\omega}$$ gives the asserted estimate for $\sum_k\|g_k\|_{\Phi_1,\omega}\|h_k\|_{\Phi_2,\omega}$ and the upper bound for the infimum in~\eqref{wf:lower-gauge}.

Conversely, suppose a pointwise representation satisfies the product modular bound in \eqref{wf:lower-gauge} at scale $\lambda$. Then Lemma~\ref{wf:product-modular} gives $\int_\D\Phi(|f|/\lambda)\omega\dd A\le1$, so $\|f\|_{\Phi,\omega}\le\lambda$ for every such admissible scale.
\end{proof}

For standard weights on the unit ball and lower-class growth $\Phi$, B\'ekoll\'e, Bonami, and Tchoundja~\cite[Theorem~4.4, (4.8)--(4.10)]{bekolleAtomicDecompositionV1} constructed a representation $f=\sum_k g_kh_k$ under the identity
$$ \Phi_1^{-1}\Phi_2^{-1}=\Phi^{-1}$$
and proved $\sum_k\|g_k\|\|h_k\|\lesssim\|f\|$ in the corresponding spaces. On the disc with $\omega\in\mathcal D$, Theorem~\ref{thm:wfL} yields the same estimate under the two-sided comparison~\eqref{wf:inverse-lower}. For standard weights, applying the atomic estimates of~\cite[Theorem~1.2 and Lemma~2.7]{bekolleAtomicDecompositionV1} to $f/\lambda$ also yields the common-scale characterization~\eqref{wf:lower-gauge}. Both factor growth functions may be linear. For $\Phi(t)=t^{1/2}$ and $\Phi_1(t)=\Phi_2(t)=t$,
$$
 \Phi_1^{-1}(u)\Phi_2^{-1}(u)=u^2=\Phi^{-1}(u),\qquad u\ge0.
$$
Here the linear growth function fails $\nabla_2$.

\subsection{Weak factorization with one factor in the Bloch space}\label{wf:bloch}

\begin{theorem}\label{thm:wfBloch} Let $\omega\in\mathcal D$ and $\Phi\in\mathcal L_p$, where $0<p\le1$. Set $\Theta(t)=\Phi(t/\log(e+t))$ for $t\ge0$.
Then $\Theta\in\mathcal L_q$ for every $0<q<p$. The multiplication estimate
\begin{equation}\label{wf:bloch-multiply}
 \|gh\|_{\Theta,\omega}\lesssim\|g\|_{\Phi,\omega}\|h\|_{\Bloch},  \qquad g\in A_\omega^\Phi,\quad h\in\Bloch
\end{equation}
holds.

Fix $f\in A_\omega^\Theta$ and a scale $\lambda>0$ such that
\[
 \int_\D\Theta\!\left(\frac{|f|}{\lambda}\right)\omega\dd A\le1.
\]
At this scale we may select $g_k\in A_\omega^\Phi$ and $h_k\in\Bloch$, possibly depending on $\lambda$, so that $f=\sum_k g_kh_k$ pointwise on $\D$. The series converges unconditionally in $A_\omega^\Theta$. For these factors,
\begin{equation}\label{eq:Blochcost}
 \sum_k\|g_k\|_{\Phi,\omega}\|h_k\|_{\Bloch} \lesssim \lambda\int_\D\Theta\!\left(\frac{|f|}{\lambda}\right)\omega\dd A.
\end{equation}
At the same scale we also have
\begin{equation}\label{eq:Blochmod}
 \begin{aligned}
 \int_\D\Theta\!\left(\frac{|f|}{\lambda}\right)\omega\dd A
 &\asymp \sum_k\int_\D\Theta\!\left(\frac{|g_kh_k|}{\lambda}\right)\omega\dd A\\
 &\asymp \sum_k\left(\int_\D\Phi\!\left(\frac{|g_k|}{\lambda}\right)\omega\dd A\right)                        \|h_k\|_{\Bloch}.
 \end{aligned}
\end{equation}

When $f\ne0$, taking $\lambda=2\|f\|_{\Theta,\omega}$ in \eqref{eq:Blochcost} yields a representation satisfying
\[
 \sum_k\|g_k\|_{\Phi,\omega}\|h_k\|_{\Bloch}  \le C\|f\|_{\Theta,\omega}.
\]
For $f=0$, we take the trivial zero representation.

If $\|f\|_{\Theta,\omega}\le1$, setting $\lambda=1$ in \eqref{eq:Blochmod} gives the unscaled modular comparisons. The two choices of scale may produce different representations.

Finally, take the infimum over all scales $\lambda>0$ for which there exists a pointwise representation of $f$ with $g_k\in A_\omega^\Phi$ and $h_k\in\Bloch$ satisfying the modular bound above. Then
\[
 \|f\|_{\Theta,\omega}\asymp \inf\left\{\lambda>0:
 \begin{gathered}
 f=\sum_k g_kh_k\quad\text{on }\D,\\
 \displaystyle\sum_k\int_\D \Theta\!\left(\frac{|g_kh_k|}{\lambda}\right)\omega\dd A\le1
 \end{gathered}\right\}.
\]
\end{theorem}

To build the factors at a given scale we compare a function's modular with that of its coefficients, then estimate the modular of an atom and of its quotient by a logarithmic Bloch factor.

\begin{lemma}\label{wf:coefficient-modular} Fix $\omega\in\mathcal D$ and a finite family $\mathcal F\subset\mathcal L$. For every sufficiently large integer $L$, one may choose a subdivision $H$, its centers $a_k$, and a common linear right inverse $R$ of $T_L$, as in Lemma~\ref{at:retraction}, such that
\begin{equation}\label{wf:coefficient-modular-eq}
 \int_\D\Phi\!\left(\frac{|f|}{\lambda}\right)\omega\dd A  \asymp \sum_k m_\omega(a_k)\Phi\!\left(\frac{|(Rf)_k|}{\lambda}\right)
\end{equation}
for every $\Phi\in\mathcal F$, $f\in A_\omega^\Phi$, and $\lambda>0$. The comparison constants may depend on $\omega$, $\mathcal F$, $L$, and the subdivision $H$. They are uniform with respect to $\Phi\in\mathcal F$, $f\in A_\omega^\Phi$, and $\lambda>0$.
\end{lemma}

\begin{proof}
Fix a common lower type $s>0$ for $\mathcal F$. Choose $L$ large enough so that Lemma~\ref{at:retraction} applies to $\mathcal F$, while Lemmas~\ref{at:discretization} and~\ref{pre:kernel-test} apply to each member of $\mathcal F$. For each subdivision $H$, let $S=T_LA_L$ on the associated grid. When $H\ge2C_L$, the lower-type estimate at scale $2C_L/H$ together with \eqref{at:error-modular} gives
\[
 \int_\D\Phi\!\left(\frac{|(I-S)u|}{\lambda}\right)\omega\dd A
 \le CH^{-s}\int_\D\Phi\!\left(\frac{|u|}{\lambda}\right)\omega\dd A
 \qquad (u\in A_\omega^\Phi,\ \lambda>0).
\]
Here $C$ is uniform over $\mathcal F$ and independent of $H$, $u$, and $\lambda$.

Fix $0<\delta<1$ and select an integer $H\ge2C_L$ sufficiently large so that
\[
 CH^{-s}\le\delta
\]
and $I-S$ is a contraction in each of the $r$-norms appearing in Lemma~\ref{at:retraction}. With these centers, that lemma supplies the common right inverse $R=A_LS^{-1}$. Fix $\Phi\in\mathcal F$, $f\in A_\omega^\Phi$, and $\lambda>0$. Since $\Phi$ has upper type one, the modular of $f$ at this scale is finite. The Neumann series $S^{-1}f=\sum_{n\ge0}(I-S)^nf$ converges in $A_\omega^\Phi$ and locally uniformly.

Apply \eqref{at:fine-sampling} to $S^{-1}f$. Subadditivity on the finite Neumann partial sums and Fatou's lemma yield the second inequality below. Iterating the modular contraction at the same $\lambda$ yields the third.
\begin{align*}
 \sum_k m_\omega(a_k)\Phi\!\left(\frac{|(Rf)_k|}{\lambda}\right)
 &\le C_{L,H}\int_\D\Phi\!\left(\frac{|S^{-1}f|}{\lambda}\right)\omega\dd A\\
 &\le C_{L,H}\sum_{n\ge0}       \int_\D\Phi\!\left(\frac{|(I-S)^nf|}{\lambda}\right)\omega\dd A\\
 &\le \frac{C_{L,H}}{1-\delta}       \int_\D\Phi\!\left(\frac{|f|}{\lambda}\right)\omega\dd A .
\end{align*}

For the reverse inequality, set $d_k=(Rf)_k$. By Lemma~\ref{pre:kernel-test} with amplitude $|d_k|/\lambda$, the sum of the atomic modulars is controlled by the coefficient modular up to a constant, and hence is finite. Since $T_LRf=f$, Lemma~\ref{wf:product-modular} applies to the atomic series at scale $\lambda$ and gives
\[
 \begin{aligned}
 \int_\D\Phi\!\left(\frac{|f|}{\lambda}\right)\omega\dd A
 &\le \sum_k\int_\D\Phi\!\left(       \frac{|d_k|}{\lambda}       \left|\frac{1-|a_k|^2}{1-\overline{a_k}z}\right|^L       \right)\omega\dd A\\
 &\lesssim \sum_k m_\omega(a_k)\Phi\!\left(\frac{|d_k|}{\lambda}\right).
 \end{aligned}
\]
\end{proof}

We adapt the logarithmic factor of B\'ekoll\'e, Bonami, and Tchoundja~\cite[proof of Theorem~1.6, Lemma~4.2, and (4.5)]{bekolleAtomicDecompositionV1} from the ball, keeping the estimates uniform in the coefficient of the logarithm.

\begin{lemma}\label{wf:log-atom}
Let $\omega$, $\Phi$, and $\Theta$ be as in Theorem~\ref{thm:wfBloch}, with $\Phi\in\mathcal L_p$. For $a,z\in\D$, define
\[
  h_a(z)=\frac{1-|a|^2}{1-\overline a z},  \qquad  u_a(z)=\log\frac{4}{1-\overline a z},
  \qquad  \ell_a=u_a(a)=\log\frac{4}{1-|a|^2},
\]
where the logarithm is taken on its principal branch. For $0\le\tau\le1$, the function $1+\tau u_a$ has no zeros in $\D$ and satisfies
\[
  1 \le \|1+\tau u_a\|_\Bloch \lesssim 1.
\]

Fix $0<q<p$ and choose an integer $L$ such that
\[
  (L-1)p>1+\eta_0,  \qquad  Lq>1+\eta_0,
\]
where $\eta_0$ is the constant from Lemma~\ref{pre:external-radial-powers}. Then, for every $A\ge0$,
\begin{align}
  \int_\D \Phi\!\left(    \frac{A|h_a(z)|^L}{|1+\tau u_a(z)|}  \right)\omega(z)\dd A(z)
  &\asymp m_\omega(a)    \Phi\!\left(\frac{A}{1+\tau\ell_a}\right),
  \label{wf:log-quotient-modular}\\
  \int_\D \Theta\!\left(A|h_a(z)|^L\right)    \omega(z)\dd A(z)
  &\asymp m_\omega(a)\Theta(A).
  \label{wf:theta-atom-modular}
\end{align}
For fixed $\omega$, $\Phi$, $q$, and $L$, these estimates are uniform in $a$, $A$, and $\tau$.
\end{lemma}

\begin{proof}
Since $\operatorname{Re}u_a(z)\ge\log 2$, the function $1+\tau u_a$ has positive real part. The Bloch norm estimate follows from $u_a(0)=\log 4$ and the bound $(1-|z|^2)|u_a'(z)|\le2$.

For $G\in\mathcal L_s$, $0<s\le1$, the modular estimate in Lemma~\ref{pre:kernel-test} is two-sided. More precisely, for each integer $M$ with $Ms>1+\eta_0$,
\[
  \int_\D G\!\left(B|h_a(z)|^M\right)\omega(z)\dd A(z)  \asymp m_\omega(a)G(B),  \qquad B\ge0.
\]
The upper bound is exactly Lemma~\ref{pre:kernel-test}. For the lower bound, note that $|h_a|<2$. Since $G(t)/t$ is nonincreasing,
\[
  G\!\left(B|h_a|^M\right)  \ge G\!\left(B\left(\frac{|h_a|}{2}\right)^M\right)  \ge 2^{-M}|h_a|^M G(B).
\]
Integrating and applying~\eqref{pre:scalar-kernel} with exponent $M\ge Ms>1+\eta_0$ yields the lower bound. Taking $G=\Theta\in\mathcal L_q$ and $M=L$ now gives \eqref{wf:theta-atom-modular}, by Lemma~\ref{pre:log-growth}.

To prove~\eqref{wf:log-quotient-modular}, set $D=1+\tau\ell_a$ and $t=|h_a(z)|$. Since
\[
  \operatorname{Re}u_a(z)=\ell_a+\log t,  \qquad |\operatorname{Im}u_a(z)|\le\frac{\pi}{2},
  \qquad 0<t<2,
\]
we have $|1+\tau u_a(z)|\lesssim D$. Moreover, $|1+\tau u_a(z)|\ge1$, so
\[
  \frac{D}{|1+\tau u_a(z)|}  \le 1+\max\{0,\log(1/t)\}  \le \max\{1,1/t\}  \le \frac{2}{t}.
\]
It follows that
\[
  \frac{A}{D}t^L  \lesssim  \frac{At^L}{|1+\tau u_a(z)|}  \lesssim  \frac{A}{D}t^{L-1}.
\]
The two-sided estimate for $G=\Phi$ now gives the lower bound with $M=L$ and the upper bound with $M=L-1$, because $\Phi(cx)\asymp\Phi(x)$ for each fixed $c>0$.
\end{proof}

\begin{proof}[Proof of Theorem~\ref{thm:wfBloch}] Fix $0<q<p$. By Lemma~\ref{pre:log-growth}, $\Theta\in\mathcal L_q$. For $E(t)=e^t-1$, the same lemma gives
\[
 \Phi^{-1}(u)E^{-1}(u)=\Phi^{-1}(u)\log(1+u) \lesssim\Theta^{-1}(u),\qquad u\ge0.
\]
By Lemma~\ref{pre:bloch-estimate}, $\|h\|_{L^E(\omega\dd A)}\lesssim\|h\|_{\Bloch}$. The product estimate in Lemma~\ref{pre:inverse-holder}, applied to $\Phi$, $E$, and $\Theta$, yields \eqref{wf:bloch-multiply}.

Choose an integer $L$ large enough so that Lemma~\ref{wf:coefficient-modular} applies to the family $\{\Phi,\Theta\}$, with the constraints $(L-1)p>1+\eta_0$ and $Lq>1+\eta_0$ required in Lemma~\ref{wf:log-atom}. With this $L$ fixed, take the common grid and right inverse $R$ supplied by Lemma~\ref{wf:coefficient-modular}. Fix $f\in A_\omega^\Theta$ and write $d_k=(Rf)_k$. At any admissible scale $\lambda>0$ for $f$, set
$ A_k=\frac{|d_k|}{\lambda}.$ By \eqref{wf:coefficient-modular-eq},
\[
 \sum_k m_\omega(a_k)\Theta(A_k)  \le C\int_\D\Theta\!\left(\frac{|f|}{\lambda}\right)\omega\dd A\le C.
\]

When $A_k\ge1$, the lower type $q$ of $\Theta$, the preceding bound, and the lower tail estimate in \eqref{pre:tail-powers} give
\[
 A_k^q\lesssim\Theta(A_k)\lesssim m_\omega(a_k)^{-1} \lesssim (1-|a_k|^2)^{-(1+\beta)} .
\]
Taking logarithms yields $\log(e+A_k)\lesssim\ell_{a_k}$. The same bound holds for $A_k<1$, since $\ell_{a_k}\ge\log4$.

If $d_k\ne0$, define
\[
 \begin{aligned}
 \tau_k&=\min\!\left\{1,\frac{\log(e+A_k)}{\ell_{a_k}}\right\},       \qquad h_k=1+\tau_k u_{a_k},\\
 g_k(z)&=\frac{d_k}{h_k(z)}       \left(\frac{1-|a_k|^2}{1-\overline{a_k}z}\right)^L .
 \end{aligned}
\]
If $d_k=0$, set $g_k=0$ and $h_k=1$. When $d_k\ne0$, the identity $\tau_k\ell_{a_k}=\min\{\ell_{a_k},\log(e+A_k)\}$ together with the logarithmic bound above gives $1+\tau_k\ell_{a_k}\asymp\log(e+A_k)$. Lemma~\ref{wf:log-atom} guarantees that $h_k$ is zero-free and that $\|h_k\|_{\Bloch}\asymp1$, uniformly in $k$, $f$, and $\lambda$.

Since $\Theta(t)=\Phi(t/\log(e+t))$ and $\Phi$ has upper type one,
\[ \Phi\!\left(\frac{A_k}{1+\tau_k\ell_{a_k}}\right)\asymp\Theta(A_k)\]
whenever $d_k\ne0$. Thus \eqref{wf:log-quotient-modular} and \eqref{wf:theta-atom-modular}, both evaluated at amplitude $A_k$, give
\begin{align*}
 \left(\int_\D\Phi\!\left(\frac{|g_k|}{\lambda}\right)\omega\dd A\right)\|h_k\|_{\Bloch}
 &\asymp m_\omega(a_k)\Theta(A_k)\asymp\int_\D\Theta\!\left(\frac{|g_kh_k|}{\lambda}\right)\omega\dd A .
\end{align*}
All three quantities vanish when $d_k=0$. In particular, $g_k\in A_\omega^\Phi$. For each $k$, the factors may depend on $\lambda$. Their product $g_kh_k$ is the $k$-th term of $T_LRf$ at every admissible scale. Hence the series $\sum_k g_kh_k$ converges unconditionally in $A_\omega^\Theta$ and locally uniformly to $f$, by Lemma~\ref{at:retraction}. Summing these comparisons and applying \eqref{wf:coefficient-modular-eq} at scale $\lambda$ establishes \eqref{eq:Blochmod}.

Write
\[ s_k=\int_\D\Phi\!\left(\frac{|g_k|}{\lambda}\right)\omega\dd A.\]
 By \eqref{eq:Blochmod}, admissibility of $\lambda$, and the lower bound $\|h_k\|_{\Bloch}\ge1$, we have $s_k\le C_0$ uniformly in $k$, $f$, and $\lambda$. If $0<s_k\le1$, upper type one with constant one ensures that $\lambda s_k$ is admissible for $g_k$. If $1<s_k\le C_0$, Lemma~\ref{pre:modular}(ii) gives $$\|g_k\|_{\Phi,\omega}\le C'\lambda\le C'\lambda s_k.$$ When $s_k=0$, the gauge is zero. Summing and using~\eqref{eq:Blochmod} yields~\eqref{eq:Blochcost} for this choice of factors,
\[
 \sum_k\|g_k\|_{\Phi,\omega}\|h_k\|_{\Bloch} \lesssim\lambda\sum_k s_k\|h_k\|_{\Bloch}
 \asymp\lambda\int_\D\Theta\!\left(\frac{|f|}{\lambda}\right)\omega\dd A .
\]
For $f\ne0$, the choice $\lambda=2\|f\|_{\Theta,\omega}$ gives $$\sum_k\|g_k\|_{\Phi,\omega}\|h_k\|_{\Bloch}\lesssim\|f\|_{\Theta,\omega}.$$ On the closed unit ball, Fatou's lemma makes $\lambda=1$ admissible, so \eqref{eq:Blochmod} gives the unscaled modular comparisons at that scale.

Let $J(f)$ denote the infimum appearing in the statement. If a pointwise representation satisfies the product modular bound at scale $\mu>0$, Lemma~\ref{wf:product-modular} gives
\[
 \int_\D\Theta\!\left(\frac{|f|}{\mu}\right)\omega\dd A \le\sum_k\int_\D\Theta\!\left(\frac{|g_kh_k|}{\mu}\right)\omega\dd A\le1 .
\]
Therefore $\|f\|_{\Theta,\omega}\le J(f)$.

Conversely, suppose $f\ne0$ and set $\lambda_0=2\|f\|_{\Theta,\omega}$. Fix the factors constructed at $\lambda_0$. By \eqref{eq:Blochmod}, their product modulars at $\lambda_0$ sum to at most a uniform constant $M$. For $B\ge1$, lower type $q$ gives
\[
 \sum_k\int_\D\Theta\!\left(\frac{|g_kh_k|}{B\lambda_0}\right)\omega\dd A
 \le C_q B^{-q}\sum_k\int_\D\Theta\!\left(\frac{|g_kh_k|}{\lambda_0}\right)\omega\dd A
 \le C_q M B^{-q}.
\]
Choose $B$ so that $C_q M B^{-q}\le1$. This representation then yields $$J(f)\le B\lambda_0=2B\|f\|_{\Theta,\omega}.$$ For $f=0$, the zero representation satisfies the modular bound at every positive scale.
\end{proof}

For standard weights on the ball, B\'ekoll\'e, Bonami, and Tchoundja proved the multiplication estimate and obtained a representation satisfying $\sum_k\|g_k\|\|h_k\|_{\Bloch}\lesssim\|f\|$~\cite[Proposition~1.5 and Theorem~1.6]{bekolleAtomicDecompositionV1}. At each admissible scale $\lambda$, applying their unit-ball estimate (1.15) to $f/\lambda$ and rescaling the Bergman--Orlicz factor in each term yields the modular comparisons~\eqref{eq:Blochmod}. Their Bloch factors have norms comparable to one, so the same factors also satisfy~\eqref{eq:Blochcost}. For $\omega\in\mathcal D$ on the disc, both conclusions follow from the coefficient estimate~\eqref{wf:coefficient-modular-eq} and the logarithmic quotient estimate~\eqref{wf:log-quotient-modular}.

 \section{Boundedness of small Hankel operators}\label{sec:small-hankel}
Fix $\omega\in\mathcal D$ and $b\in A_\omega^1$. Weak factorization from Section~\ref{sec:weak-factorization} and analytic duality give the first three criteria below. Theorem~\ref{thm:lower-dini} handles lower-class targets satisfying a Dini condition.

The moments introduced in Section~\ref{sec:introduction} satisfy $\mu_n=\|z^n\|_{2,\omega}^2>0$ and $\mu_0=V(0)$. For $F(z)=\sum_{n=0}^N F_nz^n\in\Pol$ and $b(z)=\sum_{n\ge0}b_nz^n\in\Holo$, recall that
\[
 \Lambda_b(F)=\sum_{n=0}^N F_n\mu_n\overline{b_n}.
\]
If $F\overline b\in L_\omega^1$, polar integration gives $\Lambda_b(F)=\int_\D F\overline b\,\omega\dd A$. We use the same notation for its continuous extension whenever it exists. For $b\in A_\omega^1$ and $f,g\in H^\infty$, define
\[
H_b(f,g)=\int_\D fg\overline b\,\omega\dd A.
\]
For $f\in H^\infty$, let $u=h_b^\omega f$. The kernel expansion gives
\begin{equation}\label{h:initial-moment}
 \mu_n\overline{u_n}=H_b(f,z^n),\qquad n\ge0 .
\end{equation}
In particular, $h_b^\omega 1=b$. If $u\in A_\omega^1$, then $\langle g,u\rangle_\omega=H_b(f,g)$ for every $g\in H^\infty$. Indeed, \eqref{h:initial-moment} gives the pairing identity for polynomial $g$. Uniform Taylor approximation gives it for $g_s(z)=g(sz)$, $0<s<1$. Letting $s\uparrow1$ and applying dominated convergence on both sides gives the assertion.

For each integer $L\ge2$, set
\[
 \omega_{L-2}(z)=(L-1)(1-|z|^2)^{L-2}.
\]
The notation $\Gl$, $w_L$, and $S_{\Phi,L}$ is as in the discussion preceding Theorem~\ref{thm:intro-dual} and in Section~\ref{sec:preliminaries}.

For the Young-function product in Theorem~\ref{thm:intro-factorization}, write
\[
 \Psi_i=\Phi_i^*,\qquad \Psi=\Gamma^*.
\]
Lemma~\ref{pre:strict-factors} shows that $1<a_{\Phi_j}\le b_{\Phi_j}<\infty$ for each factor. By Lemma~\ref{pre:strict-dual} below, the pairing $\langle f,g\rangle_\omega=\int_\D f\overline g\,\omega\dd A$ identifies $A_\omega^{\Psi_j}$ with $(A_\omega^{\Phi_j})^*$.

\begin{theorem}\label{thm:Hconvex}
Assume the hypotheses of Theorem~\ref{thm:intro-factorization}. Fix a sufficiently large integer $L$, depending only on $\omega$ and $\Gamma$. For every $b\in A_\omega^1$, the following statements are equivalent.
\begin{enumerate}
 \item The initial operator $h_b^\omega$ defined on $H^\infty$ has a bounded antilinear extension from $A_\omega^{\Phi_1}$ into $A_\omega^{\Psi_2}$.
 \item The same operator has a bounded antilinear extension from $A_\omega^{\Phi_2}$ into $A_\omega^{\Psi_1}$.
 \item The polynomial moment functional $\Lambda_b$ extends continuously to $A_\omega^\Gamma$.
 \item $w_L\Gl b\in L_\omega^\Psi$.
\end{enumerate}

When these conditions hold, the extensions are unique. For each pair $(i,j)\in\{(1,2),(2,1)\}$,
\[
 \|h_b^\omega:A_\omega^{\Phi_i}\to A_\omega^{\Psi_j}\| \asymp \|\Lambda_b\|_{(A_\omega^\Gamma)^*} \asymp \|w_L\Gl b\|_{L_\omega^\Psi},
\]
where the comparison constants are independent of $b$. For each such pair and every $f\in A_\omega^{\Phi_i}$, we have $b\overline f\in L_\omega^1$, and
\[
 \begin{gathered}
 (h_b^\omega f)(z) =\int_\D b(\zeta)\overline{f(\zeta)}\overline{B_z^\omega(\zeta)}                        \omega(\zeta)\dd A(\zeta),\qquad z\in\D,\\
 \lim_{\rho\uparrow1} \|h_b^\omega(f_\rho)-h_b^\omega f\|_{\Psi_j,\omega}=0.
 \end{gathered}
\]
The kernel integral converges absolutely, with the integrals over $\{|\zeta|<s\}$ converging uniformly on compact subsets of $\D$ as $s\uparrow1$.
\end{theorem}

\begin{theorem}\label{thm:strict-target}
Let $\omega\in\mathcal D$ and $\Phi_1\in\mathcal U$. Let $\Phi_2$ be a finite Young function with global lower type $a$ and global upper type $d$, where $1<a\le d<\infty$, and set $\Psi_2=\Phi_2^*$. Suppose that $\Gamma\in\mathcal L_\gamma$ with $0<\gamma\le1$, and that
\[
 \Phi_1^{-1}(u)\Psi_2^{-1}(u)\asymp\Gamma^{-1}(u)\qquad(u\ge0).
\]
Let $\eta_0=\eta_0(\omega)$ be as in Lemma~\ref{pre:external-radial-powers}, and set
\[
 L_0(\omega,\gamma)= \max\left\{2,\left\lfloor\frac{1+\eta_0}{\gamma}\right\rfloor+1\right\}.
\]
For every integer $L\ge L_0(\omega,\gamma)$ and every $b\in A_\omega^1$, the following conditions are equivalent.
\begin{enumerate}
\item\label{strict-target:operator} The initial operator $h_b^\omega$ on $H^\infty$ extends to a bounded antilinear map from $A_\omega^{\Phi_1}$ to $A_\omega^{\Phi_2}$.
\item\label{strict-target:form} The Hankel form $H_b$ defined on
$H^\infty\times H^\infty$ extends to a bounded bilinear form on $A_\omega^{\Phi_1}\times A_\omega^{\Psi_2}$. Equivalently, there exists a constant $M$ such that \[|\Lambda_b(PQ)|\le M\|P\|_{\Phi_1,\omega}\|Q\|_{\Psi_2,\omega}\]
 for all polynomials $P,Q$.
\item\label{strict-target:moment} The polynomial moment functional $\Lambda_b$ extends continuously to $A_\omega^\Gamma$.
\item\label{strict-target:symbol} $S_{\Gamma,L}(b)<\infty$.
\end{enumerate}

When these conditions hold, the extensions are unique and
\[
 \|h_b^\omega\|\asymp\|H_b\| \asymp\|\Lambda_b\|_{(A_\omega^\Gamma)^*}\asymp S_{\Gamma,L}(b).
\]
Fix $\omega$, the exponents and constants in the global type estimates for $\Phi_1,\Phi_2,\Gamma$, and the constants in the inverse comparison. The first three norms then have comparison constants uniform in $L$. The constants relating $S_{\Gamma,L}(b)$ to the functional norm may depend on $L$. For $f\in A_\omega^{\Phi_1}$ and $g\in A_\omega^{\Psi_2}$, the product $fg$ belongs to $A_\omega^\Gamma$, and
\[
 H_b(f,g)=\Lambda_b(fg) =\int_\D g\overline{h_b^\omega f}\,\omega\dd A.
\]
The integral on the right converges absolutely. Moreover, as $\rho\uparrow1$,
\[
 \begin{gathered}
 h_b^\omega(f_\rho)\longrightarrow h_b^\omega f       \quad\text{in }A_\omega^{\Phi_2} \quad(f\in A_\omega^{\Phi_1}),\\
 \int_\D F_\rho\overline b\,\omega\dd A\longrightarrow\Lambda_b(F)       \quad(F\in A_\omega^\Gamma).
 \end{gathered}
\]
\end{theorem}

\begin{theorem}\label{thm:Hconcave} Let $\omega\in\mathcal D$ and $\Phi\in\mathcal L_p$, where $0<p\le1$. Set $\Theta(t)=\Phi(t/\log(e+t))$ for $t\ge0$. There exists an integer $L_0=L_0(\omega,\Phi)\ge2$ with the following property. For every integer $L\ge L_0$ and every $b\in A_\omega^1$, the operator $h_b^\omega$ initially defined on $H^\infty$ admits a bounded antilinear extension $h_b^\omega:A_\omega^\Phi\to A_\omega^1$ if and only if the polynomial moment functional $\Lambda_b$ extends continuously to $A_\omega^\Theta$. Either condition is equivalent to $S_{\Theta,L}(b)<\infty$. Under these conditions,
\[
 \|h_b^\omega:A_\omega^\Phi\to A_\omega^1\|  \asymp\|\Lambda_b\|_{(A_\omega^\Theta)^*} \asymp S_{\Theta,L}(b).
\]
The constants in the first comparison depend only on $\omega$ and $\Phi$, while those in the second may also depend on $L$. The extension is unique, and for each $f\in A_\omega^\Phi$,
\[
 h_b^\omega(f_\rho)\longrightarrow h_b^\omega f \quad\text{in }A_\omega^1\quad(\rho\uparrow1).
\]
\end{theorem}

\begin{theorem}\label{thm:lower-dini} Let $\omega\in\mathcal D$ and $\Phi_i\in\mathcal L_{p_i}$, with $0<p_i\le1$ for $i=1,2$. Assume
\begin{equation}\label{eq:dini-condition}
 \int_1^\infty\frac{\Phi_2(t)}{t^2}\dd t<\infty .
\end{equation}
There exists an integer $L_0=L_0(\omega,\Phi_1)\ge2$ such that, for every integer $L\ge L_0$ and every $b\in A_\omega^1$, the following are equivalent.
\begin{enumerate}
 \item The operator $h_b^\omega$ on $H^\infty$  extends to a bounded antilinear map from $A_\omega^{\Phi_1}$ to $A_\omega^{\Phi_2}$.
 \item The polynomial moment functional $\Lambda_b$ extends  continuously to $A_\omega^{\Phi_1}$.
 \item $S_{\Phi_1,L}(b)<\infty$.
\end{enumerate}
The extension is unique and satisfies
\[
 \|h_b^\omega:A_\omega^{\Phi_1}\to A_\omega^{\Phi_2}\| \asymp\|\Lambda_b\|_{(A_\omega^{\Phi_1})^*} \asymp S_{\Phi_1,L}(b).
\]
The constants in the first comparison depend only on $\omega$ and $\Phi_2$, while those in the second depend only on $\omega$, $\Phi_1$, and $L$. For every $f\in A_\omega^{\Phi_1}$,
\[
 h_b^\omega f=\lim_{\rho\uparrow1}h_b^\omega(f_\rho) \quad\text{in the Luxemburg quasi-norm of } A_\omega^{\Phi_2}.
\]
\end{theorem}

The Dini condition places no additional restriction on the lower type of $\Phi_1$. It is a sufficient hypothesis for the circular-mean transfer argument below; we do not claim that it is necessary for the moment-functional criterion for every lower-class target. In contrast, if $\Phi_2$ were of lower type one, then
\[ \Phi_2(t)\ge ct\Phi_2(1),\qquad t\ge1,\]
which contradicts the Dini condition~\eqref{eq:dini-condition}. As a nonpower example, take
\[
 \Phi_2(t)=\frac{t}{\log^2(e^2+t)}.
\]
This is a growth function: it vanishes at zero, tends to infinity, and has positive derivative, since $\log(e^2+t)\ge2>2t/(e^2+t)$.
The ratio $\Phi_2(t)/t$ is decreasing. Since $e^2+t\le(e^2+st)/s$ for $0<s\le1$, we have
\[\Phi_2(st)/\Phi_2(t)\le s(1+\log(1/s))^2\]
  for $0<s\le1$ and $t>0$. Hence $\Phi_2\in\mathcal L_q$ for every $0<q<1$. The Dini integral is finite by comparison with $\int_2^\infty(t\log^2 t)^{-1}\dd t$, whereas $\Phi_2(t)/t^q\to\infty$ as $t\to\infty$ for every such $q$.

Suppose that $T:A_\omega^\Phi\to Y$ extends $h_b^\omega$ boundedly, where $a_\Phi>0$, $b_\Phi<\infty$, and point evaluation at the origin is bounded on $Y$, as in the four preceding theorems. For $P\in\Pol$, identity~\eqref{h:initial-moment} gives $\Lambda_b(P)=\mu_0\overline{(TP)(0)}$. Thus $\Lambda_b$ extends continuously to $A_\omega^\Phi$ by polynomial density. Choose
\[ s>\max\{1,b_\Phi\}.\]
Since $\Phi(t)\lesssim1+t^s$, the finiteness of $\omega\dd A$ and Lemma~\ref{pre:modular}(ii), applied at scale $\|f\|_{s,\omega}$ for $f\ne0$, give the continuous embedding $A_\omega^s\hookrightarrow A_\omega^\Phi$. By power-space duality (Lemma~\ref{pre:strict-dual}), $\Lambda_b$ restricted to $A_\omega^s$ is represented by a function in $A_\omega^{s'}$, where $s'=s/(s-1)$. Its moments against the monomials $z^n$ identify this representative with $b$. By Lemma~\ref{pre:auxiliary-measure}, the function
\[ \ell(z)=\log\frac{e}{1-|z|}\]
belongs to $L_\omega^s$, since $\log^s(e/(1-|z|))\lesssim_\delta(1-|z|)^{-\delta}$ for any $\delta>0$. H\"older's inequality then gives $b\ell\in L_\omega^1$, which is the integrability condition required in~\cite[(1.1)]{duanTwoWeightHankel2023} for the common weight. The lower-class moment criteria in Theorems~\ref{thm:strict-target} through~\ref{thm:lower-dini} also imply $b\in A_\omega^2$, by Proposition~\ref{h:concave-dual}. Theorem~\ref{thm:Hconvex}, by contrast, admits symbols outside $A_\omega^2$.

We prove the moment identities and duality facts used above, treating lower-type growth and global $\Delta_2$ Young functions separately.

The moments $\mu_n$ determine both the reproducing kernel and the \hyperref[intro:duality]{Abel pairing} used in Propositions~\ref{h:concave-dual} and~\ref{thm:intro-duality}. By orthogonality of the monomials, the \hyperref[intro:hankel]{reproducing kernel} admits the expansion
\[
 B_z^\omega(\zeta)=\sum_{n\ge0}\frac{(\overline z\zeta)^n}{\mu_n},
 \qquad z,\zeta\in\D .
\]
Following the convention
\[ \omega_x=\int_0^1 r^x\omega(r)\dd r\]
adopted by Pel\'aez and R\"atty\"a~\cite[pp.~3--4]{pelaezBergmanProjectionInduced2021} and Duan et al.~\cite[p.~14]{duanTwoWeightHankel2023}, we have $\mu_n=2\omega_{2n+1}$. Per\"al\"a denotes the quantity $\mu_n$ by $\omega_n$ in~\cite[p.~905]{peralaGeneralFractional2020}. For the normalized standard weight $\omega_{L-2}$, write $\mu_n(\omega_{L-2})=\int_\D |z|^{2n}\omega_{L-2}(z)\dd A(z)$ to distinguish the area moments from the radial moments $\omega_x$. The beta integral (cf.\ Lemma~\ref{ext:standard-reproduction}) and Per\"al\"a's moment-ratio formula~\cite[Proposition~2 and (3.2)]{peralaGeneralFractional2020} give
\[
 \begin{aligned}
  \mu_n(\omega_{L-2})&=\frac{(L-1)!n!}{(n+L-1)!},\\
  R^{\omega,\omega_{L-2}}b(z)
    &=\sum_{n\ge0}\frac{\mu_n}{\mu_n(\omega_{L-2})}b_nz^n
      =\frac{\Gl b(z)}{L-1}.
 \end{aligned}
\]
In particular, the symbol term appearing in Proposition~\ref{thm:intro-duality} can be rewritten as
\[
 w_L(z)\Gl b(z)
 =\frac{(1-|z|^2)^L}{m_\omega(z)}
       R^{\omega,\omega_{L-2}}b(z).
\]
The next lemma justifies the coefficient multipliers and pairings used below.

\begin{lemma}\label{pre:original-moments}
The radial moments satisfy $\lim_{n\to\infty}\mu_n^{1/n}=1$. For each integer $L\ge2$, both $\Gl$ and its inverse coefficient multiplier map $\Holo$ into itself.

Fix an integer $L\ge2$ and $a\in\D$. If $b\in\Holo$ and the integral below converges absolutely, then
\begin{equation}\label{pre:atom-pairing}
 \int_\D \left(\frac{1-|a|^2}{1-\overline a z}\right)^L
       \overline{b(z)}\omega(z)\dd A(z)
 =\frac{(1-|a|^2)^L}{L-1}\overline{\Gl b(a)} .
\end{equation}
This identity holds for every $b\in A_\omega^1$, and hence for every $b\in A_\omega^2$. It also remains valid if $b$ is replaced by $b_\rho(z)=b(\rho z)$, for any $b\in\Holo$ and $0\le\rho<1$.

For every $0<R_0<1$, the kernel $B_z^\omega(\zeta)$ is uniformly bounded as $|z|\le R_0$ and $\zeta\in\D$. For $u\in L_\omega^1$, the integral
\[
 \int_\D u(\zeta)\overline{B_z^\omega(\zeta)}\omega(\zeta)\dd A(\zeta)
\]
converges absolutely and defines a holomorphic function; its kernel series converges locally uniformly in $z$. When $u\in L_\omega^2$, this function is $P_\omega u$.
\end{lemma}

\begin{proof}
Fix $0<s<1$. The annulus $\{|\zeta|>s\}$ has positive area-weighted mass $V(s)>0$ by~\eqref{eq:radial-mass} and the positive-tail assumption on $\omega$. It follows that $s^{2n}V(s)\le\mu_n\le\mu_0$. Taking $n$-th roots gives
\[
 s^2\le\liminf_{n\to\infty}\mu_n^{\frac{1}{n}}
     \le\limsup_{n\to\infty}\mu_n^{\frac{1}{n}}\le1 .
\]
Letting $s\uparrow1$ yields the claimed limit. For fixed $L$, the factorial ratio defining $\Gl$ is a polynomial in $n$ of degree $L-1$. Therefore the positive coefficient multiplier and its reciprocal both have $n$-th root tending to $1$, and the Cauchy--Hadamard formula implies that each preserves the radius of convergence.

For fixed $a\in\D$, the modulus of the atom in~\eqref{pre:atom-pairing} lies between $(1-|a|)^L$ and $(1+|a|)^L$. Its product with $\overline b$ is thus integrable precisely when $b\in A_\omega^1$. In particular, the identity applies to each dilate $b_\rho$ of an arbitrary analytic function, since $b_\rho$ is bounded for $\rho<1$ and $\mu_0<\infty$. For $b\in A_\omega^1$, the circular mean of $z^n\overline{b(z)}$ on the circle $|z|=r$ equals $r^{2n}\overline{b_n}$. Radial integration then recovers the identity $\int_\D z^n\overline b\omega\dd A=\mu_n\overline{b_n}$.

Since $|a|<1$, the binomial series for $(1-\overline a z)^{-L}$ converges absolutely and uniformly on $\overline{\D}$. Termwise integration against $\overline b\omega\dd A$ is therefore permissible, and
\begin{align*}
 \int_\D\frac{\overline{b(z)}}{(1-\overline a z)^L}\omega(z)\dd A(z)
 &=\sum_{n\ge0}\binom{n+L-1}{n}\overline a^{n}\mu_n\overline{b_n}=\frac{\overline{\Gl b(a)}}{L-1}.
\end{align*}
Here $\binom{n+L-1}{n}=(n+L-1)!/((L-1)!n!)$. Multiplying both sides by $(1-|a|^2)^L$ produces~\eqref{pre:atom-pairing}. Now fix $0<R_0<1$ and choose $s$ such that $R_0<s^2<1$. For $|z|\le R_0$, $\zeta\in\D$, and $N\ge0$, the lower bound on moments gives
\[
 \sum_{n=N}^\infty\frac{|\overline z\zeta|^n}{\mu_n}
 \le \frac{1}{V(s)}\sum_{n=N}^\infty \left(\frac{R_0}{s^2}\right)^n
 =\frac{\left(\frac{R_0}{s^2}\right)^N}{V(s)\left(1-\frac{R_0}{s^2}\right)} .
\]
Setting $N=0$ supplies a uniform bound for $B_z^\omega(\zeta)$ on this region. For $u\in L_\omega^1$, integration against $|u|\omega\dd A$ multiplies the upper bound by $\|u\|_{1,\omega}$. This proves absolute convergence and locally uniform convergence of the integrated kernel series, and hence analyticity. For $u\in L_\omega^2$, the reproducing property and self-adjointness of $P_\omega$ identify the integral with $P_\omega u$.
\end{proof}

We need the following form of measurable Orlicz duality, for both area and discrete measures.

\begin{lemma}\label{pre:measurable-dual}
Let $\eta$ be a finite positive measure on $X$, and let $\Phi$ be a finite Young function. Suppose that $\Phi$ satisfies the global $\Delta_2$ condition and that $\Phi(t)/t\to\infty$ as $t\to\infty$. Then the dual of $L^\Phi(\eta)$ is $L^{\Phi^*}(\eta)$ under the pairing
\[
  \ell_g(f)
  = \int_X f\overline{g}\dd\eta,
  \qquad
  f\in L^\Phi(\eta),\quad g\in L^{\Phi^*}(\eta).
\]
The map $g\mapsto\ell_g$ is a conjugate-linear bijection, with representing functions identified up to equality $\eta$-almost everywhere. With the Luxemburg norm on each space,
\[
  \|g\|_{L^{\Phi^*}(\eta)}
  \le \|\ell_g\|
  \le 2\|g\|_{L^{\Phi^*}(\eta)}.
\]
No $\Delta_2$ assumption is required for $\Phi^*$.
\end{lemma}

\begin{proof}
We may assume without loss of generality that $\eta$ is complete. The $\Delta_2$ condition ensures that every $f\in L^\Phi(\eta)$ has finite modular at every positive scale, so $L^\Phi(\eta)$ coincides with its Orlicz heart. Let $\ell\in(L^\Phi(\eta))^*$. By the real representation theorem~\cite[\S2.1, Theorem~2.2 and the remark following (2.3)]{leonardEntropicProjections2010}, the real and imaginary parts of $\ell$ restricted to real-valued functions have unique real densities $g_1,g_2\in L^{\Phi^*}(\eta)$. Complex linearity then gives $\ell=\ell_{g_1-i g_2}$.

Since the Luxemburg norm depends only on $|f|$, choosing the phase of $f$ to agree with that of $g$ gives
\[
  \|\ell_g\|  = \sup \left\{      \int_X |fg|\dd\eta      :      \int_X \Phi(|f|)\dd\eta \le 1    \right\}.
\]
The right-hand side is the Orlicz (associate) norm of $g$. The standard comparison with the Luxemburg norm gives the stated norm bounds~\cite[\S3.3, Definition~2 and Proposition~4, (14)]{raoRenTheoryOrlicz1991}.
\end{proof}

\begin{lemma}\label{src:orlicz-projection} Let $\omega\in\widehat{\mathcal D}$, and let $\Phi$ be a finite $N$-function satisfying $\nabla_2$. The restriction of the orthogonal projection $P_\omega$ to $L_\omega^2\cap L_\omega^\Phi$ extends to a bounded operator $P_\omega:L_\omega^\Phi\to A_\omega^\Phi$. Its operator norm depends only on $\omega$ and $\Phi$.
\end{lemma}

Dong et al.~\cite[Corollary~20]{dongEmbeddingTheoremsWeighted2025} work with a weight of total mass one. For $\widetilde\omega=\omega/\mu_0$, we have $B_z^{\widetilde\omega}=\mu_0 B_z^\omega$, so $P_{\widetilde\omega}=P_\omega$. Since the measures differ by a positive constant, convex scaling gives equivalent Luxemburg norms.

When $\omega\in\mathcal D$, power estimates provide an alternative proof. Choose exponents $1<p_0<a_\Phi\le b_\Phi<p_1<\infty$, which is possible under the $\nabla_2$ condition. By~\cite[Theorem~9]{pelaezBergmanProjectionInduced2021}, the positive projection $P_\omega^+$ is bounded on $L_\omega^{p_i}$ for $i=0,1$. Applying Lemma~\ref{at:positive-interpolation} to $P_\omega^+$ together with the pointwise estimate $|P_\omega h|\le P_\omega^+|h|$ gives the required bound.

For standard weights with exponent $\alpha>-1$ on the unit ball, Tchoundja and Zhao~\cite[Proposition~2.6]{tchoundjaWeakFactorizationHankel2019} identify the dual of $A_\alpha^\Phi$ with $A_\alpha^{\Phi^*}$ whenever $\Phi\in\mathcal U$ satisfies $\nabla_2$. We use Lemma~\ref{src:orlicz-projection} to establish the analogous duality for weights $\omega\in\mathcal D$ on the disc.

\begin{lemma}\label{pre:strict-dual}
Let $\omega\in\mathcal D$, and let $\Phi$ be a finite Young function with global lower type $p$ and upper type $q$, where $1<p\le q<\infty$. The dual of $A_\omega^\Phi$ is $A_\omega^{\Phi^*}$ under the pairing
\[
  \Lambda_g(f)  = \int_\D f\overline{g}\omega\dd A,  \qquad  f\in A_\omega^\Phi,\quad g\in A_\omega^{\Phi^*}.
\]
The integral converges absolutely, and the map $g\mapsto\Lambda_g$ is a conjugate-linear bijection satisfying $\|\Lambda_g\|\asymp\|g\|_{\Phi^*,\omega}$. Moreover, the Bergman projection induces bounded maps
\[
  P_\omega\colon L_\omega^\Phi \to A_\omega^\Phi,  \qquad  P_\omega\colon L_\omega^{\Phi^*} \to A_\omega^{\Phi^*}.
\]
\end{lemma}

\begin{proof}
As in the proof of Lemma~\ref{pre:strict-factors}, the lower type condition $p>1$ implies that $\Phi$ is an $N$-function and that $\Phi^*\in\Delta_2$. The upper type $q$ gives $\Phi\in\Delta_2$. Since $\Phi^*$ is also an $N$-function and $\Phi^{**}=\Phi$, Lemma~\ref{src:orlicz-projection} supplies both projection bounds.

By~\eqref{pre:orlicz-holder}, the pairing converges absolutely and $\|\Lambda_g\|\le 2\|g\|_{\Phi^*,\omega}$. We make use of the identity
\[
  \langle f,h\rangle_\omega  = \langle f,P_\omega h\rangle_\omega,  \qquad
  f\in A_\omega^\Phi,\quad h\in L_\omega^{\Phi^*}.
\]
For $f\in\Pol$ and bounded $h$, both functions lie in $L_\omega^2$ because $\omega\dd A$ is a finite measure. The identity then follows from the self-adjointness of $P_\omega$ on $L_\omega^2$ and the fact that $P_\omega f=f$.

By~\eqref{pre:orlicz-holder} and the boundedness of $P_\omega$, both sides define continuous sesquilinear forms on $A_\omega^\Phi\times L_\omega^{\Phi^*}$. Polynomials are dense in $A_\omega^\Phi$ by Lemma~\ref{pre:topology}(iii), and bounded measurable functions are dense in $L_\omega^{\Phi^*}$ by truncation, since $\Phi^*\in\Delta_2$. The identity extends by density.

Now take $\Lambda\in(A_\omega^\Phi)^*$. By the Hahn--Banach theorem and Lemma~\ref{pre:measurable-dual}, there exists $h\in L_\omega^{\Phi^*}$ such that
\[
  \Lambda(f)=\langle f,h\rangle_\omega  \quad(f\in A_\omega^\Phi),  \qquad  \|h\|_{\Phi^*,\omega}\le\|\Lambda\|.
\]
Thus $g=P_\omega h$ represents the functional $\Lambda$. If $C_*$ denotes the operator norm of $P_\omega$ on $L_\omega^{\Phi^*}$, then
\[
  \|g\|_{\Phi^*,\omega}  \le C_*\|h\|_{\Phi^*,\omega}  \le C_*\|\Lambda\|.
\]

Finally, every $g\in A_\omega^{\Phi^*}$ belongs to $A_\omega^1$ by~\eqref{pre:orlicz-holder}. Radial integration yields $\Lambda_g(z^n)=\mu_n\overline{g_n}$ for $n\ge0$. Since all $\mu_n>0$, these coefficients determine $g$ uniquely.
\end{proof}

At the endpoint, we use the little Bloch space $\littleB$ as a predual of $A_\omega^1$. Recall that $\littleB$ is the closure of $\Pol$ in the Bloch norm~\cite[Proposition~3.10]{zhuSpacesHolomorphicUnitBall2005}.

\begin{lemma}\label{pre:bloch-duality}
Let $\omega\in\mathcal D$. The dual of $A_\omega^1$ is $\Bloch$ under the Abel pairing, defined for $f\in A_\omega^1$ and $g\in\Bloch$ by
\[\langle f,g\rangle_\omega = \lim_{r\uparrow 1}\int_\D f_r\overline{g}\omega\dd A = \lim_{r\uparrow 1}\int_\D f\overline{g_r}\omega\dd A.\]
The dual of $\littleB$ is $A_\omega^1$ under the conjugate pairing $(g,f)\mapsto\overline{\langle f,g\rangle_\omega}$. Both identifications are conjugate-linear. In each case the norm of the functional is equivalent to the norm of its representing function, with constants depending only on $\omega$. In particular, for every $f\in A_\omega^1$,
\[
  \|f\|_{1,\omega}  \asymp \sup \left\{    \left|\int_\D f\overline{P}\omega\dd A\right|    :
    P\in\Pol,\quad \|P\|_\Bloch \le 1  \right\}.
\]
\end{lemma}

\begin{proof}
The two duality identifications are due to Pel\'aez and R\"atty\"a~\cite[Theorem~3]{pelaezBergmanProjectionInduced2021}. To justify that either argument may be dilated, fix $0<r<1$. By Lemma~\ref{pre:bloch-estimate}, $g\in A_\omega^2\subset A_\omega^1$. Since $f_r$ and $g_r$ are bounded, both $f_r\overline g$ and $f\overline{g_r}$ are integrable against $\omega\dd A$. On each circle $|z|=s<1$, the two products share the same circular mean $\sum_{n\ge0}f_n\overline{g_n}r^ns^{2n}$, where $f_n$ and $g_n$ denote the respective Taylor coefficients. Radial integration therefore equates the two integrals.

By the second duality, $\|f\|_{1,\omega}$ is comparable to the supremum of $|\langle f,g\rangle_\omega|$ over the unit ball of $\littleB$. Since polynomials are dense in $\littleB$, the supremum is unchanged if we restrict it to polynomials of Bloch norm at most one. For $P\in\Pol$, $P_r\to P$ uniformly on $\overline{\D}$, so the second expression for the pairing gives $\langle f,P\rangle_\omega= \int_\D f\overline{P}\omega\dd A.$
\end{proof}

For $\Phi\in\mathcal L$, define $\rho_\Phi(t)=1/\big[t\Phi^{-1}(1/t)\big]$ for $t>0$. From the definitions of $w_L$ and $S_{\Phi,L}$,
\[
 S_{\Phi,L}(b)=\sup_{z\in\D} \frac{w_L(z)|(\mathcal G_L b)(z)|}{\rho_\Phi(m_\omega(z))}.
\]
For sufficiently large $L$, the condition $S_{\Phi,L}(b)<\infty$ describes the analytic dual symbol class under the original pairing. For the standard disc weight $\omega_\alpha(z)=(\alpha+1)(1-|z|^2)^\alpha$, $\alpha>-1$, Sehba and Tchoundja identified the dual space with their weighted Lipschitz space $\Gamma_{\alpha,\rho_\Phi}$~\cite[Theorem~1.1]{sehbaDualityLarge2017}. Under the hypotheses of their theorem, the pairing $\langle\cdot,\cdot\rangle_\omega$ yields the same analytic symbols in both characterizations, with equivalent norms.

\begin{proposition}\label{h:concave-dual}
Let $\omega\in\mathcal D$ and $\Phi\in\mathcal L_p$, $0<p\le1$. For every integer $L\ge2$ with $Lp>1+\eta_0$, where $\eta_0$ is as in Lemma~\ref{pre:external-radial-powers}, the map $b\mapsto\Lambda_b$ is a conjugate-linear bijection from $\{b\in\Holo:S_{\Phi,L}(b)<\infty\}$ onto $(A_\omega^\Phi)^*$. In particular, the polynomial moment functional associated with $b\in\Holo$ extends continuously to $A_\omega^\Phi$ if and only if $S_{\Phi,L}(b)<\infty$. Every such $b$ lies in $A_\omega^2$, and the extended functional takes the form
\[
 \Lambda_b(F)=\lim_{r\uparrow1}\int_\D F_r\overline b\omega\dd A \qquad(F\in A_\omega^\Phi).
\]
Moreover, $\|\Lambda_b\|_{(A_\omega^\Phi)^*}\asymp S_{\Phi,L}(b)$. The comparison constants may depend on $\omega$, $\Phi$, and $L$.
\end{proposition}

\begin{proof}
Fix $\Lambda\in(A_\omega^\Phi)^*$. The measure $\omega\dd A$ is finite, and $\Phi(t)\le\Phi(1)(1+t)$. Lemma~\ref{pre:modular}(ii) then supplies continuous inclusions $A_\omega^2\hookrightarrow A_\omega^1\hookrightarrow A_\omega^\Phi$. The restriction of $\Lambda$ to the Hilbert space $A_\omega^2$ is continuous. By the Riesz representation theorem, it has a unique representative $b\in A_\omega^2$. Its Taylor coefficients satisfy $\mu_n\overline{b_n}=\Lambda(z^n)$, since $\mu_n>0$. Consequently, any analytic symbol whose moment functional extends to $\Lambda$ must coincide with $b$. For $F\in A_\omega^\Phi$, each dilate $F_r$ belongs to $H^\infty\subset A_\omega^2$, and $F_r\to F$ in $A_\omega^\Phi$ by Lemma~\ref{pre:topology}(iii). Hence
\[
 \Lambda(F)=\lim_{r\uparrow1}\Lambda(F_r)           =\lim_{r\uparrow1}\int_\D F_r\overline b\omega\dd A.
\]

Take an integer $L\ge2$ such that $Lp>1+\eta_0$, where $\eta_0$ is the constant from Lemma~\ref{pre:external-radial-powers}. For $a\in\D$, set $h_a(z)=(1-|a|^2)/(1-\overline a z)$. Since $h_a^L\in H^\infty$, identity \eqref{pre:atom-pairing} together with Lemma~\ref{pre:kernel-test} gives
\[
 \frac{(1-|a|^2)^L}{L-1}\Phi^{-1}\!\left(\frac{1}{m_\omega(a)}\right)       |\mathcal G_L b(a)|
 =\Phi^{-1}\!\left(\frac{1}{m_\omega(a)}\right)|\Lambda(h_a^L)| \lesssim\|\Lambda\|.
\]
Taking the supremum over all $a\in\D$ yields the required upper bound for $S_{\Phi,L}(b)$.

For the converse, we prove an estimate that holds for every integer $j\ge2$.
Let $b\in\Holo$ satisfy $S_{\Phi,j}(b)<\infty$, and let $K_\Phi$ denote the lower-type constant associated with exponent $p$. We claim that
\begin{equation}\label{h:lower-moment-bound}
 |\Lambda_b(P)|\lesssim_{\omega,p,K_\Phi} (j-1)S_{\Phi,j}(b)\|P\|_{\Phi,\omega},\qquad P\in\Pol .
\end{equation}
Write $Q_i$ for the polar rectangles introduced in Section~\ref{at:grid}, $\zeta_i$ for their polar midpoints, $m_i=m_\omega(\zeta_i)$, and $u_i=\Phi^{-1}(1/m_i)$. To keep track of constants in \eqref{at:mother-sampling}, define $J(t)=\int_0^t\Phi(x)\dd x/x$. Since $\Phi(x)/x$ is nonincreasing, $J(t)\ge\Phi(t)$. The lower-type estimate gives $J(t)\le(K_\Phi/p)\Phi(t)$. Moreover, $(J(e^x))'=\Phi(e^x)$ is positive and increasing. Thus $x\mapsto J(e^x)$ is increasing and convex, and $J(|P|/\lambda)$ is subharmonic (with the continuous extension at the zeros of $P$). Applying the submean argument in Lemma~\ref{at:sampling} to $J(|P|/\lambda)$ and using $\Phi\asymp J$ gives the sampling estimate \eqref{at:mother-sampling}, with constants depending only on $\omega$, $p$, and $K_\Phi$.

Choose $\lambda_0>\|P\|_{\Phi,\omega}$. Using the sampling construction at level $\lambda_0$ and the lower-type property, we may set $\lambda=C\lambda_0$ with $C\ge1$ depending only on $\omega$, $p$, and $K_\Phi$, such that $\sum_i d_i\le1$, where $d_i=m_i\Phi(\sup_{Q_i}|P|/\lambda)$. On $Q_i$ we have $|Q_i|\asymp(1-|z|^2)^2$ and $m_\omega(z)\asymp m_i$. The lower-type estimate implies that $\Phi^{-1}(c u)\asymp\Phi^{-1}(u)$ for each fixed $c>0$, with constants controlled by $p$, $K_\Phi$, and $c$. In particular, $\Phi^{-1}(1/m_\omega(z))\asymp u_i$ on $Q_i$. These comparisons give the first inequality below. The second follows from $d_i\le1$ and $\Phi^{-1}(d_i/m_i)\le d_i u_i$, which is Lemma~\ref{pre:modular}(iii).
\[
 \int_{Q_i}\frac{|P(z)|\dd A(z)} {(1-|z|^2)^2\Phi^{-1}\!\left(\frac{1}{m_\omega(z)}\right)}
 \lesssim_{\omega,p,K_\Phi}\frac{\sup_{Q_i}|P|}{u_i} \le\lambda d_i .
\]
Summing over $i$ and letting $\lambda_0\downarrow\|P\|_{\Phi,\omega}$, we obtain 
\[
 \int_\D\frac{|P(z)|\dd A(z)} {(1-|z|^2)^2\Phi^{-1}(1/m_\omega(z))} \lesssim_{\omega,p,K_\Phi}\|P\|_{\Phi,\omega}.
\]
Since
\[
 |\mathcal G_j b(z)|(1-|z|^2)^{j-2} \le\frac{(j-1)S_{\Phi,j}(b)} {(1-|z|^2)^2\Phi^{-1}(1/m_\omega(z))},
\]
the integral on the right-hand side of the following identity is absolutely convergent:
\[
 \Lambda_b(P)=\int_\D P(z)\overline{\mathcal G_j b(z)}               (1-|z|^2)^{j-2}\dd A(z).
\]
For the identity, integrate first on inner discs and then let their radii tend to one. Angular integration leaves only the degrees occurring in $P$. For each such degree $n$, the moment $\int_\D |z|^{2n}(1-|z|^2)^{j-2}\dd A(z)=n!(j-2)!/(n+j-1)!$ cancels the factorial factor in $\mathcal G_j$, leaving $P_n\mu_n\overline{b_n}$. The integral estimate now gives \eqref{h:lower-moment-bound}.

By polynomial density and completeness of the scalar field, the moment functional extends uniquely. Its restriction to $A_\omega^2$ has a representing function $u\in A_\omega^2$, just as at the beginning of the proof. Since $\mu_n\overline{u_n}=\Lambda_b(z^n)=\mu_n\overline{b_n}$ and $\mu_n>0$, we obtain $u=b$. The Abel formula follows from this restriction together with radial dilations.
\end{proof}

\begin{proposition}\label{thm:intro-duality}
Let $\omega\in\mathcal D$, let $\Gamma$ be a finite Young function satisfying the $\Delta_2$ condition, and set $\Psi=\Gamma^*$. For a sufficiently large integer $L$ chosen in terms of $\omega$ and $\Gamma$, every continuous linear functional on $A_\omega^\Gamma$ admits a unique analytic representative $b$ such that $w_L\mathcal G_L b\in L_\omega^\Psi$. Conversely, every such $b$ defines a continuous functional. The two Abel descriptions coincide:
\[
 \Lambda_b(F)=\lim_{r\uparrow1}\int_\D F_r\overline b\omega\dd A             =\lim_{r\uparrow1}\int_\D F\overline{b_r}\omega\dd A,
 \qquad F\in A_\omega^\Gamma.
\]
The norms satisfy the equivalences
\[
 \|\Lambda_b\|_{(A_\omega^\Gamma)^*} \asymp\|w_L\mathcal G_L b\|_{L_\omega^\Psi} \asymp\|w_L\mathcal G_L b\|_{L^\Psi(\nu)}.
\]
Every representative belongs to $A_\omega^1$. For some choices of $\omega$ and $\Gamma$, the class of representatives contains symbols outside $A_\omega^2$. If $\lim_{t\to\infty}\Gamma(t)/t<\infty$, then the representative class is the Bloch space, with equivalent norms. If instead $\Gamma(t)/t\to\infty$, then $\Psi$ is finite and may vanish on an initial interval. The symbol correspondence is conjugate-linear.
\end{proposition}

On the unweighted unit disc, Deng and Zheng~\cite[Definitions~1--2 and~5, Theorem~8]{dengAnalyticOrliczBesov1993} identified $(A^\Gamma)^*$ with the analytic Orlicz--Besov space $B_\Psi$ whenever $\Gamma$ satisfies the doubling condition at infinity. Their complementary function $\Psi=\Gamma^*$ may take the value $+\infty$ and need not itself be doubling. With normalized area measure, both pairings produce the value
$ \frac{\overline{b_n}}{n+1}$
when tested against $z^n$. By polynomial density and uniqueness of the representative, for all sufficiently large fixed $L$,
\[
 \begin{aligned}
  \|b\|_{B_\Psi}  &=|b(0)|+|b'(0)|    +\bigl\|(1-|z|^2)^2b''(z)\bigr\|_{L^\Psi(dA)}\asymp\|w_L\mathcal G_L b\|_{L^\Psi(dA)}.
 \end{aligned}
\]
The comparison constants may depend on $\Gamma$ and $L$, but not on $b$.

The proof of Proposition~\ref{thm:intro-duality} uses a continuous synthesis operator and a right inverse. We compare $\omega\dd A$ and $\nu$ on whole annuli, since small sampling discs may have zero $\omega\dd A$-mass.

\begin{lemma}\label{pre:finite-measure} Let $(X,\eta)$ be a finite positive measure space. Let $\Phi_1,\Phi_2$ be finite Young functions, write $\Psi_i=\Phi_i^*$, and suppose that
\[ \Phi_1(t)\asymp\Phi_2(t)\]
for all sufficiently large $t$. Then $L^{\Phi_1}(\eta)=L^{\Phi_2}(\eta)$ with equivalent Luxemburg norms. If $\Phi_1(t)/t\to\infty$ as $t\to\infty$, then $\Psi_1$ and $\Psi_2$ are finite, $L^{\Psi_1}(\eta)=L^{\Psi_2}(\eta)$ with equivalent Luxemburg norms, and $\Psi_1\in\Delta_2^\infty$ if and only if $\Psi_2\in\Delta_2^\infty$.
\end{lemma}

\begin{proof}
The comparison at infinity and continuity on bounded intervals give constants $0<c_1\le c_2$ and $C\ge0$ such that \[c_1\Phi_1(t)-C\le \Phi_2(t)\le c_2\Phi_1(t)+C\]
 for all $t\ge0$. Taking complementary functions reverses these inequalities, giving
\[
 c_2 \Psi_1\!\left(\frac{s}{c_2}\right)-C\le \Psi_2(s)\le c_1 \Psi_1\!\left(\frac{s}{c_1}\right)+C,\qquad s\ge0.
\]

If $\int_X \Phi_1(|u|/\lambda)\dd\eta\le1$ for some $\lambda>0$, then \[\int_X \Phi_2(|u|/\lambda)\dd\eta\le c_2+C\eta(X).\] Convexity ensures that $K\lambda$ is admissible for $\Phi_2$, where $K=\max\{1,c_2+C\eta(X)\}$. Taking infima and swapping the roles of $\Phi_1$ and $\Phi_2$ gives the first norm equivalence; see also~\cite[Corollary~3.2.7]{harjulehtoHastoOrlicz2019}.

When $\Phi_1(t)/t\to\infty$, the same holds for $\Phi_2(t)/t$, and both complementary functions are finite. If $\lambda$ is admissible for $\Psi_1$, the upper conjugate bound gives a $\Psi_2$-modular estimate at scale $\lambda/c_1$ bounded by $c_1+C\eta(X)$. Convex scaling and the corresponding estimate with the indices interchanged give the complementary norm equivalence. If $\Psi_1\in\Delta_2^\infty$, then
\[
 \Psi_2(2s)\lesssim \Psi_1\!\left(\frac{2s}{c_1}\right)\lesssim \Psi_1\!\left(\frac{s}{c_2}\right)\lesssim \Psi_2(s)
 \qquad(s\ \text{sufficiently large}).
\]
The middle inequality follows from iterated doubling. The remaining two follow from the conjugate estimates, since both complementary functions tend to infinity. Interchanging $\Phi_1$ and $\Phi_2$ proves the converse.
\end{proof}

\begin{lemma}\label{h:continuous-retraction}
Let $\omega\in\mathcal D$, and let $\Gamma$ be a finite Young function satisfying the global $\Delta_2$ condition. For every sufficiently large integer $L$, the operators
\[
 \begin{aligned}
 \mathcal T f(z)  &=\int_\D f(\zeta)    \frac{(1-|\zeta|^2)^L}         {m_\omega(\zeta)(1-\overline\zeta z)^L}\dd\nu(\zeta),\\
 \mathcal JF(\zeta)  &=\frac{L-1}{(1+|\zeta|)^2}F(\zeta)
 \end{aligned}
\]
are bounded from $L^\Gamma(\nu)$ to $A_\omega^\Gamma$ and from $A_\omega^\Gamma$ to $L^\Gamma(\nu)$, respectively, and
$\mathcal T\mathcal J=I$ on $A_\omega^\Gamma$.
\end{lemma}

\begin{proof} Since $1\le a_\Gamma\le b_\Gamma<\infty$, choose $0<p_0<1$ and $b_\Gamma<p_1<\infty$. Take $L$ large enough for Lemma~\ref{at:synthesis}, and impose the extra condition $L>2+\beta$, where $\beta$ appears in \eqref{pre:tail-powers}. By \eqref{pre:tail-powers} with $r=0$, $m_\omega(\zeta)\gtrsim(1-|\zeta|)^{1+\beta}$. For $|z|\le R_0<1$, the kernel is therefore bounded in modulus by $C_{R_0}(1-|\zeta|)^{L-1-\beta}$, uniformly in $\zeta$. Since $L>1+\beta$ and $L^\Gamma(\nu)\hookrightarrow L^1(\nu)$, the integral is absolutely convergent and defines a holomorphic function by dominated convergence on compact subsets (or Morera's theorem).

For each polar rectangle $Q=Q_{j,l}$, let $\zeta_Q$ denote its polar midpoint and set
\[ m_Q=m_\omega(\zeta_Q).\]
 The kernel comparison following \eqref{at:positive-power}, together with $m_\omega(\zeta)\asymp m_Q$ on $Q$, shows that the modulus of the synthesis kernel at $\zeta\in Q$ is comparable to its value at $\zeta_Q$, uniformly in $z\in\D$. From the density property of $\nu$ and \eqref{at:fine-grid}, $\nu(Q)\le Bm_Q$ for some fixed $B\ge1$. Put
\[ c_Q=\frac{1}{m_Q}\int_Q|f|\dd\nu.\]
 The measure $\nu|_Q/(Bm_Q)$ has total mass at most one. Apply Jensen's inequality after adding the missing mass at a point where the integrand is zero. For $\lambda>0$, this yields
\[
 m_Q\Gamma\!\left(\frac{c_Q}{B\lambda}\right) \le \frac{1}{B}\int_Q\Gamma\!\left(\frac{|f|}{\lambda}\right)\dd\nu .
\]
Summing over $Q$ and taking the infimum over admissible $\lambda$ gives $$\|(c_Q)_Q\|_{\ell^\Gamma(m_\omega)}\le B\|f\|_{L^\Gamma(\nu)},$$ where the sequence measure assigns mass $m_Q$ to $\zeta_Q$. The kernel comparison then gives
\[
 |\mathcal T f(z)|\lesssim \sum_Q c_Q\left|\frac{1-|\zeta_Q|^2}                           {1-\overline{\zeta_Q}z}\right|^L .
\]
The estimate for the sum of kernel moduli at the polar midpoints from Lemma~\ref{at:synthesis} now implies $\|\mathcal T f\|_{\Gamma,\omega}\lesssim\|f\|_{L^\Gamma(\nu)}$.

For $F\in A_\omega^\Gamma$, the function $\Gamma(|F|/\lambda)$ is subharmonic for every $\lambda>0$. Summing the annular comparison from Lemma~\ref{pre:subharmonic} and absorbing its constant into the scale by convexity gives
\[
 \|F\|_{L^\Gamma(\nu)}\lesssim\|F\|_{\Gamma,\omega}.
\]
The bounded multiplier $(L-1)/(1+|\zeta|)^2$ therefore makes $\mathcal J$ bounded.

It remains to verify $\mathcal T\mathcal J=I$. Since $A_\omega^\Gamma\hookrightarrow A_\omega^1$, the subharmonic estimate in Lemma~\ref{pre:subharmonic} gives
\[
 |F(z)|\lesssim\frac{\|F\|_{1,\omega}}{m_\omega(z)} \lesssim\|F\|_{1,\omega}(1-|z|)^{-1-\beta}.
\]
Thus $F\in A_{\omega_{L-2}}^1$ because $L>2+\beta$. Substituting the definitions of $\nu$ and $\mathcal J$ into $\mathcal T\mathcal JF$ and applying Lemma~\ref{ext:standard-reproduction} with $s=1$, we obtain 
\[
 \mathcal T\mathcal JF(z) =(L-1)\int_\D \frac{F(\zeta)(1-|\zeta|^2)^{L-2}}      {(1-\overline\zeta z)^L}\dd A(\zeta) =F(z).
\]
For fixed $z\in\D$, absolute convergence follows from $F\in A_{\omega_{L-2}}^1$.
\end{proof}

\begin{lemma}\label{h:area-measure-comparison} Let $\omega\in\mathcal D$, let $\Gamma$ be a finite Young function satisfying the global $\Delta_2$ condition and superlinearity at infinity, and set $\Psi=\Gamma^*$. For every fixed integer $L\ge2$ and every $G\in\Holo$,
\[
 \|w_LG\|_{L^\Psi(\nu)} \asymp\|w_LG\|_{L_\omega^\Psi}.
\]
Either side may be infinite. The constants do not depend on $G$.
\end{lemma}

\begin{proof} Let $(\eta_1,\eta_2)$ be either ordering of the pair $(\omega\dd A,\nu)$. Write $A_j=\{z\in\D:r_j\le|z|<r_{j+1}\}$. Lemmas~\ref{pre:tail-geometry} and~\ref{pre:auxiliary-measure} give
\[
 \eta_1(A_j)\asymp V(r_j)\asymp V(r_{j+1})             \asymp\eta_2(A_{j+1}).
\]
Both measures have positive mass on each $A_j$. By \eqref{pre:tail-powers}, there exists $D\ge1$ such that \[D^{-1}w_L(r_j)\le w_L(r)\le Dw_L(r_j)\]
 whenever $r_j\le r\le r_{j+2}$, uniformly in $j$.

Fix $j$ and $\lambda>0$, and define
\[ u_j(z)=\Psi\!\left(\frac{w_L(r_j)|G(z)|}{D\lambda}\right).\]
 Since $u_j$ is subharmonic, its circular mean $U_j(r)=M_1(r,u_j)$ is nondecreasing. Comparing the two annular averages of $u_j$ with $U_j(r_{j+1})$, as in the proof of Lemma~\ref{pre:subharmonic}, and using the bounds on $w_L$, we obtain
\[
 \begin{aligned}
 \int_{A_j}\Psi\!\left(\frac{w_L|G|}{D^2\lambda}\right)\dd\eta_1
 &\le \eta_1(A_j)U_j(r_{j+1})\lesssim \eta_2(A_{j+1})U_j(r_{j+1})\\
 &\le \int_{A_{j+1}}\Psi\!\left(\frac{w_L|G|}{\lambda}\right)\dd\eta_2 .
 \end{aligned}
\]
Summing over $j$ and using convexity, $\Psi(t/c)\le\Psi(t)/c$ for $c\ge1$, to absorb the comparison constant into the scale, we obtain \[\|w_LG\|_{L^\Psi(\eta_1)}\lesssim\|w_LG\|_{L^\Psi(\eta_2)}.\] Interchanging the measures proves the reverse inequality.
\end{proof}

\begin{lemma}\label{h:finite-slope-symbol}
Let $\omega\in\mathcal D$. There exists an integer $L_0=L_0(\omega)\ge 2$ such that, for every integer $L\ge L_0$ and every $b\in\Holo$, the boundedness of $w_L|\Gl b|$ on $\D$ and its essential boundedness with respect to $\omega\dd A$ are both equivalent to $b\in\Bloch$. In this case,
\[
\|b\|_{\Bloch}\asymp\sup_{z\in\D} w_L(z)|\Gl b(z)|\asymp\|w_L\Gl b\|_{L^\infty(\omega\dd A)}.
\]
The comparison constants may depend on $\omega$ and $L$.
\end{lemma}

\begin{proof} Set $G=\Gl b$. For $\Phi(t)=t$, the quantity $S_{\Phi,L}(b)$ in Proposition~\ref{h:concave-dual} equals $\sup_{\D}w_L|G|$. It is finite exactly when $\Lambda_b$ extends continuously to $A_\omega^1$, and in that case it is comparable to $\|\Lambda_b\|_{(A_\omega^1)^*}$. Lemma~\ref{pre:bloch-duality} identifies this dual space with $\Bloch$ under the same pairing. Testing against the monomials $z^n$ identifies the two representatives coefficientwise, since $\mu_n>0$. See also~\cite[pp.~9--10]{duanTwoWeightHankel2023}.

Let $M=\|w_LG\|_{L^\infty(\omega\dd A)}$ and suppose $M<\infty$. Choose $K,\theta$ as in Lemma~\ref{pre:tail-geometry}. For $0\le r<1$, define $R=1-(1-r)/K$. Then
\[
\int_r^R v(t)\dd t=V(r)-V(R)\ge (1-\theta)V(r)>0.
\]
For $v(s)\dd s$-almost every $s$, Fubini's theorem yields
\[
w_L(s)|G(s\xi)|\le M
\]
for $\sigma$-almost every $\xi\in\mathbb T$. Fix such an $s\in(r,R)$. By continuity in $\xi$, the bound holds on the whole circle of radius $s$.

By the maximum modulus principle,
\[
\begin{aligned}
w_L(r)\max_{|z|=r}|G(z)|
&\le \frac{w_L(r)}{w_L(s)}M=\left(\frac{1-r^2}{1-s^2}\right)^L   \frac{(1-s)V(s)}{(1-r)V(r)}M\le K^L M.
\end{aligned}
\]
Indeed, $1-s\ge (1-r)/K$ and $1+r\le 1+s$, while $V(s)\le V(r)$. Taking the supremum over $0\le r<1$ yields the required upper bound. The reverse inequality $M\le\sup_{\D}w_L|G|$ follows directly from the definition of essential supremum.
\end{proof}

\begin{proof}[Proof of Proposition~\ref{thm:intro-duality}] Suppose first that
\[
\lim_{t\to\infty}\frac{\Gamma(t)}{t}=\infty.
\]
Then $\Psi=\Gamma^*$ is finite, though it may vanish on some initial interval. Fix $L$ as in Lemma~\ref{h:continuous-retraction}.
 
Let $\Lambda\in(A_\omega^\Gamma)^*$. Define
\[
b_n=\frac{\overline{\Lambda(z^n)}}{\mu_n},\qquad|b_n|\le\frac{\|\Lambda\|\|1\|_{\Gamma,\omega}}{\mu_n}.
\]
Since $\mu_n^{1/n}\to1$ by Lemma~\ref{pre:original-moments}, the series $\sum_{n\ge0}b_nz^n$ defines an analytic function on $\D$. Any moment representative of $\Lambda$ must have these coefficients.

Lemma~\ref{pre:measurable-dual} produces a density $g\in L^\Psi(\nu)$ for $\Lambda\mathcal T$, satisfying
\[
(\Lambda\mathcal T)(f)=\int_\D f\overline g\dd\nu,\qquad \|g\|_{L^\Psi(\nu)}\le\|\mathcal T\|\|\Lambda\|.
\]
To identify $g$, take a bounded measurable function $f$ supported in $\{|\zeta|\le R\}$ with $R<1$, and set
\[
\kappa_L(\zeta)=\frac{(1-|\zeta|^2)^L}{m_\omega(\zeta)}.
\]
The binomial kernel series converges absolutely in $H^\infty$, uniformly for $|\zeta|\le R$. On this compact disc $\kappa_L$ is bounded. Thus the integrated series converges in $H^\infty$ and hence in $A_\omega^\Gamma$. Applying $\Lambda$ termwise gives
\[
\begin{aligned}
(\Lambda\mathcal T)(f)&=\int_\D f(\zeta)\kappa_L(\zeta)
  \sum_{n\ge0}\binom{n+L-1}{n}\overline\zeta^{n}\Lambda(z^n)\dd\nu(\zeta)=\int_\D f\overline{w_L\Gl b}\dd\nu.
\end{aligned}
\]
The last equality follows from $\Lambda(z^n)=\mu_n\overline{b_n}$ and $\binom{n+L-1}{n}\mu_n b_n=(\Gl b)_n/(L-1)$. Testing against indicator functions of measurable subsets inside each inner disc shows that $g=w_L\Gl b$ almost everywhere.

Write $h=w_L\Gl b$. The identity $\mathcal T\mathcal J=I$ gives, for every $F\in A_\omega^\Gamma$,
\[
\Lambda(F)=\int_\D \mathcal JF\overline h\dd\nu,\qquad\|\Lambda\|\le 2\|\mathcal J\|\|h\|_{L^\Psi(\nu)}.
\]
Combined with the density bound above, this establishes the two norm inequalities for representatives of continuous linear functionals.

Let $b\in\Holo$ satisfy $h=w_L\Gl b\in L^\Psi(\nu)$. By the Orlicz--Hölder inequality, the same integral defines a bounded functional $\widetilde\Lambda$ on $A_\omega^\Gamma$. Substituting the radial factors yields the absolutely convergent integral
\[
\widetilde\Lambda(F)=\int_\D F(z)\overline{\Gl b(z)}  (1-|z|^2)^{L-2}\dd A(z).
\]
For $P\in\Pol$, the coefficient computation from the proof of Proposition~\ref{h:concave-dual}, with $j=L$, gives \[\widetilde\Lambda(P)=\sum_n P_n\mu_n\overline{b_n}=\Lambda_b(P).\] Density of polynomials identifies $\widetilde\Lambda$ with the unique continuous extension of the moment functional. Lemma~\ref{h:area-measure-comparison} supplies the equivalent norm formulation with respect to $\omega\dd A$.

Set
\[
\Gamma_2(t)=\Gamma(t^2).
\]
The function $\Gamma_2$ is a finite Young function of lower type $2$ and finite upper type. Since $\Gamma(t)\le\Gamma(1)+\Gamma_2(t)$ for $t\ge0$, convex scaling on the finite measure space gives $A_\omega^{\Gamma_2}\hookrightarrow A_\omega^\Gamma$. By Lemma~\ref{pre:strict-dual}, the restriction of $\Lambda_b$ to $A_\omega^{\Gamma_2}$ has a representative $u\in A_\omega^{(\Gamma_2)^*}\subset A_\omega^1$. Testing against $z^n$ gives $\mu_n\overline{u_n}=\mu_n\overline{b_n}$, so $u=b$. In particular, $b\in A_\omega^1$.

For $F\in A_\omega^\Gamma$ and $0<r<1$, both $F_r\overline b$ and $F\overline{b_r}$ are integrable with respect to $\omega\dd A$. By angular integration, the two products have the same circular mean on every circle centered at the origin. Since the bounded function $F_r$ belongs to $A_\omega^{\Gamma_2}$, the restriction property just obtained gives
\[
\int_\D F\overline{b_r}\omega\dd A=\int_\D F_r\overline b\omega\dd A=\Lambda_b(F_r).
\]
Because $F_r\to F$ in $A_\omega^\Gamma$, these identities yield both Abel formulas.

Now suppose
\[
\ell_\infty=\lim_{t\to\infty}\frac{\Gamma(t)}{t}\in(0,\infty).
\]
Then $\Gamma(t)\asymp t$ at infinity, so Lemma~\ref{pre:finite-measure} identifies $A_\omega^\Gamma$ with $A_\omega^1$ under equivalent norms. The complementary function $\Psi$ is finite below $\ell_\infty$ and infinite above it. Consequently, for either measure $\eta=\omega\dd A$ or $\eta=\nu$, every admissible scale $\lambda$ satisfies $\|v\|_{L^\infty(\eta)}\le\ell_\infty\lambda$. Conversely, choose $0<s_0<\ell_\infty$, so $\Psi(s_0)<\infty$. For either $\eta=\omega\dd A$ or $\eta=\nu$, convexity implies
\[
\int_\D\Psi\left(\frac{s_0|v|}{C_\eta\|v\|_\infty}\right)\dd\eta\le 1,\qquad C_\eta=\max\{1,\Psi(s_0)\eta(\D)\},
\]
where $\|v\|_\infty=\|v\|_{L^\infty(\eta)}$ and $0<\|v\|_\infty<\infty$. The zero function is immediate. Hence $L^\Psi(\eta)=L^\infty(\eta)$ with equivalent norms. Lemma~\ref{h:finite-slope-symbol} compares $\|w_L\Gl b\|_{L^\infty(\omega\dd A)}$ with $\|b\|_\Bloch$. For the measure $\nu$, essential suprema and pointwise suprema coincide because its density is positive and $w_L|\Gl b|$ is continuous. Lemma~\ref{pre:bloch-duality} then gives the full dual description, the norm comparisons, and the two Abel formulas in this case.
\end{proof}

\begin{corollary} \label{h:discrete-dual}\label{h:continuous-dual} Let $\omega\in\mathcal D$, let $\Gamma$ be a finite $N$-function satisfying the global $\Delta_2$ condition, and set $\Psi=\Gamma^*$. Fix a sufficiently large $L$, choose centers $a_k$ and a right inverse $R$ for $\Gamma$ as in Lemma~\ref{at:retraction}. For every $b\in\Holo$, define
\begin{equation}\label{h:radial-discrete}
D_L(b)=\sup_{0\le\rho<1}\left\|\{w_L(a_k)(\Gl b)(\rho a_k)\}_k\right\|_{\ell^\Psi(m_\omega)}.
\end{equation}
This quantity is comparable to both $\|w_L\Gl b\|_{L^\Psi(\nu)}$ and $\|w_L\Gl b\|_{L_\omega^\Psi}$, with $+\infty$ permitted. These quantities are finite exactly when $\Lambda_b$ extends continuously to $A_\omega^\Gamma$, and in that case they are comparable to the functional norm of the extension.
\end{corollary}

\begin{proof} Write $G=\Gl b$ and $m_k=m_\omega(a_k)$. For the fixed subdivision parameter $H$, separation of the centers (Section~\ref{at:grid}) allows us to choose $0<\varepsilon<1$ such that the discs $D_k=\{z\in\D:|z-a_k|<\varepsilon(1-|a_k|)\}$ have bounded overlap. The local estimates in the proof of Lemma~\ref{pre:auxiliary-measure} give $\dd\nu\asymp m_k\dd A/|D_k|$ and $w_L(z)\asymp w_L(a_k)$ on $D_k$, where $|D_k|$ denotes the normalized area. Choose $C\ge 1$ so that $w_L(a_k)/C\le w_L(z)$ on each $D_k$. For every $\lambda>0$, the submean inequality applied on $D_k$ to the subharmonic function $\Psi(w_L(a_k)|G|/(C\lambda))$ yields
\[
\sum_k m_k\Psi\left(\frac{w_L(a_k)|G(a_k)|}{C\lambda}\right) \le C'\int_\D\Psi\left(\frac{w_L|G|}{\lambda}\right)\dd\nu.
\]
If the integral is at most one, then $C\max\{1,C'\}\lambda$ is admissible for the sequence, since $\Psi(t/c)\le\Psi(t)/c$ whenever $c\ge 1$.

Taking the infimum over admissible $\lambda$,
\begin{equation}\label{h:continuous-sampling}
\bigl\|\{w_L(a_k)G(a_k)\}_k\bigr\|_{\ell^\Psi(m_\omega)}\lesssim \|w_LG\|_{L^\Psi(\nu)}.
\end{equation}
For $0\le\rho<1$, set $G_\rho(z)=G(\rho z)$. For each fixed radius $s$, regard $w_L(s)$ as a constant. The circular mean of $\Psi(w_L(s)|G|/\lambda)$ at radius $\rho s$ is bounded by its mean at radius $s$, by subharmonicity. Integrating in $s$ against the radial density of $\nu$ and taking the infimum over admissible scales gives \[\|w_LG_\rho\|_{L^\Psi(\nu)} \le\|w_LG\|_{L^\Psi(\nu)}.\] Since $\Gl(b_\rho)=G_\rho$, applying~\eqref{h:continuous-sampling} to $b_\rho$ and taking the supremum over $\rho$ bounds the left-hand side of~\eqref{h:radial-discrete} by a constant multiple of $\|w_LG\|_{L^\Psi(\nu)}$.

Conversely, suppose $D_L(b)<\infty$. For $0\le\rho<1$, define $\ell_\rho(F)=\int_\D F\overline{b_\rho}\omega\dd A$. This functional is bounded on $A_\omega^\Gamma$, because $b_\rho\in H^\infty$ and $A_\omega^\Gamma\hookrightarrow A_\omega^1$. The atom pairing together with $T_LR=I$ gives
\[
\begin{aligned}
(\ell_\rho T_L)(e_k)&=m_\omega(a_k)w_L(a_k)\overline{(\Gl b)(\rho a_k)},\\
\|\ell_\rho\|&\le\|R\|\|\ell_\rho T_L\|\le 2\|R\|D_L(b).
\end{aligned}
\]
Here the sequence measure is finite by Section~\ref{at:grid}, and Lemma~\ref{pre:measurable-dual} identifies the density of $\ell_\rho T_L$ from its values on the unit coordinate vectors. These determine the functional by density of finitely supported sequences. For every polynomial $P$, the moment formula gives $\ell_\rho(P)\to\Lambda_b(P)$ as $\rho\uparrow1$. The uniform bound on $\ell_\rho$ therefore gives $|\Lambda_b(P)|\lesssim D_L(b)\|P\|_{\Gamma,\omega}$. Polynomial density gives the continuous extension with the same bound. Proposition~\ref{thm:intro-duality} provides the reverse area-norm bound.
\end{proof}

When the complementary function is doubling at infinity, the symbol class simplifies. The next corollary gives the duality and projection bounds; Corollary~\ref{cor:strict} records the Hankel consequence.

\begin{corollary}\label{h:natural-dual}
Under the assumptions of Proposition~\ref{thm:intro-duality}, suppose that $\Psi=\Gamma^*$ is finite and satisfies $\Delta_2^\infty$. The analytic representatives of $(A_\omega^\Gamma)^*$ are exactly the functions $b\in A_\omega^\Psi$. For $b\in A_\omega^\Psi$ and $F\in A_\omega^\Gamma$, the integral $\int_\D F\overline b\omega\dd A$ converges absolutely and equals $\Lambda_b(F)$. Moreover,
\[
\|\Lambda_b\|_{(A_\omega^\Gamma)^*}\asymp\|b\|_{\Psi,\omega}\asymp\|w_L\Gl b\|_{L_\omega^\Psi}.
\]
The projection $P_\omega$ is bounded on $L_\omega^\Gamma$ and $L_\omega^\Psi$. In particular, these conclusions hold when $\Gamma\in\nabla_2$.
\end{corollary}

\begin{proof} Since $\Psi$ is finite,
\[
\lim_{t\to\infty}\frac{\Gamma(t)}{t}=\infty.
\]
We replace $\Gamma$ by an equivalent growth function at infinity that is quadratic near zero:
\[
\widehat\Gamma(t)=
\begin{cases}
t^2,&0\le t\le 1,\\
\frac{\Gamma(t)}{\Gamma(1)}+2(t-1),&t>1.
\end{cases}
\]
The two expressions agree at $t=1$. The right derivative there is $2+\Gamma'_+(1)/\Gamma(1)\ge2$, the left derivative. Hence $\widehat\Gamma$ is convex. For $t\ge 1$,
\[
\frac{\Gamma(t)}{\Gamma(1)}\le\widehat\Gamma(t)\le\frac{3\Gamma(t)}{\Gamma(1)}.
\]
This comparison, the quadratic behaviour near zero, and continuity give the global $\Delta_2$ property for $\widehat\Gamma$. It is an $N$-function with finite complement. For $0\le s\le2$, the maximum of $st-t^2$ over $[0,1]$ is $s^2/4$. For $t\ge1$, the bound $\widehat\Gamma(t)\ge3t-2$ gives $st-\widehat\Gamma(t)\le s-1\le s^2/4$. Thus $\widehat\Gamma^*(s)=s^2/4$ for $0\le s\le2$. Lemma~\ref{pre:finite-measure} transfers the $\Delta_2^\infty$ condition from $\Psi$ to $\widehat\Gamma^*$. Together with the quadratic formula and positivity and continuity on compact subintervals of $(0,\infty)$, this gives global $\Delta_2$ for $\widehat\Gamma^*$. Hence $\widehat\Gamma\in\nabla_2$.

By~\cite[Lemma~C(ii)]{dongEmbeddingTheoremsWeighted2025},
\[
u\le\widehat\Gamma^{-1}(u)(\widehat\Gamma^*)^{-1}(u)\le 2u \qquad(u>0).
\]
Apply Lemma~\ref{pre:strict-factors} to $\widehat\Gamma$ and $\widehat\Gamma^*$ with the product growth function $t\mapsto t$. Lemma~\ref{pre:strict-dual} gives the absolutely convergent pairing and both projection bounds for the normalized spaces. Lemma~\ref{pre:finite-measure} then provides equivalent norms on $A_\omega^\Gamma$ and $A_\omega^\Psi$, so the same pairing and projection bounds carry over. Testing against $z^n$ identifies the analytic representative with the one appearing in Proposition~\ref{thm:intro-duality}, since $\mu_n>0$. That proposition supplies the transformed symbol norm.
\end{proof}

The complementary function in Corollary~\ref{h:natural-dual} may vanish near zero. For $\Gamma(t)=t+t^2$, one has
\[
\Psi(s)=\frac14\max\{s-1,0\}^2.
\]
This function satisfies $\Delta_2^\infty$, while $\Psi(1)=0<\Psi(2)$ prevents global doubling.

On the unweighted disc take $\Gamma(t)=t^4$ and $\Phi_1(t)=\Phi_2(t)=t^8$. Integrating in polar coordinates near $1$ shows that $b(z)=(1-z)^{-1}\in A^{4/3}\setminus A^2$. Since $\Gamma^*(s)\asymp s^{4/3}$, this symbol represents a continuous functional on $A^4$ and induces a bounded Hankel operator $h_b:A^8\to A^{8/7}$ by Theorem~\ref{thm:Hconvex}.

A bounded extension is determined by its values on polynomials; the next lemma also gives convergence along dilations.

\begin{lemma} \label{pre:hankel-dilation} Let $\omega\in\mathcal D$, and let $\Phi$ and $\Xi$ be growth functions with positive lower type and finite upper type. Fix $b\in A_\omega^1$. Suppose that $T:A_\omega^\Phi\to A_\omega^\Xi$ is bounded and antilinear, and that $Tp=h_b^\omega p$ for every $p\in\Pol$. Then $Tf=h_b^\omega f$ for every $f\in H^\infty$. Moreover, for every $f\in A_\omega^\Phi$,
\[
 \lim_{\rho\uparrow1}  \|h_b^\omega(f_\rho)-Tf\|_{\Xi,\omega}=0 .
\]
\end{lemma}

\begin{proof} Fix $f\in H^\infty$ and choose a sequence $0<\rho_n<1$ such that
$ \rho_n\uparrow1.$
Each $f_{\rho_n}$ is analytic on a neighbourhood of $\overline{\D}$, so we may select a Taylor polynomial $p_n$ of $f_{\rho_n}$ satisfying $\|p_n-f_{\rho_n}\|_\infty\le1/n$. Then $p_n$ converges to $f$ locally uniformly on $\D$, and $\|p_n\|_\infty\le\|f\|_\infty+1$ for all $n$.

Dominated convergence at each positive modular scale gives $p_n\to f$ in $A_\omega^\Phi$; it also gives $\|b(\overline{p_n}-\overline f)\|_{1,\omega}\to0$. Indeed, for each scale $\lambda>0$, the integrand $\Phi(|p_n-f|/\lambda)$ is bounded by $\Phi((2\|f\|_\infty+1)/\lambda)$, while \[|b||p_n-f|\le(2\|f\|_\infty+1)|b|.\] The kernel estimate in Lemma~\ref{pre:original-moments} then implies that $h_b^\omega p_n\to h_b^\omega f$ locally uniformly. We also have $Tp_n\to Tf$ in $A_\omega^\Xi$, hence locally uniformly by Lemma~\ref{pre:topology}(ii). Since $Tp_n=h_b^\omega p_n$, the two limits coincide.

Now take $f\in A_\omega^\Phi$. For $0<\rho<1$, $f_\rho\in H^\infty$, so $h_b^\omega(f_\rho)=T(f_\rho)$. Lemma~\ref{pre:topology}(iii) guarantees $f_\rho\to f$ in $A_\omega^\Phi$, and therefore $T(f_\rho)\to Tf$ with respect to the Luxemburg gauge of $A_\omega^\Xi$.
\end{proof}

For $0<\rho<1$, define
\[ J_\rho(F)=\langle F_\rho,b\rangle_\omega.\]
Since $b\in A_\omega^1$,
\[
 |J_\rho(F)|\le\|b\|_{1,\omega}\sup_{|z|\le\rho}|F(z)|.
\]
It follows that $J_\rho$ is continuous on each space $X=A_\omega^\Gamma$ and $X=A_\omega^\Theta$ considered below, by Lemma~\ref{pre:topology}(ii). Consequently, $J_\rho$ may be applied termwise to any series converging in $X$. The identity $J_\rho(fg)=H_b(f_\rho,g_\rho)$ holds. If $T$ extends the original operator and $T(f_\rho)\in A_\omega^1$, the pairing from \eqref{h:initial-moment} also gives \[J_\rho(fg)=\langle g_\rho,T(f_\rho)\rangle_\omega.\]

Assume $|J_\rho(F)|\le C\|F\|_X$ for all $F\in X$ and all $0<\rho<1$. The finite moment sum yields $J_\rho(P)\to\Lambda_b(P)$ for $P\in\Pol$. Given $F\in X$ and $P\in\Pol$, we obtain
\[
 \limsup_{\rho,\tau\uparrow1}|J_\rho(F)-J_\tau(F)|
 \le 2C\|F-P\|_X .
\]
Polynomial density makes the right-hand side arbitrarily small. Hence $J_\rho(F)$ converges in $\mathbb C$ as $\rho\uparrow1$. Its limit defines a continuous linear functional of norm at most $C$, agrees with $\Lambda_b$ on polynomials, and is the unique such extension.

 \begin{proof}[Proof of Theorem~\ref{thm:Hconvex}] By Proposition~\ref{thm:intro-duality}, the moment and symbol conditions are equivalent, with $\|\Lambda_b\|_{(A_\omega^\Gamma)^*}\asymp\|w_L\Gl b\|_{L_\omega^\Psi}$. We fix either $(i,j)=(1,2)$ or $(i,j)=(2,1)$.

Suppose that $\Lambda_b$ extends continuously to $A_\omega^\Gamma$. For $f\in\Pol$, Lemma~\ref{pre:inverse-holder} gives $$\|fg\|_{\Gamma,\omega}\lesssim\|f\|_{\Phi_i,\omega}\|g\|_{\Phi_j,\omega}.$$ Thus $g\mapsto\Lambda_b(fg)$ is a continuous linear functional on $A_\omega^{\Phi_j}$. By Lemma~\ref{pre:strict-factors}, $1<a_{\Phi_j}\le b_{\Phi_j}<\infty$. Lemma~\ref{pre:strict-dual} therefore produces a unique $u_f\in A_\omega^{\Psi_j}$ such that
\[
 \begin{aligned}
 \langle g,u_f\rangle_\omega&=\Lambda_b(fg)                           \qquad (g\in A_\omega^{\Phi_j}),\\
 \|u_f\|_{\Psi_j,\omega}&\lesssim           \|\Lambda_b\|_{(A_\omega^\Gamma)^*}\|f\|_{\Phi_i,\omega}.
 \end{aligned}
\]
Testing against $g=z^n$ and invoking \eqref{h:initial-moment} yields
\[
 \mu_n\overline{(u_f)_n} =\Lambda_b(fz^n)=\mu_n\overline{(h_b^\omega f)_n}\qquad(n\ge0).
\]
Since $\mu_n>0$, we have $u_f=h_b^\omega f$. By uniqueness of the representatives, $f\mapsto u_f$ is antilinear. Polynomial density and completeness (Lemma~\ref{pre:topology}) give a unique bounded antilinear extension $T:A_\omega^{\Phi_i}\to A_\omega^{\Psi_j}$, with \[\|T\|\lesssim\|\Lambda_b\|_{(A_\omega^\Gamma)^*}.\] By Lemma~\ref{pre:hankel-dilation}, $T$ agrees with the initial operator on $H^\infty$, and $h_b^\omega(f_\rho)\to Tf$ in $A_\omega^{\Psi_j}$ for every $f\in A_\omega^{\Phi_i}$.

Conversely, suppose that $T:A_\omega^{\Phi_i}\to A_\omega^{\Psi_j}$ is a bounded extension for one of the two ordered pairs. For $f\in A_\omega^{\Phi_i}$ and $g\in A_\omega^{\Phi_j}$, their dilates belong to $H^\infty$. The fixed-radius pairing and the Orlicz--H\"older inequality~\eqref{pre:orlicz-holder} give
\[
 \begin{aligned}
 |J_\rho(fg)| &=|\langle g_\rho,T(f_\rho)\rangle_\omega|
 \le 2\|g_\rho\|_{\Phi_j,\omega}\|T(f_\rho)\|_{\Psi_j,\omega}\le 2\|T\|\|f\|_{\Phi_i,\omega}\|g\|_{\Phi_j,\omega},
 \end{aligned}
\]
because dilation is contractive in both factor norms.

As in Theorem~\ref{thm:intro-factorization}, let $F=\sum_k f_kg_k$ be any representation entering the definition of $\|F\|_\odot$, with $f_k\in A_\omega^{\Phi_i}$ and $g_k\in A_\omega^{\Phi_j}$. By the product estimate, the series converges absolutely in the Banach space $A_\omega^\Gamma$. In particular, it converges locally uniformly, and for fixed $\rho<1$ the functional $J_\rho(F)=\langle F_\rho,b\rangle_\omega$ is continuous by the compact-disc estimate in Lemma~\ref{pre:topology}(ii). Applying the preceding bound to each product and taking the infimum as in \eqref{wf:convex-cost}, we obtain
\[
 |J_\rho(F)| \le 2\|T\|\inf_{F=\sum_k f_kg_k}       \sum_k\|f_k\|_{\Phi_i,\omega}\|g_k\|_{\Phi_j,\omega}
 \lesssim\|T\|\|F\|_{\Gamma,\omega}.
\]
The fixed-radius argument in \hyperref[h:fixed-radius-pairing]{the preceding discussion} now extends $\Lambda_b$ to $A_\omega^\Gamma$, with $$\|\Lambda_b\|_{(A_\omega^\Gamma)^*}\lesssim\|T\|.$$ The preceding part of the proof then gives boundedness for both ordered pairs together with the claimed norm comparisons.

Since bounded extensions now exist for both ordered pairs, applying each extension to $1$ gives $h_b^\omega1=b$ by the kernel coefficient formula. Hence $b\in A_\omega^{\Psi_1}\cap A_\omega^{\Psi_2}$. For $f\in A_\omega^{\Phi_i}$, \eqref{pre:orlicz-holder} ensures $b\overline f\in L_\omega^1$, and
\[
 \|b(\overline{f_\rho}-\overline f)\|_{1,\omega} \le 2\|b\|_{\Psi_i,\omega}\|f_\rho-f\|_{\Phi_i,\omega}
 \longrightarrow0 \qquad(\rho\uparrow1),
\]
by Lemma~\ref{pre:topology}(iii).

For $0<\rho<1$, $T(f_\rho)=h_b^\omega(f_\rho)$ is represented via the kernel $B_z^\omega$. For $|z|\le R_0<1$, Lemma~\ref{pre:original-moments} gives $$|B_z^\omega(\zeta)|\le\sum_{n\ge0}R_0^n/\mu_n<\infty,$$ uniformly in $\zeta\in\D$. The preceding $L_\omega^1$ estimate therefore yields uniform convergence on this disc to the absolutely convergent integral against $b\overline f$. By Lemmas~\ref{pre:hankel-dilation} and~\ref{pre:topology}(ii), $T(f_\rho)\to Tf$ in $A_\omega^{\Psi_j}$ and hence locally uniformly. Consequently, for every $f\in A_\omega^{\Phi_i}$, \[ (Tf)(z)=\int_\D b(\zeta)\overline{f(\zeta)B_z^\omega(\zeta)}\omega(\zeta)\dd A(\zeta),\qquad z\in\D, \] with absolute convergence.
\end{proof}

\begin{proof}[\phantomsection\label{proof:strict-target}Proof of Theorem~\ref{thm:strict-target}] Choose $1<a<a_{\Phi_2}$ and $d>b_{\Phi_2}$. Since $\Phi_2$ is of lower type $a>1$, it is an $N$-function. Consequently, $\Psi_2=\Phi_2^*$ is finite and $\Psi_2^*=\Phi_2$. There are constants $0<c\le1\le c'$ such that
\[ ck^a\Phi_2(t)\le\Phi_2(kt)\le c'k^d\Phi_2(t),\qquad k\ge1.\]
Writing $\Psi_2(vs)=\sup_{t\ge0}\{vks t-\Phi_2(kt)\}$ and using the two type estimates gives
\[
 \begin{aligned}
 k=\left(\frac{v}{c}\right)^{\frac{1}{a-1}},\quad v\ge1 &\quad\Longrightarrow\quad \Psi_2(vs)\le kv\Psi_2(s),\\
 k=\left(\frac{v}{c'}\right)^{\frac{1}{d-1}},\quad v\ge c' &\quad\Longrightarrow\quad \Psi_2(vs)\ge kv\Psi_2(s).
 \end{aligned}
\]
For $1\le v\le c'$, convexity implies
\[ \Psi_2(vs)\ge v\Psi_2(s).\]
For $1\le v\le c'$, the last bound is at least $(c')^{-1/(d-1)}v^{d/(d-1)}\Psi_2(s)$. Combining the estimates shows that $\Psi_2$ is of lower type $d/(d-1)>1$ and upper type $a/(a-1)$. By Lemma~\ref{pre:strict-dual}, every continuous linear functional on $A_\omega^{\Psi_2}$ admits a unique representative in $A_\omega^{\Phi_2}$ under the pairing $\langle f,g\rangle_\omega$.

Suppose first that \textup{(\ref{strict-target:operator})} holds, and let $T$ be the bounded extension. For $f\in A_\omega^{\Phi_1}$ and $g\in A_\omega^{\Psi_2}$, the Orlicz--H\"older inequality~\eqref{pre:orlicz-holder} gives
\[
 \left|\int_\D g\overline{Tf}\omega\dd A\right| \le 2\|T\|\|f\|_{\Phi_1,\omega}\|g\|_{\Psi_2,\omega}.
\]
For polynomials $P,Q$, \eqref{h:initial-moment} yields $\langle Q,TP\rangle_\omega=\Lambda_b(PQ)$. The integral bound therefore implies the polynomial estimate in \textup{(\ref{strict-target:form})}.

Using the polynomial estimate in \textup{(\ref{strict-target:form})} and density in both arguments, the form $(P,Q)\mapsto\Lambda_b(PQ)$ extends uniquely to a bounded bilinear form. For $f,g\in H^\infty$, approximate their dilates by Taylor polynomials uniformly on $\overline\D$. Choosing the uniform approximation errors to tend to zero as the dilation radii tend to one gives uniformly bounded polynomial sequences converging pointwise to $f$ and $g$. Since $\omega\dd A$ is finite, dominated convergence at each positive modular scale gives convergence in the respective Luxemburg gauges. As $b\in A_\omega^1$, dominated convergence also identifies the extended form with $\int_\D fg\overline b\omega\dd A$ on $H^\infty\times H^\infty$.

Assume \textup{(\ref{strict-target:form})}. Given $F\in A_\omega^\Gamma$, apply Theorem~\ref{thm:wfL} to the growth functions $\Phi_1$ and $\Psi_2$ to obtain a factorization
\[
 F=\sum_j f_jg_j,\qquad \sum_j\|f_j\|_{\Phi_1,\omega}\|g_j\|_{\Psi_2,\omega} \lesssim\|F\|_{\Gamma,\omega}.
\]
The series converges in $A_\omega^\Gamma$ and hence locally uniformly by Lemma~\ref{pre:topology}(ii). Therefore $J_\rho$ can be applied term by term for each fixed $\rho<1$. Dilations are uniformly bounded on $A_\omega^{\Phi_1}$ and contractive on $A_\omega^{\Psi_2}$ by Lemma~\ref{pre:topology}(iii). Hence
\[
 |J_\rho(F)|\le\sum_j|H_b((f_j)_\rho,(g_j)_\rho)| \le K\|H_b\|\|F\|_{\Gamma,\omega},\qquad 0<\rho<1,
\]
where $K$ is independent of $\rho$. The fixed-radius argument in \hyperref[h:fixed-radius-pairing]{the preceding discussion} shows that $J_\rho(F)\to\Lambda_b(F)$ for every $F\in A_\omega^\Gamma$, and the extension in \textup{(\ref{strict-target:moment})} has norm at most $K\|H_b\|$.

Assume \textup{(\ref{strict-target:moment})}. Applying Proposition~\ref{h:concave-dual} to $\Gamma$ gives $b\in A_\omega^2$. By the inverse-function comparison and Lemma~\ref{pre:inverse-holder}, \[\|fg\|_{\Gamma,\omega}\lesssim\|f\|_{\Phi_1,\omega}\|g\|_{\Psi_2,\omega}.\] For each $f\in A_\omega^{\Phi_1}$, duality on $A_\omega^{\Psi_2}$ applied to $g\mapsto\Lambda_b(fg)$ provides a unique $u_f\in A_\omega^{\Phi_2}$ satisfying
\[
 \begin{aligned}
 \int_\D g\overline{u_f}\omega\dd A&=\Lambda_b(fg)                            \qquad(g\in A_\omega^{\Psi_2}),\\
 \|u_f\|_{\Phi_2,\omega}&\lesssim  \|\Lambda_b\|_{(A_\omega^\Gamma)^*}\|f\|_{\Phi_1,\omega}.
 \end{aligned}
\]
Uniqueness of the representative ensures that $Tf=u_f$ is antilinear in $f$. For $f\in H^\infty$, the Abel formula in Proposition~\ref{h:concave-dual} applied to $z^nf$ reduces, via dominated convergence, to the standard integral. Since $b\overline f\in L_\omega^2$, orthogonality gives
\[
 \int_\D z^n\overline{u_f}\omega\dd A =\int_\D z^nf\overline b\omega\dd A
 =\int_\D z^n\overline{P_\omega(b\overline f)}\omega\dd A \qquad(n\ge0).
\]
Both functions belong to $A_\omega^1$, so the moment identities and $\mu_n>0$ imply equality of their Taylor coefficients. Therefore $T$ agrees with the original Hankel operator on $H^\infty$, as required in \textup{(\ref{strict-target:operator})}. As $f_\rho\to f$ in $A_\omega^{\Phi_1}$, we have \[h_b^\omega(f_\rho)=T(f_\rho)\to Tf\] in $A_\omega^{\Phi_2}.$ Density yields uniqueness and the pairing identity on $A_\omega^{\Phi_1}\times A_\omega^{\Psi_2}$.

For the norm comparisons we keep track of which constants are independent of the prescribed order $L$. Set $s_0=(1+a)/2$ and $s_1=2d$. For $u\ge0$, the maximal Bergman projection is
\[
 P_\omega^+u(z)=\int_\D |B_z^\omega(\zeta)|u(\zeta)\omega(\zeta)\dd A(\zeta).
\]
It is bounded on $L_\omega^{s_0}$ and $L_\omega^{s_1}$ by \cite[Theorem~9]{pelaezBergmanProjectionInduced2021}.
Since $|P_\omega h|\le P_\omega^+|h|$,
Lemma~\ref{at:positive-interpolation} controls the projection norm on $L_\omega^{\Phi_2}$ in terms of $\omega$ and the type estimates for $\Phi_2$.
Writing \[C_*=\|P_\omega:L_\omega^{\Phi_2}\to A_\omega^{\Phi_2}\|,\]
the representative estimate in Lemma~\ref{pre:strict-dual} gives $\|T\|\lesssim C_*\|H_b\|$. By Lemma~\ref{pre:inverse-holder},
$\|H_b\|\lesssim\|\Lambda_b\|$.

To bound $\|\Lambda_b\|$ uniformly by $\|H_b\|$, choose integers $M_1,M_2>1+\eta_0$ and set $M=M_1+M_2$, taking them large enough that \eqref{h:lower-moment-bound} applies at order $M$. These orders are fixed independently of the prescribed $L$. Write $c_0\Gamma^{-1}\le\Phi_1^{-1}\Psi_2^{-1}$ for the lower inverse comparison. For $a\in\D$, let $u=1/m_\omega(a)$.
Both $\Phi_1$ and $\Psi_2$ are of lower type one and finite upper type. Applying
Lemma~\ref{pre:kernel-test} to the two factors and \eqref{pre:atom-pairing} to their product gives
\[
 \frac{(1-|a|^2)^M}{M-1}\Gamma^{-1}(u)|\mathcal G_M b(a)|  =\Gamma^{-1}(u)|H_b(h_a^{M_1},h_a^{M_2})| \lesssim c_0^{-1}\|H_b\|.
\]
Taking the supremum over $a\in\D$ gives \[S_{\Gamma,M}(b)\lesssim c_0^{-1}\|H_b\|.\]
Applying \eqref{h:lower-moment-bound} at $j=M$ and using polynomial density, we obtain the moment norm estimate.
This gives $\|\Lambda_b\|\lesssim\|H_b\|$ independently of $L$.

For the prescribed order $L$, suppose that $S_{\Gamma,L}(b)<\infty$. Applying \eqref{h:lower-moment-bound} at $j=L$ and using density gives
\[
 \|\Lambda_b\|\lesssim_{\omega,\gamma,K_\Gamma}(L-1)S_{\Gamma,L}(b),
\]
where $\gamma>0$ is a chosen lower-type exponent of $\Gamma$ and $K_\Gamma$ is its associated constant.
Conversely, if $\Lambda_b$ is continuous, test it against $h_a^L$ in \eqref{pre:atom-pairing}. Lemma~\ref{pre:kernel-test} applies because
$L\gamma>1+\eta_0$, and it yields $S_{\Gamma,L}(b)\lesssim\|\Lambda_b\|$ with a constant that may depend on $L$.
\end{proof}

\begin{corollary}\label{h:natural-hankel}\label{cor:strict} Under the hypotheses of Theorem~\ref{thm:intro-factorization}, put $\Psi=\Gamma^*$. Suppose that $\Psi$ is finite and satisfies $\Delta_2^\infty$. For $b\in A_\omega^1$ and either $(i,j)=(1,2)$ or $(i,j)=(2,1)$, the initial operator $h_b^\omega$ extends boundedly from $A_\omega^{\Phi_i}$ to $A_\omega^{\Psi_j}$ if and only if $b\in A_\omega^\Psi$. In that case,
\[
 \|h_b^\omega:A_\omega^{\Phi_i}\to A_\omega^{\Psi_j}\|  \asymp\|b\|_{\Psi,\omega}.
\]
\end{corollary}

\begin{proof} Corollary~\ref{h:natural-dual} identifies the continuous moment functionals with symbols in $A_\omega^\Psi$, with equivalent norms. Theorem~\ref{thm:Hconvex} then yields the operator criterion and the norm comparison $\|h_b^\omega:A_\omega^{\Phi_i}\to A_\omega^{\Psi_j}\|\asymp\|b\|_{\Psi,\omega}$.
\end{proof}

\begin{remark}\label{ex:natural-symbol-failure} Let \[\Gamma(t)=(1+t)\log(1+t)-t, ~~~F(t)=\Gamma(t^2),\]
  and \[\Psi(s)=\Gamma^*(s)=e^s-s-1.\] 
   Use the principal logarithm on the right half-plane and set $b(z)=(\log(1-z))^2$. Since $|\log(1-z)|\lesssim\log(e/|1-z|)$ on $\D$, polar integration about $1$ gives $b\in A^2$. For sufficiently small $|1-z|$, the sector $|\arg(1-z)|<\pi/3$ lies in $\D$. On this sector,
write $|1-z|=e^{-x}$. Then $|b(z)|\ge x^2$, and the area element in
these coordinates is $\pi^{-1}e^{-2x}\dd x\dd\vartheta$. Since $\Psi(y)\gtrsim e^y$ for sufficiently large $y$, we obtain
\[
 \int_\D\Psi(|b|/\lambda)\dd A \gtrsim\int_{x_0}^\infty e^{x^2/\lambda-2x}\dd x=\infty, \qquad \lambda>0,
\]
where $x_0$ may depend on $\lambda$. To see that $h_b$ is bounded, set $K(z)=(1-|z|^2)(2b(z)+zb'(z))$. Since
$1-|z|^2\le2|1-z|$, differentiation gives
\[
 |K(z)|\lesssim \log^2\!\frac{e}{|1-z|}(1-|z|^2)                +\log\frac{e}{|1-z|} \lesssim\log\frac{e}{|1-z|}.
\]
Thus $K\in L^\Psi$: for a sufficiently large $\lambda$, $e^{|K|/\lambda}\lesssim |1-z|^{-c/\lambda}$ with $c/\lambda<2$, which is integrable on $\D$. For
$n\ge0$, radial integration gives
\[
 \int_\D z^n\overline{K(z)}\dd A(z) =\frac{(n+2)\overline{b_n}}{(n+1)(n+2)} =\frac{\overline{b_n}}{n+1}.
\]
Hence $H_b(p,q)=\int_\D pq\overline K\dd A$ for $p,q\in\Pol$. The Orlicz--H\"older inequality shows that the moment functional represented by $K$ is bounded on $A^\Gamma$. Once the type estimates for $F$ below are established, Theorem~\ref{thm:Hconvex} gives a bounded extension $h_b:A^F\to A^{F^*}$.

The inverse identity $(F^{-1})^2=\Gamma^{-1}$ holds exactly. The estimates
\[
 k^2F(t)\le F(kt)\le k^4F(t),\qquad k\ge1,\quad t\ge0,
\]
follow from $k\Gamma(s)\le\Gamma(ks)\le k^2\Gamma(s)$; the upper bound follows from
$\Gamma(s)=\int_0^s\log(1+x)\dd x$. In particular, $F$ is a finite Young function with lower type $2$ and upper type $4$. The complementary type estimates in the proof of Theorem~\ref{thm:strict-target} give $F^*\in\mathcal U$, and both $F$ and $F^*$ satisfy $\nabla_2$. The ratio
$\Gamma^{-1}(u)/u$ is nonincreasing by concavity of $\Gamma^{-1}$. Since $b\notin A^\Psi$, this example shows that the assumption
$\Psi\in\Delta_2^\infty$ in Corollary~\ref{cor:strict} cannot simply be omitted, even under regular factor growth and exact inverse
factorization. When comparing this example with the unit-ball criteria of \cite{tchoundjaWeakFactorizationHankel2019}, the growth
condition on $\Gamma$ is separate from those imposed on $F$ and $F^*$.
\end{remark}

\begin{corollary}\label{cor:Bloch} Under the hypotheses of Theorem~\ref{thm:intro-factorization}, assume $0<\lim_{t\to\infty}\Gamma(t)/t<\infty$. Up to equivalent norms,
\[
 A_\omega^{\Phi_1}\odot A_\omega^{\Phi_2} =A_\omega^\Gamma=A_\omega^1 .
\]
Given $b\in A_\omega^1$ and either $(i,j)=(1,2)$ or $(i,j)=(2,1)$, the initial operator $h_b^\omega$ extends boundedly from $A_\omega^{\Phi_i}$ to $A_\omega^{\Psi_j}$ if and only if $b\in\Bloch$. In this case, $\|h_b^\omega\|\asymp\|b\|_{\Bloch}$. The special case $\Gamma(t)=t$ is included.
\end{corollary}

\begin{proof} Since $\Gamma(t)\asymp t$ at infinity, Lemma~\ref{pre:finite-measure} yields $A_\omega^\Gamma=A_\omega^1$ with equivalent norms. Theorem~\ref{thm:intro-factorization} provides the weak product identity. The $A_\omega^1$--Bloch duality in Lemma~\ref{pre:bloch-duality} identifies the dual symbol class as $\Bloch$, and Theorem~\ref{thm:Hconvex} gives the operator boundedness criterion together with the norm equivalence.
\end{proof}

For standard disk weights, B\'ekoll\'e, Mfouapon, and Tchoundja establish a weighted Lipschitz condition for scalar symbols in~\cite[Theorem~1.18]{bekolleDualityVector2024}. Their setup requires $\Phi_1,\Phi_2\in\mathcal U$ and $\Phi_2\in\nabla_2$. Let $I_i=\Phi_i^{-1}$; they impose that either $I_1(u)\Psi_2^{-1}(u)/u$ or $I_1(u)/I_2(u)$ is nondecreasing. In Theorem~\ref{thm:strict-target}, $I_1(u)/I_2(u)\asymp\Gamma^{-1}(u)/u$, so the equivalent function $\widetilde\Phi_1$ with inverse
\[
 F(u)=\widetilde\Phi_1^{-1}(u)=I_2(u)\sup_{0<v\le u} \frac{I_1(v)}{I_2(v)}\asymp I_1(u)
\]
satisfies the second monotonicity requirement. Indeed, $F/I_2$ is nondecreasing by construction. To see that $F(u)/u$ is nonincreasing, take $0<x<y$. For $v\le x$, use $I_2(y)/y\le I_2(x)/x$; for $x<v\le y$, use $I_2(y)/y\le I_2(v)/v$ and $I_1(v)/v\le I_1(x)/x\le F(x)/x$. Taking the supremum gives $F(y)/y\le F(x)/x$. Bounded symbols satisfy the integrability conditions (1.12)--(1.13) from that paper, (see \hyperref[h:symbol-domains]{the discussion of symbol domains}). Sehba and Tchoundja treat these two ratios separately in Theorem~4.10 and Proposition~4.11 of~\cite[\S4.6]{sehbaDualityLarge2017}. The lower and upper types $a,d$ of $\Phi_2$ imply both $\Phi_2\in\nabla_2$ and their Dini bound \[\int_0^t\Phi_2(s)s^{-2}\dd s\lesssim\Phi_2(t)/t, \]
an additional assumption is that they share the same least upper-type exponent. For growth functions that are equivalent at infinity, the Bloch characterization follows from~\cite[Theorem~1.13]{bekolleDualityVector2024}.

Duan et al.~\cite[Theorem~3]{duanTwoWeightHankel2023} handle the power case, with $1\le p<q<\infty$. Radial integration of their derivative bound gives $b\in H^\infty$. For the general $\Gamma$ appearing in Theorem~\ref{thm:strict-target}, set $\rho(t)=1/[t\Gamma^{-1}(1/t)]$ and $\sigma=\omega\rho(m_\omega)^2$. Since $\Gamma(t)/t$ is nonincreasing, $\rho(t)$ is nondecreasing in $t>0$. The upper tail estimate for $\sigma$ follows from monotonicity of $m_\omega$ and $\rho$. For the lower estimate, choose $s=1-(1-r)/K$, with $K$ large enough that $\widehat\omega(s)\le\theta_0\widehat\omega(r)$ for some $\theta_0<1$. On $[r,s]$, $m_\omega(t)\asymp m_\omega(r)$, and the type estimates for $\Gamma$ imply $\rho(m_\omega(t))\asymp\rho(m_\omega(r))$. Integrating over $[r,s]$ gives $\widehat\sigma(r)\asymp\widehat\omega(r)\rho(m_\omega(r))^2$. The power estimates for $\widehat\omega$, together with the monotonicity and finite type bounds for $\rho(m_\omega)$, give $\sigma\in\mathcal D$. Take $L$ large enough so that both criteria apply. Their fractional-derivative formula after Theorem~3, with $R^{\omega,\omega_{L-2}}b=\Gl b/(L-1)$, then gives
\[
 S_{\Gamma,L}(b)\asymp\|h_b^\omega:A_\sigma^2\to A_\omega^2\|.
\]
If $b\in A_\omega^1$, finiteness of either side forces $b\in A_\omega^2$, either by Proposition~\ref{h:concave-dual} or simply because $h_b^\omega1=b$.

\begin{remark}\label{rem:strict-log} Let $\delta=1-r$, $\ell(r)=\log(e/\delta)$, $\omega=\ell$, $\Phi_1(t)=t^2\log(e+t)$, and $\Phi_2(t)=\Phi_1(t^2)$. The set of symbols for which $A_\ell^2\to A_\ell^4$ is bounded forms a proper subset of those giving boundedness from $A_\ell^{\Phi_1}$ to $A_\ell^{\Phi_2}$. Write $I=\Phi_1^{-1}$ and choose $\Gamma^{-1}(u)=u\sqrt{I(u)}$. Since $\Phi_2^{-1}=\sqrt I$, complementary inverse estimates show $\Phi_1^{-1}(\Phi_2^*)^{-1}\asymp\Gamma^{-1}$. The ratio $\Gamma^{-1}(u)/u$ increases, so $\Gamma(t)/t$ decreases. For $k\ge1$, the inequality $\Phi_1(kt)\ge k^2\Phi_1(t)$ implies $I(ku)\le k^{1/2}I(u)$ and hence $\Gamma^{-1}(ku)\le k^{5/4}\Gamma^{-1}(u)$. This places $\Gamma\in\mathcal L_{4/5}$, so Theorem~\ref{thm:strict-target} applies. Here $m_\ell(r)\asymp\delta^2\ell(r)$. Since $I(u)\asymp(u/\log(e+u))^{1/2}$, we have $\Gamma^{-1}(u)\asymp u^{5/4}(\log(e+u))^{-1/4}$. For the power pair $(2,4)$ the corresponding inverse growth is $u^{5/4}$. Fix a common sufficiently large $L>5/2$ and set $\beta=L-5/2$. Substituting $u=1/m_\ell(r)$ into the two symbol conditions shows that the Orlicz and power criteria multiply $|\Gl b|$ by weights comparable, respectively, to $\delta^\beta\ell^{-3/2}$ and $\delta^\beta\ell^{-5/4}$. Since $\ell\ge1$, the power symbol class is contained in the Orlicz symbol class. Now take
\[
 b(z)=\sum_{j\ge1}2^{-\frac{j}{2}}\sqrt jz^{2^j}\in H^\infty .
\]
Define $\mu_n(\tau)=\|z^n\|_{2,\tau}^2$, then \[\mu_n(\ell)\asymp\log(e+n)/(n+1).\] 
 The coefficients of $z^{2^j}$ in $\Gl b$ are positive and comparable to $2^{\beta j}j^{3/2}$. For $r$ close to one, choose $k$ so that $2^k\le\delta^{-1}<2^{k+1}$. Since $r^{2^j}\le e^{-\delta 2^j}$, the sum over $j\le k$ is bounded by a constant times $2^{\beta k}k^{3/2}$, and the sum over $j>k$ is bounded by the same quantity times $\sum_{h\ge1}2^{\beta h}(1+h)^{3/2}e^{-2^{h-1}}<\infty$. The $k$-th term at $z=r$ gives the matching lower bound, since $r^{2^k}\gtrsim1$. Positivity therefore gives $\max_{|z|=r}|\Gl b(z)|\asymp\delta^{-\beta}\ell^{3/2}$. The Orlicz symbol quantity is finite, while the power symbol quantity diverges like $\ell^{1/4}$. This proves strict inclusion.

Set $\eta=\ell^{2/3}$. Since $$\Phi_2(t)=t^4\log(e+t^2)\asymp t^4\log(e+t),$$ the complementary inverse estimates give
\[
 \Psi_2^{-1}(u)\asymp u^{3/4}\bigl(\log(e+u)\bigr)^{1/4},
 \qquad
 \Psi_2(t)\asymp \frac{t^{4/3}}{\bigl(\log(e+t)\bigr)^{1/3}}.
\]
Cho et al.~\cite[Proposition~12]{choBergmanZygmund2026}, applied to the logarithmic factors $\log(e+t)$ and $(\log(e+t))^{-1/3}$, identify $A_\ell^{\Phi_1}$ with $A_{\ell^2}^2$ and $A_\ell^{\Psi_2}$ with $A_\eta^{4/3}$ as sets and establish the equivalence of convergence to zero for the corresponding Zygmund gauges and weighted power norms. To pass to the Luxemburg norms used here, observe that for any growth function $\Xi$ of positive lower type and finite upper type, convergence to zero in the Luxemburg gauge is equivalent to convergence to zero of $\int_\D\Xi(|f|)\omega\dd A$. In one direction this follows from the lower-type estimate applied at a scale tending to zero; in the other direction finite upper type shows that the modular at every fixed positive scale tends to zero. The same conclusion applies to equivalent growth functions. Thus the identity maps between the indicated spaces are continuous in both directions for their homogeneous Luxemburg and power norms. By homogeneity, these identities are bounded linear maps with bounded inverses, and the indicated norms are equivalent. For $b\in A_\ell^2$, define $\widetilde b_n=b_n\mu_n(\ell)/\mu_n(\eta)$. The moment estimates $\mu_n(\ell^c)\asymp(\log(e+n))^c/(n+1)$ for $c=1,2/3$ give $$\sum_n|\widetilde b_n|^2/(n+1)\lesssim\sum_n|b_n|^2\mu_n(\ell)<\infty.$$ Thus $\widetilde b\in A^2$ and the polynomial pairings are preserved: $\langle P,b\rangle_\ell=\langle P,\widetilde b\rangle_\eta$. By duality, the Orlicz condition is therefore equivalent to boundedness of $h_{\widetilde b}^{\eta}:A_{\ell^2}^2\to A_\eta^4$, which is characterized in~\cite[Theorem~3]{duanTwoWeightHankel2023}.
\end{remark}

\begin{proof}[Proof of Theorem~\ref{thm:Hconcave}] Fix $0<q<p$. By Lemma~\ref{pre:log-growth}, $\Theta\in\mathcal L_q$. Proposition~\ref{h:concave-dual} therefore gives the equivalence of the moment and symbol conditions, with $\|\Lambda_b\|_{(A_\omega^\Theta)^*}\asymp S_{\Theta,L}(b)$ for every sufficiently large $L$.

Suppose that $\Lambda_b$ extends continuously to $A_\omega^\Theta$. Applying Proposition~\ref{h:concave-dual} to $\Theta$ yields $b\in A_\omega^2$. For $P\in\Pol$, set $U_P=P_\omega(b\overline P)$. Since $b\overline P\in L_\omega^2$, we have $U_P\in A_\omega^2\subset A_\omega^1$. For $Q\in\Pol$, orthogonality gives \[\langle Q,U_P\rangle_\omega=\int_\D PQ\overline b\omega\dd A=\Lambda_b(PQ).\] The polynomial test in Lemma~\ref{pre:bloch-duality} and the multiplication estimate~\eqref{wf:bloch-multiply} now give
\[
 \begin{aligned}
 \|U_P\|_{1,\omega}  &\lesssim\sup_{\substack{Q\in\Pol\\\|Q\|_{\Bloch}\le1}}                |\Lambda_b(PQ)|\lesssim\|\Lambda_b\|_{(A_\omega^\Theta)^*}\|P\|_{\Phi,\omega}.
 \end{aligned}
\]
Polynomial density in $A_\omega^\Phi$ and completeness of $A_\omega^1$ give a unique bounded antilinear extension $T$ of the map $P\mapsto U_P$. By Lemma~\ref{pre:hankel-dilation}, $Tf=P_\omega(b\overline f)$ for $f\in H^\infty$, and $h_b^\omega(f_\rho)\to Tf$ in $A_\omega^1$ for every $f\in A_\omega^\Phi$.

Conversely, let $T:A_\omega^\Phi\to A_\omega^1$ be a bounded extension of the initial operator. For $P\in\Pol$, $\Lambda_b(P)=\mu_0\overline{(TP)(0)}$, so bounded evaluation at the origin implies continuity of $\Lambda_b$ on $A_\omega^\Phi$. Proposition~\ref{h:concave-dual} applied to $\Phi$ gives $b\in A_\omega^2$. For $f\in A_\omega^\Phi$ and $g\in\Bloch$, both dilates are bounded, so $b\overline{f_\rho}\in L_\omega^2$. Orthogonality and the $A_\omega^1$--Bloch pairing in Lemma~\ref{pre:bloch-duality} give
\[
 \begin{aligned}
 |J_\rho(fg)| &=\left|\int_\D g_\rho\overline{T(f_\rho)}\omega\dd A\right| \lesssim \|T(f_\rho)\|_{1,\omega}\|g_\rho\|_{\Bloch}\\
 &\lesssim\|T\|\|f\|_{\Phi,\omega}\|g\|_{\Bloch}.
 \end{aligned}
\]
The final bound is uniform in $\rho$ because dilations are contractions on $\Bloch$ and are uniformly bounded on $A_\omega^\Phi$ by Lemma~\ref{pre:topology}(iii). For $0\ne F\in A_\omega^\Theta$, apply Theorem~\ref{thm:wfBloch} at the scale $\lambda=2\|F\|_{\Theta,\omega}$. It provides a representation $F=\sum_k f_kg_k$ with $f_k\in A_\omega^\Phi$ and $g_k\in\Bloch$. The series converges in $A_\omega^\Theta$ and hence locally uniformly, and
\[
 \sum_k\|f_k\|_{\Phi,\omega}\|g_k\|_{\Bloch} \lesssim\|F\|_{\Theta,\omega}.
\]
For $F=0$ we use the trivial zero representation. Summing the single-product estimate yields
\[
 |J_\rho(F)|\le\sum_k|J_\rho(f_kg_k)| \lesssim\|T\|\|F\|_{\Theta,\omega},\qquad 0<\rho<1.
\]
The \hyperref[h:fixed-radius-pairing]{fixed-radius argument} then yields $\|\Lambda_b\|_{(A_\omega^\Theta)^*}\lesssim\|T\|$.
\end{proof}

For lower-class targets satisfying~\eqref{eq:dini-condition}, necessity again follows by evaluation at the origin. Sufficiency uses a circular-mean estimate for the weighted Bergman kernel, which bounds the analytic output before the Dini condition enters.

\begin{lemma} \label{lem:dini-kernel-mean}Let $\omega\in\mathcal D$. There exists a constant $C_\omega>0$ such that for every $0\le r<1$,
\begin{equation}\label{eq:dini-kernel-mean}
 \sup_{w\in\D}M_1(r,B_w^\omega) \le \frac{C_\omega}{V(r)} .
\end{equation}
\end{lemma}

\begin{proof} Fix $0\le r<1$ and $w\in\D$, and set $x=r|w|$. Since $\omega\in\widehat{\mathcal D}$, the estimate of Peláez and Rättyä~\cite[Theorem~1(i), p.~106]{pelaezTwoWeightBergman2016} with $p=1$ and $N=0$ gives
\[
 M_1(r,B_w^\omega)  \lesssim \int_0^x\frac{\dd t}{(1-t)\widehat\omega(t)}
\]
when both $r$ and $|w|$ are sufficiently close to one. Choose $x_0\in(0,1)$ so that this holds for $x\ge x_0$, recalling $x\le\min\{r,|w|\}$. By Lemma~\ref{pre:tail-geometry} and the upper bound in \eqref{pre:tail-powers}, there is an $\alpha>0$ such that \[1/\widehat\omega(t)\lesssim (1-x)^\alpha/[V(x)(1-t)^\alpha]\] for $0\le t\le x$. Hence
\[
 \begin{aligned}
 \int_0^x\frac{\dd t}{(1-t)\widehat\omega(t)}
 &\lesssim \frac{(1-x)^\alpha}{V(x)}            \int_0^x\frac{\dd t}{(1-t)^{1+\alpha}}=\frac{1-(1-x)^\alpha}{\alpha V(x)}
 \le \frac{1}{\alpha V(r)},
 \end{aligned}
\]
where the last inequality uses $x\le r$ and monotonicity of $V$.

For $x<x_0$, the kernel series gives $M_1(r,B_w^\omega)\le \sum_{n\ge0}x_0^n/\mu_n$. This sum is finite by Lemma~\ref{pre:original-moments} and the root test, since $\mu_n^{1/n}\to1$. As $V(r)\le V(0)=\mu_0$, the same bound $C_\omega/V(r)$ holds here after increasing $C_\omega$. At $x=0$ the mean equals exactly $1/\mu_0$. Taking the supremum over $w$ establishes \eqref{eq:dini-kernel-mean}.
\end{proof}

\begin{lemma}\label{lem:dini-transfer} Let $\omega\in\mathcal D$, let $\Phi_1\in\mathcal L_{p_1}$ with $0<p_1\le1$, and let $b\in A_\omega^2$. Suppose that $\Lambda_b$ extends continuously to $A_\omega^{\Phi_1}$. For $f\in A_\omega^{\Phi_1}$, write $fw^n$ for the function $w\mapsto f(w)w^n$. The series
\begin{equation}\label{eq:dini-coefficients}
 (Tf)(z)=\sum_{n\ge0}\frac{\overline{\Lambda_b(fw^n)}}{\mu_n}z^n,
 \qquad z\in\D,
\end{equation}
converges absolutely and uniformly on compact subsets of $\D$. It defines an antilinear map $T:A_\omega^{\Phi_1}\to\Holo$ satisfying $Tf=P_\omega(b\overline f)$ for $f\in H^\infty$. Moreover,
\[
\sup_{0\le r<1}V(r)M_1(r,Tf)\le C_\omega\|\Lambda_b\|_{(A_\omega^{\Phi_1})^*}\|f\|_{\Phi_1,\omega}.
\]
\end{lemma}

\begin{proof} Fix $f\in A_\omega^{\Phi_1}$ and define $\ell_f(H)=\Lambda_b(fH)$ for $H\in H^\infty$. Since $$\|fH\|_{\Phi_1,\omega}\le\|f\|_{\Phi_1,\omega}\|H\|_\infty,$$
  we have $\|\ell_f\|\le\|\Lambda_b\|\|f\|_{\Phi_1,\omega}$. Applying this estimate to $H(w)=w^n$ gives, for $0<R<1$,
\[
 \sum_{n\ge0}\frac{|\Lambda_b(fw^n)|R^n}{\mu_n} \le \|\Lambda_b\|\|f\|_{\Phi_1,\omega}\sum_{n\ge0}\frac{R^n}{\mu_n}
 <\infty .
\]
The last series converges by the root test, since $\mu_n^{1/n}\to1$ by Lemma~\ref{pre:original-moments}. This proves the claimed convergence and analyticity. The coefficient formula also shows that $T$ is antilinear.

For $H\in H^\infty$, the Abel pairing of Proposition~\ref{h:concave-dual} gives $\Lambda_b(H)=\int_\D H\overline b\omega\dd A$ by dominated convergence, because $|H_\rho\overline b|\le\|H\|_\infty|b|\in L_\omega^1$. For $f\in H^\infty$, apply this formula to $H=fw^n$. Testing the orthogonal projection of $b\overline f\in L_\omega^2$ against $w^n$ gives
\[
 \begin{aligned}
 \mu_n(Tf)_n&=\overline{\Lambda_b(fw^n)}       =\int_\D b(w)\overline{f(w)w^n}\omega(w)\dd A(w)\\
 &=\langle P_\omega(b\overline f),w^n\rangle_\omega       =\mu_n\big(P_\omega(b\overline f)\big)_n .
 \end{aligned}
\]
Since $\mu_n>0$, the Taylor coefficients coincide.

Now let $f\in A_\omega^{\Phi_1}$ be arbitrary. Fix $0\le r<1$ and $\psi\in L^\infty(\mathbb T,d\sigma)$. To estimate $M_1(r,Tf)$,
set
\[
 G_{r,\psi}(w)=\int_{\mathbb T}\psi(\xi)B_{r\xi}^\omega(w)\dd\sigma(\xi)  =\sum_{n\ge0}\frac{r^n\widehat\psi(n)}{\mu_n}w^n ,
 \qquad \widehat\psi(n)=\int_{\mathbb T}\psi(\xi)\overline{\xi}^{n}\dd\sigma(\xi).
\]
Termwise integration is valid because $\sum_n r^n/\mu_n<\infty$ bounds the kernel series absolutely and uniformly in $w\in\D$ and $\xi\in\mathbb T$. Thus $G_{r,\psi}$ is analytic. By conjugate symmetry, $$|B_{r\xi}^\omega(w)|=|B_w^\omega(r\xi)|,$$ so \[|G_{r,\psi}(w)|\le\|\psi\|_\infty M_1(r,B_w^\omega).\] Taking the supremum over $w$ and applying \eqref{eq:dini-kernel-mean} gives $$\|G_{r,\psi}\|_\infty\le C_\omega\|\psi\|_\infty/V(r).$$

Applying $\ell_f$ to the uniformly convergent kernel series and using
\eqref{eq:dini-coefficients}, we obtain
\[
 \ell_f(B_{r\xi}^\omega) =\sum_{n\ge0}\frac{r^n\overline{\xi}^{n}}{\mu_n}\Lambda_b(fw^n) =\overline{(Tf)(r\xi)}.
\]
Integrating against $\psi\dd\sigma$ term by term and using the series for $G_{r,\psi}$ gives
\begin{equation}\label{eq:dini-circle}
 \int_{\mathbb T}\psi(\xi)\overline{(Tf)(r\xi)}\dd\sigma(\xi) =\Lambda_b(fG_{r,\psi}).
\end{equation}
Choose \[\psi(\xi)=(Tf)(r\xi)/|(Tf)(r\xi)|\] where $(Tf)(r\xi)\ne0$ and set $\psi=0$ elsewhere. The integral in \eqref{eq:dini-circle} then equals $M_1(r,Tf)$. Since $\|\psi\|_\infty\le1$, the multiplication bound and the bound for $G_{r,\psi}$ yield \[M_1(r,Tf)\le C_\omega\|\Lambda_b\|\|f\|_{\Phi_1,\omega}/V(r).\] Multiplying by $V(r)$ and taking the supremum proves
\begin{equation}\label{eq:dini-output-mean}
 \sup_{0\le r<1}V(r)M_1(r,Tf) \le C_\omega\|\Lambda_b\|_{(A_\omega^{\Phi_1})^*}\|f\|_{\Phi_1,\omega}.
\end{equation}
\end{proof}

\begin{lemma}\label{lem:dini-family} Let $\omega\in\mathcal D$, and suppose that $\Phi_2\in\mathcal L_{p_2}$,
$0<p_2\le1$, satisfies \eqref{eq:dini-condition}.
If $g\in\Holo$ and $V(r)M_1(r,g)$ is bounded for $0\le r<1$, then $g\in A_\omega^{\Phi_2}$ and
\[
 \|g\|_{\Phi_2,\omega} \lesssim_{\omega,\Phi_2}\sup_{0\le r<1}V(r)M_1(r,g).
\]
\end{lemma}

\begin{proof}
If the supremum is zero, then $g=0$. Otherwise, by homogeneity we may assume that
\[ \sup_{0\le r<1}V(r)M_1(r,g)\le1.\]
 Fix $0\le\rho<1$ and set $a=1/V(\rho)$, so that $M_1(\rho,g)\le a$. For $0\le t\le a$, use monotonicity of $\Phi_2$. For $t>a$, use that $\Phi_2(t)/t$ is nonincreasing. Together these give \[\Phi_2(t)\le\Phi_2(a)\max\{1,t/a\}\] for $t\ge0$. Since $\sigma(\mathbb T)=1$,
\[
 \int_{\mathbb T}\Phi_2(|g(\rho\xi)|)\dd\sigma(\xi) \le \Phi_2(a)\left(1+\frac{M_1(\rho,g)}{a}\right)
 \le 2\Phi_2(a).
\]
For $0<s<1$, polar integration gives
\[
\begin{aligned}
 \int_{|z|<s}\Phi_2(|g(z)|)\omega(z)\dd A(z) &\le 2\int_0^s\Phi_2\!\left(\frac{1}{V(r)}\right)v(r)\dd r=2\int_{\frac{1}{V(0)}}^{\frac{1}{V(s)}}\frac{\Phi_2(t)}{t^2}\dd t.
\end{aligned}
\]
On $[0,s]$, $1/V$ is absolutely continuous and $(1/V)'=v/V^2$ almost everywhere. The equality follows from the chain rule even on intervals where $V$ is constant. As $s\uparrow1$, $V(s)\to0$. By monotone convergence,
\[
 \int_\D\Phi_2(|g|)\omega\dd A \le M,\qquad M=2\int_{\frac{1}{V(0)}}^\infty\frac{\Phi_2(t)}{t^2}\dd t.
\]
The Dini condition \eqref{eq:dini-condition} guarantees $M<\infty$, since $1/V(0)>0$ and $\Phi_2$ is continuous. By Lemma~\ref{pre:modular}(ii), there exists a constant $k=k(M,\Phi_2)>0$ such that $\int_\D\Phi_2(|g|/k)\omega\dd A\le1$ for every normalized $g$. Thus $\|g\|_{\Phi_2,\omega}\le k$, as required.
\end{proof}

\begin{proof}[Proof of Theorem~\ref{thm:lower-dini}] Let $L_0 = L_0(\omega,\Phi_1)\ge 2$ be supplied by Proposition~\ref{h:concave-dual}, and choose an integer $L\ge L_0$ together with a symbol $b\in A_\omega^1$. By that proposition, $\Lambda_b$ extends continuously to $A_\omega^{\Phi_1}$ precisely when $S_{\Phi_1,L}(b)<\infty$, in which case
\[\|\Lambda_b\|_{(A_\omega^{\Phi_1})^*}\asymp S_{\Phi_1,L}(b).\]

Assume $U:A_\omega^{\Phi_1}\to A_\omega^{\Phi_2}$ is a bounded antilinear extension of $h_b^\omega$. For any $P\in\Pol$, evaluation of the kernel at $z=0$ yields
\[
\mu_0\overline{(UP)(0)}=\Lambda_b(P).
\]
Define $\delta_0(g)=g(0)$. Lemma~\ref{pre:topology}(ii) ensures that $\delta_0$ acts as a bounded functional on $A_\omega^{\Phi_2}$. Accordingly, the functional $f\mapsto\mu_0\overline{(Uf)(0)}$ gives a continuous extension of $\Lambda_b$ to $A_\omega^{\Phi_1}$, satisfying
\[
\|\Lambda_b\|\le\mu_0\|\delta_0\|\|U\|.
\]
This implication holds for all $\Phi_2\in\mathcal L$.

Conversely, suppose $\Lambda_b$ extends continuously to $A_\omega^{\Phi_1}$. Proposition~\ref{h:concave-dual} then implies $b\in A_\omega^2$, and Lemma~\ref{lem:dini-transfer} produces an antilinear operator $T:A_\omega^{\Phi_1}\to\Holo$ such that $Tf=P_\omega(b\overline f)$ whenever $f\in H^\infty$. For each $f\in A_\omega^{\Phi_1}$,
\[
\|Tf\|_{\Phi_2,\omega}\lesssim_{\omega,\Phi_2}\sup_{0\le r<1} V(r)M_1(r,Tf)
\lesssim_\omega \|\Lambda_b\|_{(A_\omega^{\Phi_1})^*}\|f\|_{\Phi_1,\omega}.
\]
Here the first inequality follows from Lemma~\ref{lem:dini-family} and the second from \eqref{eq:dini-output-mean}. Hence $T$ is a bounded extension of $h_b^\omega$, with $\|T\|\lesssim_{\omega,\Phi_2}\|\Lambda_b\|_{(A_\omega^{\Phi_1})^*}$.
Any two bounded extensions coincide on $\Pol$. Since $\Pol$ is dense in $A_\omega^{\Phi_1}$ by Lemma~\ref{pre:topology}(iii), such an extension is unique. For arbitrary $f\in A_\omega^{\Phi_1}$, Lemma~\ref{pre:hankel-dilation} guarantees convergence $h_b^\omega(f_\rho)\to Tf$ in the Luxemburg quasi-norm of $A_\omega^{\Phi_2}$ as $\rho\uparrow 1$.
\end{proof}

\begin{remark} We give a detail comparison with the power cases.  For $\Phi_1(t)=t^p$ and target growth $t^q$, the results above give five ranges in the equal-weight case. When $q>1$, put $q'=q/(q-1)$. The complementary function of the target growth $t^q$ is a positive constant multiple of $t^{q'}$. Taking the source and complementary target growth functions $t^p$ and $t^{q'}$, respectively, their inverse-function product is $u^{1/p+1/q'}$. Hence the product growth is equivalent to $t^s$, where
\[
 \frac1s=\frac1p+\frac1{q'}=1+\frac1p-\frac1q.
\]
The first three cases below correspond to $s>1$, $s=1$, and $s<1$, respectively.
\begin{itemize}
 \item If $1<q<p<\infty$, then $s>1$; Theorem~\ref{thm:Hconvex} gives the criterion $\Lambda_b\in(A_\omega^s)^*$, equivalently $b\in A_\omega^{pq/(p-q)}$, by Corollary~\ref{h:natural-hankel}, since $1/s'=1/q-1/p$.
 \item If $1<p=q<\infty$, then $s=1$; Corollary~\ref{cor:Bloch} gives the Bloch-space criterion.
 \item If $1\le p<q<\infty$, then $s<1$; Theorem~\ref{thm:strict-target} gives the criterion $\Lambda_b\in(A_\omega^s)^*$, equivalently $S_{t^s,L}(b)<\infty$ for sufficiently large $L$.
 \item If $0<p\le1$ and $q=1$, then Theorem~\ref{thm:Hconcave} gives the criterion $\Lambda_b\in(A_\omega^\Theta)^*$, where $\Theta(t)=(t/\log(e+t))^p$; equivalently, $S_{\Theta,L}(b)<\infty$ for sufficiently large $L$.
 \item If $0<p\le1$ and $0<q<1$, then Theorem~\ref{thm:lower-dini} applies because $\int_1^\infty t^{q-2}\dd t<\infty$, and the criterion is $\Lambda_b\in(A_\omega^p)^*$, equivalently $S_{t^p,L}(b)<\infty$ for sufficiently large $L$.
\end{itemize}
These cases agree with the equal-weight results of~\cite{duanTwoWeightHankel2023}. That paper covers the whole power range and allows different source and target weights. Our general-growth theorems make no such claim: $0<p<1<q$ and $p>1$, $0<q\le1$ lie outside their scope. What is new here is the growth-function setting and the atomic, factorization, and duality theory it requires.\end{remark}

\begin{remark} 
 Let $\omega\in\mathcal D$, $0<p\le 1$, and $0<q<1$. Choose integers satisfying
\[
L\ge L_0(\omega,t^p),\qquad n\ge N(\omega,p,q).
\]
Applying Theorem~\ref{thm:lower-dini} together with the equal-weight estimate stated after (1.16) in~\cite[Theorem~7]{duanTwoWeightHankel2023}, we obtain
\[
S_{t^p,L}(b)\asymp \sum_{j=0}^{n-1}|b^{(j)}(0)|
+\sup_{z\in\mathbb D}(1-|z|)^n m_\omega(z)^{1-\frac1p}|b^{(n)}(z)|
\]
uniformly over all $b\in A_\omega^1$ for which either side is finite. By Lemma~\ref{pre:tail-geometry}, $m_\omega(r)\asymp (1-r)\widehat\omega(r)$. Since $p\le1$ and $m_\omega$ is bounded, we have $$|b^{(n)}(z)|\lesssim_b(1-|z|)^{-n},$$ which gives $|b(z)|\lesssim_b\log(e/(1-|z|))$. In particular, $b\in A_\omega^s$ for every $0<s<\infty$ by \eqref{pre:tail-powers}.

For the canonical weight $\omega_\alpha$ with $\alpha>-1$, this result identifies the associated space as the analytic Lipschitz–Zygmund class of order $(\alpha+2)(1/p-1)$ when $p<1$ and as the Bloch space when $p=1$. Weak-$L^1$ bounds on the unweighted ball and operator-valued symbol estimates for standard weights may be found in~\cite[Theorem~4.1 and Proposition~6.1]{bonamiLuoHankel2005} and~\cite[Theorem~4 and Corollary~5]{bekolleLittleVector2021}, respectively. When $q=1$, the supremum term involving derivatives carries an additional factor $\log(e/(1-|z|))$, as established in~\cite[Theorem~5]{duanTwoWeightHankel2023}.
\end{remark}

\noindent\textbf{Use of Generative-AI tools declaration.} The authors used artificial intelligence tools for language editing, LATEX formatting, and limited assistance with individual mathematical arguments. The overall proof strategy and mathematical development are the authors’ own. The authors are responsible for independently verifying all mathematical content and take full responsibility for the final manuscript.
\bigskip

\noindent\textbf{Data Availability.} Data sharing is not applicable to this article, as no datasets were generated or analyzed during the current study.

\bigskip

\noindent\textbf{Conflict of interest.} The authors declare no competing interests.

\end{document}